\documentclass[11pt,a4paper,reqno]{amsart}
\usepackage[a4paper,text={6.1in,8in},centering,top=1.5in]{geometry}
\usepackage{pxfonts}
\usepackage[mathcal]{euscript}
\usepackage[T1]{fontenc}
\usepackage{lmodern,microtype}
\usepackage{amsmath,amssymb,amsthm,mathtools,mathrsfs,yhmath}
\usepackage{xcolor}
\usepackage[colorlinks=true,linkcolor=blue,citecolor=green,urlcolor=green]{hyperref}
\usepackage{fancyhdr,enumitem}
\numberwithin{equation}{section}
\small\normalsize
\theoremstyle{plain}
\newtheorem{theorem}{Theorem}[section]
\newtheorem{lemma}[theorem]{Lemma}
\newtheorem{proposition}[theorem]{Proposition}
\newtheorem{corollary}[theorem]{Corollary}
\newtheorem{claim}[theorem]{Claim}
\theoremstyle{remark}\newtheorem{remark}[theorem]{Remark}

\newcommand{\EE}{\mathbb E}
\newcommand{\I}{\mathcal I}

\newcommand{\Lip}{\operatorname{Lip}}

\newcommand{\norm}[1]{\lVert#1\rVert}
\newcommand{\scrS}{\mathcal S_{\alpha}}

\title[H\"older continuity of Lyapunov exponents]{H\"older continuity of Lyapunov exponents \\ for %quasi-irreducible 
random linear bundle isomorphisms}
\author{Pablo G.~Barrientos}
\address{
Instituto de Matem\'atica e Estat\'istica,
Universidade Federal Fluminense,
Niter\'oi, Brazil
}
\email{pgbarrientos@id.uff.br}
\date{}

\begin{document} 
\begin{abstract}
We establish locally uniform H\"older continuity of the Lyapunov exponents
for laws of linear bundle isomorphisms,
jointly in the law and the stationary base probability with respect to
Wasserstein distances. Under a finite exponential moment
condition, the estimate for each exponent requires quasi-irreducibility and a simple top
exponent only for the relevant exterior powers over every stationary base probability. These
spectral hypotheses persist in a weaker Wasserstein topology within a common moment class. Applied to
derivative cocycles, this yields a Wasserstein $C^1$-open and
$C^r$-dense subset of conservative laws 
 with simple spectrum and extremal hyperbolicity over every stationary
probability, expansion and coexpansion on average in every dimension, and joint continuity of
all Lyapunov exponents.  These properties are stable under
nonconservative Wasserstein $C^1$-perturbations and yield locally
uniform H\"older regularity of all Lyapunov exponents within
$C^{1+\alpha}$ moment classes. As a particular model, we show joint
H\"older regularity and simplicity of the Lyapunov spectrum for randomly perturbed Chirikov
standard maps at all nonzero parameters and directions.
Applications also
include random matrix products, randomly
perturbed discrete Euler-Lagrange torus maps, Pierrehumbert shears, and random-base
Schr\"odinger cocycles.
\end{abstract}
~\vspace{-2.9cm}
\maketitle

\section{Introduction}\label{sec:intro}

Lyapunov exponents describe the asymptotic growth of linear
cocycles and the infinitesimal stability of nonlinear dynamical
systems~\cite{Wil17}. Their regularity under perturbations is
therefore a fundamental question in both
settings~\cite{Via20,AEV,BCS22}. This paper develops a
higher-dimensional counterpart of the locally uniform
H\"older continuity results for random matrices and random
circle diffeomorphisms. We consider random linear bundle
isomorphisms, allowing simultaneous variation of their
distribution (and hence of the induced base dynamics) and
the stationary base measure.

\thispagestyle{empty}

For random matrix products, the classical theorem of
Le Page~\cite{LePage} establishes local H\"older continuity of the
top Lyapunov exponent for parameterized families under strong
irreducibility and contraction assumptions. For quasi-irreducible products,
locally uniform H\"older estimates in Wasserstein distance are available
when the top Lyapunov exponent is simple and the law has a finite
exponential moment~\cite{BM,DG25}.
For random $C^{1+\alpha}$ circle diffeomorphisms,
Barrientos and Malicet~\cite{BM} also prove locally uniform H\"older continuity under a suitable moment hypothesis, in the absence of a common invariant probability.
In higher dimension, the derivative acts on a vector bundle,
and its growth depends on the evolution of tangent directions.
Quasi-irreducibility provides a natural condition for studying
this projective dynamics. In this setting,
continuity of the top Lyapunov exponent under logarithmic
moment assumptions when the stationary base measure is fixed was established in~\cite{BNM}, extending the corresponding classical results for random matrix products by Furstenberg--Kifer and Hennion~\cite{FK,Hennion}.
Our main result gives a quantitative extension of this
higher-dimensional theory. Under H\"older regularity, a finite
exponential moment, quasi-irreducibility, and simplicity of the
top exponent over every stationary base measure, we obtain a
locally uniform H\"older estimate for the top Lyapunov exponent.
The estimate compares two nearby laws and
their stationary base probabilities
using Wasserstein distances. Applying the estimate to exterior powers gives the corresponding result for each exponent under the adjacent gap and quasi-irreducibility hypotheses.
It requires neither uniqueness of the stationary base measure
nor a mixing assumption on the base.
The proof combines the vertical contraction mechanism
developed in~\cite{BNM} with quantitative perturbation estimates. Related results for mixed random quasiperiodic cocycles were obtained by Cai, Duarte, and Klein~\cite{CDK,CDK23}. A complementary approach, based on uniform large-deviation
 estimates, was developed by Duarte and Klein \cite{DK} and extended
 to varying base measures by Cai and Deng \cite{CD}.

This bundle formulation is designed for applications to
derivative cocycles of random $C^{1+\alpha}$ local
diffeomorphisms.  We illustrate the results with the Chirikov standard map  
\[
 S_k(x,y)=(x+y+V_k(x),y+V_k(x)),\qquad
 V_k(x)=\frac{k}{2\pi}\sin(2\pi x),
 \qquad (x,y)\in\mathbb T^2.
\]
This is the prototypical model of area-preserving chaos~\cite{Chirikov}.
Even for large $|k|$, when the derivative has large norm across most
of the torus, elliptic islands and cancellations near the critical
regions make the study of its Lyapunov exponents delicate.
Random perturbations and hyperbolically driven versions of this
model have consequently received considerable attention~\cite{BC14,BXY17,BXY,Carrasco20}. Fix a nonzero direction $v\in\mathbb R^2$ and a probability law
$\chi$ on $\mathbb R$. We draw $t$ independently at each step with law
$\chi$. The random map and its distribution are
\[
 f_{k,v,t}(z)=S_k(z)+tv\mod{\mathbb Z^2},
 \qquad
 \rho_{k,v,\chi}:=(t\mapsto f_{k,v,t})_*\chi.
\]
This includes horizontal, vertical, and diagonal output noise,
with $v=(1,0),(0,1),(1,1)$, and also input shifts
$S_k(z + tv)$ by conjugacy; see Remark~\ref{rem:inside-noise}. Each map preserves normalized volume $\mathrm{vol}_{\mathbb T^2}$.
We write $\lambda_i(k,v,\chi)=\lambda_i(\mathrm{vol}_{\mathbb T^2},\rho_{k,v,\chi})$,
$i=1,2$, for the Lyapunov exponents of the derivative cocycle.
For $0<\alpha<1$, equip
$\mathrm{Diff}^{1+\alpha}(\mathbb T^2)$ with the symmetric metric
\begin{equation}\label{eq:strong-C1alpha}
 d_{C^{1+\alpha}}(g,h):= d_{C^0}(g,h)+\|Dg-Dh\|_\infty+\|(Dg)^{-1}-(Dh)^{-1}\|_\infty+[Dg-Dh]_\alpha,
\end{equation}
where $[\cdot]_\alpha$ denotes the $\alpha$-H\"older seminorm.
Here $(Dg)^{-1}$ is the pointwise inverse differential. Let
$W_{d_{C^{1+\alpha}}}$, $W_{d_{\mathbb T^2}}$, and $W_{|\cdot|}$ be the Wasserstein distances for the costs $d_{C^{1+\alpha}}$ on
$\mathrm{Diff}^{1+\alpha}(\mathbb T^2)$, the flat distance $d_{\mathbb T^2}$
on $\mathbb T^2$, and the Euclidean distance $|\cdot|$ on $\mathbb R$, respectively.

\begin{theorem}\label{thm:standard-intro}
Fix $k_0\ne 0$, $v_0\in\mathbb R^2\setminus\{0\}$, and an absolutely continuous
probability $\chi_0$ on $\mathbb R$ with finite first moment. Then the random product induced by the law
$\rho_0:=\rho_{k_0,v_0,\chi_0}$
has $\mathrm{vol}_{\mathbb T^2}$ as its unique stationary probability, and $\lambda_1(k_0,v_0,\chi_0)>0>\lambda_2(k_0,v_0,\chi_0)$. Moreover, there
exist $C>0$, $\gamma\in(0,1)$ and a neighborhood $\mathcal V$ of
$(k_0,v_0,\chi_0)$  for  the distance below
such that
\begin{equation*}
 |\lambda_i(k,v,\chi)-\lambda_i(k',v',\chi')|
 \le C\bigl(|k-k'|+\|v-v'\|+W_{|\cdot|}(\chi,\chi')\bigr)^\gamma,  \quad i=1,2
\end{equation*}
for all $(k,v,\chi),(k',v',\chi')\in\mathcal V$.
The perturbed noise laws may be atomic.

More generally, there is $\varepsilon>0$ such that for any pair of laws $\rho,\rho'$ on
$\mathrm{Diff}^{1+\alpha}(\mathbb T^2)$ satisfying
$W_{d_{C^{1+\alpha}}}(\rho,\rho_0),
 W_{d_{C^{1+\alpha}}}(\rho',\rho_0)<\varepsilon$,
\begin{equation*}
 |\lambda_i(\mu,\rho)-\lambda_i(\mu',\rho')|
 \le C\bigl(W_{d_{\mathbb T^2}}(\mu,\mu')+W_{d_{C^{1+\alpha}}}(\rho,\rho')\bigr)^\gamma,
 \qquad i=1,2,
\end{equation*}
for every $\mu\in\I(\rho)$ and $\mu'\in\I(\rho')$, where
$\I(\eta)$ denotes the set of $\eta$-stationary probabilities.
\end{theorem}

No lower bound on the noise density or large-parameter assumption is required. Uniform noise on any nondegenerate interval and Gaussian noise are examples.  Comparing the induced translation laws $\bar\chi:=(t\mapsto tv\bmod\mathbb Z^2)_*\chi$ directly on $\mathbb T^2$ requires no moment assumption on~$\chi_0$; the first moment in Theorem~\ref{thm:standard-intro} enters only when varying $v$ and comparing the laws separately on $\mathbb R$. See Remark~\ref{rem:directional}. Moreover, Theorem~\ref{thm:standard-intro} is consequence of a more general result, Theorem~\ref{thm:standard-moment}, with perturbations of the law in the weaker $C^1$ Wasserstein topology within a $C^{1+\alpha}$ moment class, allowing in particular the kick $V_k$ to vary.  

These random products are
expanding and coexpanding on average. For conservative surface maps,
expansion on average is equivalent to quasi-irreducibility together
with a positive, hence simple, top exponent over every stationary
probability; the dual formulation gives coquasi-irreducibility and
coexpansion~\cite{BNM}.
Earlier work gives quantitative nonuniform hyperbolicity in
large-parameter regimes~\cite{BXY17,BXY,Carrasco20},
while~\cite{DMLDG} proves nonvanishing of the extremal Lyapunov exponents for vertical and
full absolutely continuous additive noise. Our application treats
every nonzero direction and combines a direct verification of
expansion with H\"older dependence on the parameter, direction, law,
and stationary probability. The same argument applies to discrete Euler-Lagrange torus maps including the conservative H\'enon-like
family of Blumenthal-Xue-Young~\cite{BXY}, Pierrehumbert model~\cite{BCZG} and  Schr\"odinger operators~\cite{CDK}. See Sections~\ref{sec:bxy},~ \ref{sec:random-shears} and~\ref{sec:schrodinger}.

On the other hand, simplicity of Lyapunov spectra has been extensively studied for random matrix products and linear cocycles over hyperbolic and partially hyperbolic systems~\cite{GR86,GM89,BV04,AV07,PV19}. More recently, generic simplicity was proved for random quasiperiodic cocycles~\cite{BP21} and certain partially hyperbolic diffeomorphisms~\cite{MOP26}, and locally uniform H\"older continuity for typical linear cocycles over hyperbolic maps in~\cite{DKP22}. For conservative iterated function systems, generic nonvanishing of the extremal exponents was established in~\cite{BM20,OP22}. Our next result shows that, on an open and dense set of laws of conservative diffeomorphisms, simplicity of the entire spectrum, extremal hyperbolicity, and locally uniform H\"older continuity of all exponents hold over every stationary probability and persist under possibly nonconservative perturbations. Let $M$ be a closed connected Riemannian manifold of dimension $m\ge2$ with normalized smooth volume $\mathrm{vol}_M$, and fix $\alpha\in(0,1]$. Endow $\mathrm{Diff}^{1+\alpha}(M)$ and its volume-preserving subspace $\mathrm{Diff}^{1+\alpha}_{\rm vol}(M)$ with $d_{C^{1+\alpha}}$ from~\eqref{eq:strong-C1alpha}. Throughout, $\mathrm{Prob}(Y)$ denotes the Radon Borel probability measures on a metric space $(Y,d)$, that is, probabilities inner
regular by compact sets. Write $\mathscr P_1(Y)$ for the laws $\rho\in\mathrm{Prob}(Y)$
with finite first moment, that is,
$\int d(y,y_0)\,d\rho(y)<\infty$ for some (and hence every)
$y_0\in Y$. %

\begin{theorem}
\label{thm:all-dimensional-abundance}
There exists an open and dense subset $\mathscr G$ in
$(\mathscr P_1(\mathrm{Diff}^{1+\alpha}_{\mathrm{vol}}(M)),W_{d_{C^{1+\alpha}}})$ such that every $\rho_0\in\mathscr G$  has a neighborhood $\mathcal{U}$ in $(\mathscr P_1(\mathrm{Diff}^{1+\alpha}(M)),W_{d_{C^{1+\alpha}}})$, $C>0$ and $\gamma\in (0,1)$ so that every $\rho\in \mathcal U$ is expanding and coexpanding on average in every dimension %$1,\dots,m-1$, 
and
\[
\lambda_1(\xi,\rho)>\dots>\lambda_m(\xi,\rho) \quad \text{and} \quad \lambda_1(\xi,\rho)> 0 >\lambda_m(\xi,\rho) \quad \text{for all $\xi\in\I(\rho)$}. %
\]
Moreover,   for every $\rho,\rho' \in \mathcal U$ and  $\mu\in\I(\rho)$, $\mu'\in\I(\rho')$,
\begin{equation*}
 |\lambda_i(\mu,\rho)-\lambda_i(\mu',\rho')|
 \le C\bigl(W_{d_{M}}(\mu,\mu')+W_{d_{C^{1+\alpha}}}(\rho,\rho')\bigr)^\gamma
 \qquad \text{for } i=1,\dots,m.
\end{equation*}
\end{theorem}

A more general version of this result is established in
Theorem~\ref{thm:abundance-C1-Cr}, where is showed stronger stability
and density statement for each moment order $0<\beta\le1$.  Already in the $C^1$ Wasserstein topology of order $\beta$,
simplicity, extremal hyperbolicity, expansion and coexpansion on
average in every dimension ($k=1,\ldots,m-1$) persist under
possibly nonconservative perturbations. All exponents vary continuously
with the law and the stationary probability. Density holds in the
$C^r$ Wasserstein topology of the same order for every $1\le r\le\infty$.

\subsection{Main result} \label{ss:mainresult}
Let $(X,d)$ be a nonempty compact metric space, and let $\pi:\mathcal E\to X$ be a Lipschitz Euclidean vector bundle of rank $m\ge2$.  Write $\hat\pi:\mathrm P(\mathcal E)\to X$ for its
projectivization.
For $0 \leq \alpha\le1$, let $\mathrm L^\alpha(\pi)$ consist of
continuous fiberwise linear isomorphisms $F:\mathcal E\to\mathcal E$
covering Lipschitz maps $f:X\to X$, whose fiber maps $F(x):\mathcal E_x \to \mathcal E_{f(x)}$ depend
$\alpha$-H\"older continuously on the base when $\alpha>0$. Thus, for $\alpha>0$,
$$
\pi \circ F= f\circ \pi \quad \text{and} \quad
[F]_{\alpha}:=\sup_{x\not = y} \frac{\|F(x)-F(y)\|}{d(x,y)^\alpha}<\infty
$$
with the convention $[F]_0:=0$ when $\alpha=0$ (so $\mathrm L^0(\pi)$ imposes only continuity of the fiber maps). For details on the comparison of maps between different fibers, see Appendix~\ref{sec:embedding}.  For simplicity, we write the base map as $f=F^\pi$. We also denote by $\hat F:\mathrm P(\mathcal E) \to \mathrm P(\mathcal E)$  the projective bundle map   $\hat F(x,[v]):=(f(x),[F(x)v])$ induced by $F$.  Put
\begin{equation}\label{eq:size}
 \scrS(F)=\Lip(f)+\|F\|_{\infty}+
                   \|F^{-1}\|_{\infty}+[F]_{\alpha}
\end{equation}
where $\Lip(f)$
is the Lipschitz constant of $f$, and $\|F^{\pm 1}\|_{\infty}:=\sup_{x\in X}\|F(x)^{\pm 1}\|$. The notation $F(x)^{-1}:\mathcal E_{f(x)}\to\mathcal E_x$ refers to
the inverse of a linear isomorphism $F(x)$ and it does not require the base map to be
invertible.

For $F,G$ covering $f,g$, define the costs
\begin{equation}
    \label{eq:cost}
\begin{aligned}
 \delta_+(F,G)&=d_{C^0}(f,g)+\|F-G\|_{\infty}, \\
 \delta(F,G)&=\delta_+(F,G)+\|F^{-1}-G^{-1}\|_{\infty},
 \\ \delta_\alpha(F,G)&=\delta(F,G)+|\Lip(f)-\Lip(g)|+
            [F-G]_{\alpha}.
\end{aligned}
\end{equation}
For $\beta \in (0,1]$ and a cost $c \in \{\delta_+,\delta,\delta_\alpha\}$, define the Wasserstein transportation cost
\[
  W_{c,\beta}(\rho,\eta)= \bigg(
 \inf_{\Gamma\in\Pi(\rho,\eta)}\int c(F,G)^{\beta}\,d\Gamma(F,G) \bigg)^{1/\beta}
\]
where $\Pi(\rho,\eta)$ is the set of couplings of the two laws. For short, we denote $W_{c,1}=W_{c}$. These transportation costs may take infinite values and, when $\beta<1$, violate the triangle inequality. Nevertheless, this does not affect the topological structure, since their finite-radius balls define the neighborhoods used below and induce the same topology as the extended metric $W_{c^\beta}$.

We regard $\mathrm L^\alpha(\pi)$ as a metric space with cost
$\delta_\alpha$ when specifying Radon laws; the weaker costs in
\eqref{eq:cost} are used for perturbation estimates.
A law $\rho\in\mathrm{Prob}(\mathrm L^\alpha(\pi))$ determines a random product by choosing its successive bundle maps independently.  Its base
and projective laws are $\rho^\pi=(F\mapsto F^\pi)_*\rho$ and $\hat\rho=(F\mapsto \hat F)_*\rho$. A probability
$\mu$ on $X$ is said to be \emph{$\rho^\pi$-stationary}~when
\[
 \int u\,d\mu=
 \int u(f(x))\,d\rho^\pi(f)d\mu(x)
 \quad\text{for every }u\in C(X).
\]
Similarly, a probability $\hat\mu$ on $\mathrm P(\mathcal E)$ is a \emph{$\hat \rho$-stationary lift} of $\mu$ if $\hat\pi_*\hat\mu=\mu$ and
\[
 \int \varphi\,d\hat\mu = \int \varphi(G(x,[v]))\,d\hat\rho( G)\,d\hat\mu(x,[v])
 \quad\text{for every }\varphi\in C(\mathrm P(\mathcal E)).
\]
We denote these sets of stationary probabilities by $\mathcal I(\rho^\pi)$ and $\mathcal I_\mu(\hat\rho)$, respectively.

Whenever $\log\|F^{\pm 1}\|_{\infty}\in L^1(\rho)$, given $\mu \in \I(\rho^\pi)$ subadditivity defines inductively for $k=1,\dots,m$ the Lyapunov exponents $\lambda_1(\mu,\rho)\ge\cdots\ge\lambda_m(\mu,\rho)$ by
\begin{align*}
 \sum_{\ell=1}^k\lambda_\ell(\mu,\rho)
 =\lim_{n\to\infty}\frac1n
   \int\log\|\wedge^k(F_n\circ\cdots\circ F_1)(x)\|\,d\rho^{\otimes n}(F_1,\dots,F_n)d\mu(x),
\end{align*}
where $\wedge^k$ denotes the induced action on the $k$-th exterior power of the fibers.
Set
\begin{equation} \label{eq:lambdamenos}
     \lambda_-(\mu,\rho)
 := \inf_{\hat\mu\in \I_\mu(\hat \rho)}\int \log\frac{\|F(x)v\|}{\|v\|}\,d\rho(F)\,d\hat\mu(x,[v]).
\end{equation}
We have $\lambda_m(\mu,\rho)\leq \lambda_-(\mu,\rho)\leq \lambda_1(\mu,\rho)$. We say that $\rho$ is \emph{quasi-irreducible} when $\lambda_-(\mu,\rho)=\lambda_1(\mu,\rho)$ for every $\mu \in \I(\rho^\pi)$. Equivalent formulations are discussed in
\cite{BNM}.

\begin{theorem}\label{thm:distribution}
Fix $\alpha\in (0,1]$, $k\in\{1,\dots,m\}$ and put $J_k:=\{k-1,k\}\cap\{1,\dots,m-1\}$. Let $\rho_0\in\mathrm{Prob}(\mathrm L^\alpha(\pi))$ satisfy $\int \scrS^\beta\,d\rho_0<\infty$ for some $\beta\in (0,1]$, and assume that for every $i\in J_k$, the induced law
$$
(F\mapsto \wedge^iF)_*\rho_0 \ \ \text{is quasi-irreducible  \ and \ }  \lambda_i(\xi,\rho_0)>\lambda_{i+1}(\xi,\rho_0) \ \text{for every $\xi\in\I(\rho_0^\pi)$.}
$$
Then there exist $C>0$, $\gamma\in(0,1)$, and a $W_{\delta_\alpha}$-neighborhood $\mathcal U$ of $\rho_0$ such that for any $\rho,\rho'\in\mathcal U$,
\begin{equation}\label{eq:lawmain}
 |\lambda_k(\mu,\rho)-\lambda_k(\mu',\rho')|
 \le C\bigl(W_d(\mu,\mu')+W_{\delta_+,\beta}(\rho,\rho')\bigr)^\gamma
\end{equation}
for all $\mu\in\I(\rho^\pi)$,  $\mu'\in\I((\rho')^\pi)$.

More generally, for any $\beta\in (0,1]$ and $L<\infty$ with $\int\scrS^\beta\,d\rho_0\le L$, the same conclusion holds on a sufficiently small $W_{\delta_+,\beta}$-neighborhood of $\rho_0$ within $\{\rho:\int\scrS^\beta\,d\rho\le L\}$. Moreover, the quasi-irreducibility  and simplicity hypotheses persist on the corresponding $W_{\delta_+,\beta}$-neighborhood within the moment class with $\alpha=0$.
\end{theorem}

Notice that $J_1=\{1\}$, $J_m=\{m-1\}$ and $J_k=\{k-1,k\}$ for $1<k<m$. In particular, when $m=2$, quasi-irreducibility of $\rho_0$ and simplicity of Lyapunov exponents give~\eqref{eq:lawmain} for both exponents $\lambda_1$ and $\lambda_2$.  In arbitrary dimension, assuming the exterior-power and simplicity hypotheses for  for $1\le i\le\min\{k,m-1\}$ yields~\eqref{eq:lawmain} simultaneously for $\lambda_1,\dots,\lambda_k$.

Take $X=\{p\}$ to be a point. Then $\mathrm L^\alpha(\pi)$ is
identified with the group $\mathrm{GL}(m)$ of invertible
$m\times m$ real matrices. Moreover, $\Lip(f)=0$ and $[F]_\alpha=0$, so
$\delta_\alpha=\delta$ coincides with the matrix distance
$\|F-G\|+\|F^{-1}-G^{-1}\|$.
Thus Theorem~\ref{thm:distribution}  applies to every quasi-irreducible
law $\rho_0$ on $\mathrm{GL}(m)$ with a simple top Lyapunov
exponent and a finite exponential moment
\[
 \int(\|F\|+\|F^{-1}\|)^\beta\,d\rho_0(F)<\infty
 \quad\text{for some }0<\beta\le1.
\]
The only base probability is $\delta_p$, so the term $W_d(\mu,\mu')$
in \eqref{eq:lawmain} vanishes. This recovers the uniform H\"older continuity theorem
in \cite[Prop.~XII]{BM}, extending the classical theorem of
Le Page \cite{LePage} for strongly irreducible and proximal random
matrix products. The proof of Theorem~\ref{thm:distribution} is different from the proof developed in \cite{BM} for the random matrix product and one-dimensional random non-linear cocycles, which is based on the Keller--Liverani stability theory~\cite{KL} for quasi-compact operators satisfying a uniform Lasota--Yorke inequality. Here we combine a uniform vertical contraction mechanism on the projective bundle with
quantitative finite-time comparison estimates. More precisely, we show that for $k=1$ under the assumptions of the theorem,
vertical contraction on average and the vertical spectral gap persist
uniformly on a $W_{\delta_+,\beta}$-neighborhood within the moment class. This shows that the
set of quasi-irreducible laws with a simple top Lyapunov exponent is
$W_{\delta_+,\beta}$-open in the moment class of probabilities $\rho$ on
$\mathrm L^\alpha(\pi)$ satisfying $\int\scrS^\beta\,d\rho\le L$, and in
particular $W_{\delta_\alpha}$-open among laws on $\mathrm L^\alpha(\pi)$
with a finite positive moment of $\scrS$. This yields an exponential-in-time approximation of $\lambda_1(\mu,\rho)$ by
fiberwise spherical averages of $n$-step directional potentials, while
finite-time comparison estimates control both the perturbation error and the
spatial H\"older seminorm of these averages.  Balancing the two exponential rates then produces the
H\"older modulus without using Keller-Liverani stability or requiring a
spectral gap on the base.

\subsection{Organization}
Section~\ref{sec:reduction} introduces the fixed probability-space
setting and reduces Theorem~\ref{thm:distribution} to the top-exponent
estimate there, treating exterior powers and the determinant separately.
Section~\ref{sec:proof} proves that estimate through finite-word bounds
and uniform vertical contraction. Section~\ref{sec:applications}
gives the derivative-cocycle consequences, the abundance theorem,
and the concrete models. Appendix~\ref{app:realization} records the
bundle realization and measurable structures;
Appendix~\ref{app:abundance} proves the conservative perturbation
lemma; and Appendix~\ref{app:C1-semicontinuity} establishes the
semicontinuity used for $C^1$ stability and joint continuity.

\providecommand{\E}{\mathbb E}
\section{Reduction to a fixed probability space}
\label{sec:reduction}

We first formulate the result for random bundle isomorphisms
on a fixed probability space. We then deduce
Theorem~\ref{thm:distribution} using the realization argument
of \cite[Lem.~7.6.2]{BM}.

\subsection{Random bundle isomorphisms, average distances and fixed-space theorem}
\label{sec:average}

Fix a probability space $(T,\mathscr A,p)$ and set $(\Omega,\mathscr F,\mathbb P)
   =(T,\mathscr A,p)^{\mathbb N}$.
Let $\mathrm L^\alpha_{\mathbb P}(\pi)$ denote the space
of measurable one-step random linear bundle isomorphisms
\[
 F:\Omega\times\mathcal E\longrightarrow\mathcal E,
 \qquad
 F_\omega:=F(\omega,\cdot)=F_{\omega_0}\in\mathrm L^\alpha(\pi)
 \quad\text{for }\mathbb P\text{-a.e. }\omega=(\omega_i)_{i\geq 0},
\]
identified up to almost sure equality, and with Radon one-step laws.
Each $F$ covers a  random  map
$f=F^\pi:\Omega\times X\to X$, with
$f_\omega=f_{\omega_0}$. That is,
$\pi \circ F_\omega = f_\omega \circ \pi $ for $\mathbb P$-a.e.~$\omega$.
For $n\ge1$, their iterates are
\[
 f_\omega^n
   =f_{\omega_{n-1}}\circ\cdots\circ f_{\omega_0},
 \qquad
 F_\omega^n(x)
   =F_{\omega_{n-1}}(f_\omega^{n-1}(x))
      \cdots F_{\omega_0}(x):
 \mathcal E_x\longrightarrow\mathcal E_{f_\omega^n(x)},
\]
with $f_\omega^0=\mathrm{id}_X$ and
$F_\omega^0=\mathrm{id}_{\mathcal E}$.
The law of $F$ is
$ \rho_F=(\omega\mapsto F_\omega)_*\mathbb P$.
Stationarity, quasi-irreducibility, and Lyapunov exponents
depend only on this law; accordingly, we write
$$\mathcal I(f)=\mathcal I(\rho_F^\pi) \quad  \text{and} \quad
 \lambda_i(\mu,F)=\lambda_i(\mu,\rho_F).$$

Throughout, $\E$ denotes expectation with respect to
$\mathbb P$, namely $\E[Z]=\int Z\,d\mathbb P$.
Using the costs in~\eqref{eq:cost} and $\beta \in (0,1]$ define
\[
 \mathrm d_{c,\beta}(F,G)
 :=\E[c(F_\omega,G_\omega)^\beta]^{1/\beta},
 \qquad c\in\{\delta_+,\delta,\delta_\alpha\}.
\]
Write $\mathrm d_{+,\beta}=\mathrm d_{\delta_+,\beta}$ and
$\mathrm d_\alpha=\mathrm d_{\delta_\alpha,1}$.
Thus $\mathrm d_{+,\beta}\le\mathrm d_\alpha$. We will also use the comparison
\begin{equation}\label{eq:transport-exponent-comparison}
 W_{c,p}\le W_{c,q} \leq W_{c},\qquad
 \mathrm d_{c,p}\le\mathrm d_{c,q},\qquad 0<p\le q\le1,
\end{equation}
which follows from Jensen's inequality.
We record the moment estimate used throughout to pass from
a prescribed moment class to a neighborhood in a stronger topology.

\begin{lemma}\label{lem:moment-control}
Let $c$ be a measurable cost on a measurable space $\mathscr Y$,
and let $S:\mathscr Y\to[1,\infty)$ be measurable and satisfy
$|S(u)-S(v)|\le Kc(u,v)$ for all $u,v\in\mathscr Y$ and some $K>0$.
For $\beta \in (0,1]$ and probability laws $\rho,\rho_0$ on $\mathscr Y$,
\begin{equation}\label{eq:lawmoment}
 \int S^\beta\,d\rho
 \le \int S^\beta\,d\rho_0
       +K^\beta W_{c,\beta}(\rho,\rho_0)^\beta
 \le \int S^\beta\,d\rho_0+K^\beta W_c(\rho,\rho_0)^\beta.
\end{equation}
Likewise, for $\mathscr Y$-valued random variables $U,U_0$
defined on the same probability space,
\begin{equation}\label{eq:momentopenness}
 \E[S(U)^\beta]
 \le \E[S(U_0)^\beta]+K^\beta\E[c(U,U_0)^\beta]
 \le \E[S(U_0)^\beta]+K^\beta\E[c(U,U_0)]^\beta.
\end{equation}
Consequently, a finite $\beta$-moment at the reference law or
random variable provides a common $\beta$-moment bound on bounded
balls for either of these distances.
\end{lemma}

\begin{proof}
Subadditivity gives
$S(u)^\beta\le S(v)^\beta+K^\beta c(u,v)^\beta$.
Integrating against a coupling and taking its infimum proves the
first inequality in~\eqref{eq:lawmoment}; Jensen's inequality gives
the second. The same argument applied to the joint law of $(U,U_0)$
proves~\eqref{eq:momentopenness}.
\end{proof}

There is no loss in restricting the moment exponent to
$0<\beta\le1$: if a moment of order $s>1$ is finite,
then the moment of order $\beta=1$ is finite as well.
For the function in~\eqref{eq:size}, we have $\mathcal{S}_\alpha\ge 1$ and  $|\scrS(F)-\scrS(G)|\le\delta_\alpha(F,G)$.
Thus Lemma~\ref{lem:moment-control} applies with
$S=\scrS$, $c=\delta_\alpha$ and $K=1$, both to bundle
laws and to random bundle maps.

\begin{theorem}\label{thm:bundle}
Fix $\alpha,\beta \in (0,1]$, $L>0$ and let
$F\in\mathrm L^\alpha_{\mathbb P}(\pi)$ be quasi-irreducible,
$\E[\scrS(F_\omega)^\beta]\le L$ and $ \lambda_1(\xi,F)>\lambda_2(\xi,F)$ for every $\xi\in\mathcal I(F^\pi)$. Then there are $r,C>0$ and $\gamma\in(0,1)$ such that
\begin{equation}\label{eq:vary}
 |\lambda_1(\mu,G)-\lambda_1(\mu',H)|
 \le C\bigl(W_d(\mu,\mu')+\mathrm d_{+,\beta}(G,H)\bigr)^\gamma
\end{equation}
for all $G,H\in\mathrm L^\alpha_{\mathbb P}(\pi)$ satisfying
\[
 \mathrm d_{+,\beta}(F,G)<r,\qquad \mathrm d_{+,\beta}(F,H)<r,\qquad
 \E[\scrS(G_\omega)^\beta]\le L,\qquad
 \E[\scrS(H_\omega)^\beta]\le L,
\]
and all $\mu\in\mathcal I(G^\pi)$ and
$\mu'\in\mathcal I(H^\pi)$.
Moreover,  the quasi-irreducibility  and simplicity hypotheses persist on the corresponding $\mathrm d_{+,\beta}$-neighborhood within the moment class with $\alpha=0$.
\end{theorem}

\begin{remark}\label{rem:bundle-strong-topology}
Suppose that $F$ is quasi-irreducible, its top exponent is simple
over every stationary base probability, and
$\E[\scrS(F_\omega)^\beta]<\infty$ for some $0<\beta\le1$.
Set $L_0=\E[\scrS(F_\omega)^\beta]+1$.
By Lemma~\ref{lem:moment-control}, the unit
$\mathrm d_\alpha$-ball about $F$ has the common $\beta$-moment
bound $L_0$. Applying Theorem~\ref{thm:bundle} with $(\beta,L_0)$,
and using $\mathrm d_{+,\beta}\le\mathrm d_\alpha$, gives
\eqref{eq:vary} on a sufficiently small
$\mathrm d_\alpha$-neighborhood of $F$.
Quasi-irreducibility and simplicity also persist there.
\end{remark}

Theorem~\ref{thm:bundle} is proved in Section~\ref{sec:proof}.
We now deduce Theorem~\ref{thm:distribution}.

\subsection{Realization of laws and proof of Theorem~\ref{thm:distribution}}
\label{sec:coupling}

We use the following version of
\cite[Lem.~7.6.2]{BM}.

\begin{lemma}\label{lem:realization}
Fix $\rho_0\in\mathrm{Prob}(\mathrm L^\alpha(\pi))$ with $\alpha\in[0,1]$.
There exist a Bernoulli probability space
$(\Omega,\mathscr F,\mathbb P)$ and
$F\in\mathrm L^\alpha_{\mathbb P}(\pi)$ with law $\rho_0$
such that the following holds.
For $0<\beta\le1$, $c\in\{\delta_+,\delta,\delta_\alpha\}$, probabilities
$\rho,\eta$ with
$W_{c,\beta}(\rho_0,\rho),W_{c,\beta}(\rho,\eta)<\infty$, and $\zeta>0$,
there exist $G,H\in\mathrm L^\alpha_{\mathbb P}(\pi)$
with laws $\rho,\eta$, respectively, satisfying
\[
 \E[c(F_\omega,G_\omega)^\beta]
 \le W_{c,\beta}(\rho_0,\rho)^\beta+\zeta,
 \qquad
 \E[c(G_\omega,H_\omega)^\beta]
 \le W_{c,\beta}(\rho,\eta)^\beta+\zeta.
\]
\end{lemma}

\begin{proof}
The proof of \cite[Lem.~7.6.2]{BM} applies with
$\mathrm{GL}(m)$ replaced by $\mathrm L^\alpha(\pi)$.
Indeed, take
\[
 (\Omega,\mathscr F,\mathbb P)
 =
 \left(
 [0,1]\times\mathrm L^\alpha(\pi),\,
 \mathcal B([0,1])\otimes\mathcal B(\mathrm L^\alpha(\pi)),\,
 \operatorname{Leb}\times\rho_0
 \right)^{\mathbb N}
\]
and define $F_\omega=F_0$ when $\omega_0=(u,F_0)$.

Choose couplings of $(\rho_0,\rho)$ and $(\rho,\eta)$
whose $c^\beta$-costs are within $\zeta$ of the corresponding
infima. Glue them to obtain a probability on
$\mathrm L^\alpha(\pi)^3$ and disintegrate it with respect
to its first coordinate.
By Radon regularity, the three laws are concentrated on a common
countable union of compact subsets for $\delta_\alpha$.
This union is standard Borel, and its strong and uniform Borel
structures agree, as explained in Appendix~\ref{app:borel}.
The resulting probability kernel can therefore be realized by a
measurable map $h:[0,1]\times\mathrm L^\alpha(\pi)
       \to\mathrm L^\alpha(\pi)^2$.
Setting $(G_\omega,H_\omega)=h(u,F_0)$ realizes the glued
probability as the joint law of $(F_\omega,G_\omega,H_\omega)$.
Its two prescribed pair marginals give the asserted
laws and inequalities.
\end{proof}

\subsubsection{The top Lyapunov exponent}
\label{ss:top}
We first prove the assertion for $k=1$ within a fixed moment class.
Fix $\alpha,\beta\in (0,1]$ and $L<\infty$ such that
$\int\scrS^\beta\,d\rho_0\le L$.
By Lemma~\ref{lem:realization}, fix a Bernoulli probability
space $(\Omega,\mathscr F,\mathbb P)$ and
$F\in\mathrm L^\alpha_{\mathbb P}(\pi)$ with law $\rho_0$.
The hypotheses on $\rho_0$ imply that $F$ is quasi-irreducible,
\[
 \E[\scrS(F_\omega)^\beta]\le L,
 \qquad
 \lambda_1(\xi,F)>\lambda_2(\xi,F)
 \quad\text{for every }\xi\in\mathcal I(F^\pi).
\]
Let $r,C>0$ and $\gamma\in(0,1)$ be the constants in
Theorem~\ref{thm:bundle}. Consider
\[
 \mathcal U^\alpha_{\beta,L}
 =
 \left\{\rho:
 W_{\delta_+,\beta}(\rho,\rho_0)^\beta<r^\beta/4,\quad
 \int\scrS^\beta\,d\rho\le L\right\}.
\]
Fix $\rho,\rho'\in\mathcal U^\alpha_{\beta,L}$.
The triangle inequality for $W_{\delta_+,\beta}^\beta$ gives
\[
 W_{\delta_+,\beta}(\rho,\rho')^\beta
 \le W_{\delta_+,\beta}(\rho,\rho_0)^\beta
       +W_{\delta_+,\beta}(\rho_0,\rho')^\beta<r^\beta/2.
\]
For $0<\zeta<r^\beta/8$, apply Lemma~\ref{lem:realization}
with $c=\delta_+$.
There exist $G,H\in\mathrm L^\alpha_{\mathbb P}(\pi)$
with laws $\rho,\rho'$, respectively, such that
\[
 \mathrm d_{+,\beta}(F,G)^\beta\le W_{\delta_+,\beta}(\rho_0,\rho)^\beta+\zeta,
 \qquad
 \mathrm d_{+,\beta}(G,H)^\beta\le W_{\delta_+,\beta}(\rho,\rho')^\beta+\zeta.
\]
Consequently,
\[
 \mathrm d_{+,\beta}(F,G)^\beta<\frac{r^\beta}{4}+\zeta<r^\beta,
 \quad
 \mathrm d_{+,\beta}(F,H)^\beta
 \le\mathrm d_{+,\beta}(F,G)^\beta+\mathrm d_{+,\beta}(G,H)^\beta
 <\frac{3r^\beta}{4}+2\zeta<r^\beta.
\]
Moreover,
\[
 \E[\scrS(G_\omega)^\beta]
   =\int\scrS^\beta\,d\rho\le L,
 \qquad
 \E[\scrS(H_\omega)^\beta]
   =\int\scrS^\beta\,d\rho'\le L.
\]
Thus $G$ and $H$ satisfy the neighborhood and moment
conditions of Theorem~\ref{thm:bundle}.

For $\mu\in\mathcal I(\rho^\pi)=\mathcal I(G^\pi)$
and $\mu'\in\mathcal I((\rho')^\pi)=\mathcal I(H^\pi)$,
that theorem yields
\begin{align*}
 |\lambda_1(\mu,\rho)-\lambda_1(\mu',\rho')|
 &=|\lambda_1(\mu,G)-\lambda_1(\mu',H)| \le C\bigl(W_d(\mu,\mu')+\mathrm d_{+,\beta}(G,H)\bigr)^\gamma\\
 &\le C\bigl(W_d(\mu,\mu')
       +\bigl(W_{\delta_+,\beta}(\rho,\rho')^\beta+\zeta\bigr)^{1/\beta}\bigr)^\gamma.
\end{align*}
The probability space and the reference map $F$ are fixed,
so the constants are independent of $\rho,\rho',\zeta$
and of the chosen realizations.
Letting $\zeta\downarrow0$ proves~\eqref{eq:lawmain}
on $\mathcal U^\alpha_{\beta,L}$ for $k=1$.

\subsubsection{The intermediate Lyapunov exponents} Write $\Sigma_j(\mu,\rho)=\sum_{\ell=1}^j\lambda_\ell(\mu,\rho)$ for $j=1,\dots,m$.

\begin{lemma}\label{lem:partial-sums}
Fix $\alpha,\beta\in(0,1]$, $L>0$, and $i\in\{2,\dots,m-1\}$.
Let $\rho_0\in\mathrm{Prob}(\mathrm L^\alpha(\pi))$ satisfy
$\int\scrS^\beta\,d\rho_0\le L$. Assume that $(F\mapsto\wedge^i F)_*\rho_0$ is quasi-irreducible and $\lambda_i(\xi,\rho_0)>\lambda_{i+1}(\xi,\rho_0)$ for every $\xi\in\I(\rho_0^\pi)$. Then there exist $\varepsilon,C>0$ and $\gamma\in(0,1)$ such that
\begin{equation}\label{eq:partial-sum-holder}
 |\Sigma_i(\mu,\rho)-\Sigma_i(\mu',\rho')|
 \le C\bigl(W_d(\mu,\mu')+W_{\delta_+,\beta}(\rho,\rho')\bigr)^\gamma
\end{equation}
provided $\int\scrS^\beta\,d\rho,\int\scrS^\beta\,d\rho'\le L$,
$W_{\delta_+,\beta}(\rho,\rho_0),W_{\delta_+,\beta}(\rho',\rho_0)<\varepsilon$
and $\mu\in\I(\rho^\pi)$, $\mu'\in\I((\rho')^\pi)$.
\end{lemma}

\begin{proof}
For $F\in\mathrm L^\alpha(\pi)$, put
\begin{equation} \label{eq:law-normalize}
     \mathcal N_i(F)(x)=\frac{\wedge^iF(x)}{(1+\|F\|_\infty)^{i-1}},
 \qquad \rho_i=(\mathcal N_i)_*\rho.
\end{equation}
The normalized map covers $F^\pi$. Using the elementary estimate
$\|\wedge^i L-\wedge^i M\|     \le
        \sum_{j=0}^{i-1}
        \|L\|^j\|M\|^{i-1-j}\|L-M\|$ for linear maps \(L,M\) between Euclidean spaces, we get that
\[
 \|\wedge^iF-\wedge^iG\|_\infty
 \le i\max\{\|F\|_\infty,\|G\|_\infty\}^{i-1}\|F-G\|_\infty \quad \text{for $F,G\in \mathrm L^\alpha(\pi)$}.
\]
Suppose $a:=\|F\|_\infty \ge \|G\|_\infty:=b$. Hence $a-b\leq \|F-G\|_\infty$. Moreover, since $\|\wedge^i G\|_\infty \leq b^i$ and the derivative of
$t\mapsto (1+t)^{1-i}$ is $-\frac{i-1}{(1+t)^i}$,  applying the mean value theorem gives
\begin{align*}
 \|\mathcal N_i(F)-\mathcal N_i(G)\|_\infty
 &\le i\|F-G\|_\infty
       +b^i\bigl((1+b)^{1-i}-(1+a)^{1-i}\bigr)\\
 &\le i\|F-G\|_\infty
       +(i-1)\frac{b^i}{(1+b)^i}(a-b) \le(2i-1)\|F-G\|_\infty.
\end{align*}
The other ordering is identical. Since the base maps are unchanged,
\begin{equation}\label{eq:bundle-normalized-cost}
 \delta_+(\mathcal N_i(F),\mathcal N_i(G))
 \le(2i-1)\delta_+(F,G).
\end{equation}
Furthermore,
\begin{align*}
 \|\mathcal N_i(F)\|_\infty&\le \|F\|_\infty, \quad
 [\mathcal N_i(F)]_\alpha \le i[F]_\alpha, \quad
 \|\mathcal N_i(F)^{-1}\|_\infty
 \le(1+\|F\|_\infty)^{i-1}\|F^{-1}\|_\infty^i.
\end{align*}
Hence, for a constant $C_i$ depending only on $i$,
\begin{equation}\label{eq:bundle-normalized-size}
 \scrS(\mathcal N_i(F))\le C_i\scrS(F)^{2i-1}.
\end{equation}
In particular, setting $\beta_i=\beta/(2i-1)$, we obtain $\int\scrS^{\beta_i}\,d\rho_i
 \le C_i^{\beta_i}L$. Pushing couplings forward in~\eqref{eq:bundle-normalized-cost}
and using~\eqref{eq:transport-exponent-comparison} with $\beta_i\le\beta$ gives
\begin{equation}\label{eq:bundle-normalized-transport}
 W_{\delta_+,\beta_i}(\rho_i,\rho'_i)
 \le(2i-1)W_{\delta_+,\beta}(\rho,\rho').
\end{equation}
The top exponent of $(F\mapsto\wedge^iF)_*\rho_0$ is $\Sigma_i$,
and the gap between its first two exponents is
$\lambda_i-\lambda_{i+1}>0$.  Since the scalar factor of $\mathcal N_i(F)$ is
independent of $x$, this normalization of $\wedge^i F$ preserves the projective
dynamics. Thus, the reference law $\rho_{0,i}=(\mathcal N_i)_*\rho_0$
is quasi-irreducible and has a simple top exponent by hypothesis on the induced $i$-th exterior-power law. Therefore, the already proved case $k=1$ in \S\ref{ss:top} applies to $\rho_{0,i}$,
with moment parameters $\beta_i>0$ and   $C_i^{\beta_i}L<\infty$.
After reducing the neighborhood of $\rho_0$ using
\eqref{eq:bundle-normalized-transport}, it gives a locally
uniform H\"older estimate for
$\Lambda_i(\mu,\rho):=\lambda_1(\mu,\rho_i)$.
The base law is unchanged, so the stationary probabilities in
this application are precisely those of $\rho^\pi$.

Multiplying the scalar factors along a product gives
\[
 \mathcal N_i(F_n)\circ\cdots\circ\mathcal N_i(F_1)
 =
 \frac{\wedge^i(F_n\circ\cdots\circ F_1)}
      {\prod_{\ell=1}^n(1+\|F_\ell\|_\infty)^{i-1}}.
\]
Taking logarithms, integrating, and dividing by $n$ yields
\begin{equation}\label{eq:bundle-normalized-exponent}
 \Lambda_i(\mu,\rho)
 =\Sigma_i(\mu,\rho)
   -(i-1)\int\log(1+\|F\|_\infty)\,d\rho(F).
\end{equation}
The last integral is finite under the moment assumption.
Moreover, since $\log(1+t)\le t^\beta/\beta$,
\[
 |\log(1+\|F\|_\infty)-\log(1+\|G\|_\infty)|
 \le\log(1+\|F-G\|_\infty)
 \le\beta^{-1}\delta_+(F,G)^\beta.
\]
Integrating against a coupling and taking its infimum bounds the
variation of this integral by $\beta^{-1}W_{\delta_+,\beta}(\rho,\rho')^\beta$.
Put $R:=W_d(\mu,\mu')+W_{\delta_+,\beta}(\rho,\rho')$.
Subtracting~\eqref{eq:bundle-normalized-exponent} at the two pairs
and using the H\"older estimate for $\Lambda_i$ with constant $\gamma_i\in (0,1)$, $C_i>0$ gives
\[
 |\Sigma_i(\mu,\rho)-\Sigma_i(\mu',\rho')|
 \le C_iR^{\gamma_i}+(i-1)\beta^{-1}R^\beta.
\]
For $R\le1$, this proves~\eqref{eq:partial-sum-holder} with
$\gamma=\min\{\gamma_i,\beta\}\in(0,1)$.
On the other hand,
\begin{equation} \label{eq:moment-exponent-bound}
 |\lambda_\ell(\mu,\rho)|
 \le \int\log\mathcal S_\alpha(F)\,d\rho(F)
 \le \beta^{-1}\log L,
 \qquad \ell=1,\dots, m.
\end{equation}
Summing over $\ell=1,\dots,i$ yields $|\Sigma_i(\mu,\rho)|\le i\beta^{-1}\log L$, and the same bound holds for $|\Sigma_i(\mu',\rho')|$. Consequently, for $R>1$, we have $R^\gamma >1$ and hence
\[
 |\Sigma_i(\mu,\rho)-\Sigma_i(\mu',\rho')|
 \le |\Sigma_i(\mu,\rho)|+|\Sigma_i(\mu',\rho')|
 \le 2i\beta^{-1}\log L
 \le (2i\beta^{-1}\log L)R^\gamma.
\]
This yields~\eqref{eq:partial-sum-holder} also for $R>1$ and completes the proof.
\end{proof}

 Let $k\in \{2,\dots,m-1\}$. Under the hypotheses of Theorem~\ref{thm:distribution}, Lemma~\ref{lem:partial-sums} applies for $i\in J_k=\{k-1,k\}$ with $i\ge2$; the case $i=1$ is \S\ref{ss:top}. Hence, since $\lambda_k=\Sigma_k-\Sigma_{k-1}$, there are constants $C_k,C_{k-1}>0$ and $\gamma_k,\gamma_{k-1}\in(0,1)$ such that
\begin{align*}
     |\lambda_k(\mu,\rho)-\lambda_k(\mu',\rho')|
 &\le|\Sigma_k(\mu,\rho)-\Sigma_k(\mu',\rho')|+|\Sigma_{k-1}(\mu,\rho)-\Sigma_{k-1}(\mu',\rho')| \\
 & \le C_{k} (W_d(\mu,\mu')+W_{\delta_+,\beta}(\rho,\rho'))^{\gamma_k} + C_{k-1} (W_d(\mu,\mu')+W_{\delta_+,\beta}(\rho,\rho'))^{\gamma_{k-1}}.
\end{align*}
Taking the smaller H\"older exponent for distances at most one, and using~\eqref{eq:moment-exponent-bound} for larger distances, gives~\eqref{eq:lawmain}.

\subsubsection{The bottom Lyapunov exponent}

The sum of all exponents satisfies a global H\"older estimate
on each moment class, independently of any quasi-irreducibility or simplicity hypothesis.

\begin{proposition}\label{prop:determinant-holder}
Fix $\alpha,\beta\in (0,1]$ and $L>0$ and put
$\kappa=\frac{\alpha\beta}{4}$. Then there is $C>0$ such~that
\begin{equation*}
 |\Sigma_m(\mu,\rho)-\Sigma_m(\mu',\rho')|
 \le C\bigl(W_d(\mu,\mu')+W_{\delta_+,\beta}(\rho,\rho')\bigr)^\kappa
\end{equation*}
for all laws $\rho,\rho'$ with
$\int\scrS^\beta\,d\rho,\int\scrS^\beta\,d\rho'\le L$,
and  $\mu\in\I(\rho^\pi)$, $\mu'\in\I((\rho')^\pi)$.
\end{proposition}

\begin{proof}
For $F\in\mathrm L^\alpha(\pi)$, put $J_F(x)=\|\wedge^mF(x)\|>0$, which is the absolute determinant between the Euclidean fibers. Since $\wedge^m\mathcal E$
has rank one, its norm is multiplicative. Thus,
\begin{equation*}
 \Sigma_m(\mu,\rho)
 =\int\log J_F(x)\,d\rho(F)\,d\mu(x) \quad \text{for any $\mu\in \I(\rho^\pi)$}.
\end{equation*}

Set $\theta=\beta/4$.
For $F,G\in\mathrm L^\alpha(\pi)$, write
$R=\scrS(F)+\scrS(G)$. The $m$ positive singular values $\sigma_\ell(F,x)$ satisfy
\[
 J_F(x)=\prod_{\ell=1}^m\sigma_\ell(F,x),
 \qquad
 \sigma_\ell(F,x),\sigma_\ell(G,y)\ge R^{-1}.
\]
By Weyl's perturbation inequality for singular values
\[
 |\sigma_\ell(F,x)-\sigma_\ell(G,y)|
 \le\|F(x)-G(y)\|
 \le\|F-G\|_\infty+[G]_\alpha d(x,y)^\alpha.
\]
Using
\[
 |\log u-\log v|
 =\log\left(1+\frac{|u-v|}{\min\{u,v\}}\right),
 \qquad
 \log(1+t)\le\frac{t^\theta}{\theta}
\]
we obtain
\begin{equation}\label{eq:determinant-pointwise}
 \begin{split}
 |\log J_F(x)-\log J_G(y)|
 &\le m\log\left(1+
       R\bigl(\|F-G\|_\infty+[G]_\alpha d(x,y)^\alpha\bigr)
              \right)\\
 &\le\frac m\theta R^{2\theta}
       \bigl(\delta_+(F,G)^\theta+d(x,y)^{\alpha\theta}\bigr).
 \end{split}
\end{equation}
Let $\Gamma\in\Pi(\rho,\rho')$ and
$\Upsilon\in\Pi(\mu,\mu')$.
Since $\beta\le1$ and $\scrS\ge1$,
$
 \int R^\beta\,d\Gamma
 \le\int\scrS^\beta\,d\rho+\int\scrS^\beta\,d\rho'
 \le2L$.
Applying Cauchy--Schwarz to~\eqref{eq:determinant-pointwise}
with the product $\Gamma\times\Upsilon$ and using that $4\theta=\beta$, $2\theta\le\beta$,  $2\alpha\theta\le1$ and
Jensen's inequality, we get
\begin{align*}
 |\Sigma_m(\mu,\rho)-\Sigma_m(\mu',\rho')| &\le\frac m\theta(2L)^{1/2}
   \left(
       \left(\int\delta_+(F,G)^{2\theta}\,d\Gamma\right)^{1/2}
       +\left(\int d(x,y)^{2\alpha\theta}
                                      \,d\Upsilon\right)^{1/2}
   \right)\\
 &\le\frac m\theta(2L)^{1/2}
   \left(
       \left(\int\delta_+(F,G)^\beta\,d\Gamma\right)^{\theta/\beta}
       +\left(\int d(x,y)\,d\Upsilon\right)^{\alpha\theta}
   \right).
\end{align*}
Taking the infima over both couplings proves
\[
 |\Sigma_m(\mu,\rho)-\Sigma_m(\mu',\rho')|
 \le C\bigl(
       W_d(\mu,\mu')^{\alpha\theta}+W_{\delta_+,\beta}(\rho,\rho')^\theta\bigr)
\]
for $C=m(2L)^{1/2}/\theta$. For a combined distance at most one, the right-hand side is
bounded by a constant times
$(W_d(\mu,\mu')+W_{\delta_+,\beta}(\rho,\rho'))^{\alpha\theta}$.
For larger distances, use again the bound~\eqref{eq:moment-exponent-bound}. This proves the proposition.
\end{proof}

When $k=m$, Lemma~\ref{lem:partial-sums} (or \S\ref{ss:top} if $m=2$) gives~\eqref{eq:partial-sum-holder}
for $\Sigma_{m-1}$. Proposition~\ref{prop:determinant-holder} also gives it  for $\Sigma_m$. Thus, since
\[
 |\lambda_m(\mu,\rho)-\lambda_m(\mu',\rho')|
 \le|\Sigma_m(\mu,\rho)-\Sigma_m(\mu',\rho')|+|\Sigma_{m-1}(\mu,\rho)-\Sigma_{m-1}(\mu',\rho')|,
 \]
after adjusting
the constants and taking the smaller H\"older exponent,~\eqref{eq:lawmain} holds for $k=m$.

\subsubsection{Robustness and the strong topology}

For $k=1$, the robustness assertion follows directly from
Theorem~\ref{thm:bundle} and Lemma~\ref{lem:realization}:
a law sufficiently close to $\rho_0$ in $W_{\delta_+,\beta}$
within the moment class can be realized by a random bundle
map sufficiently close to the fixed realization $F$ in~$\mathrm d_{+,\beta}$. Quasi-irreducibility and the simple top
exponent depend only on its law.

For $k\in\{2,\dots,m\}$, the index $i=1$, when present in $J_k$, is covered by the preceding argument. For $i\in J_k$ with $i\ge2$, apply the above conclusions to the reference
law $\rho_{0,i}=(\mathcal N_i)_*\rho_0$  in~\eqref{eq:law-normalize}.
Estimates~\eqref{eq:bundle-normalized-size}
and~\eqref{eq:bundle-normalized-transport} place the laws
$\rho_i=(\mathcal N_i)_*\rho$ in its prescribed moment class and neighborhood.
Thus each $\rho_i$ remains quasi-irreducible with a simple
top exponent over every stationary base probability.
Normalization preserves quasi-irreducibility and the gap
$\lambda_i-\lambda_{i+1}$, so the same conclusions hold
for $(F\mapsto\wedge^iF)_*\rho$.
Taking a common neighborhood for the finitely many values
of $i$ proves persistence of the quasi-irreducibility and simplicity hypotheses.

Finally, suppose only that
$\int\scrS^\beta\,d\rho_0<\infty$ for some $0<\beta\le1$, and put
$L_0=\int\scrS^\beta\,d\rho_0+1$. By Lemma~\ref{lem:moment-control}, the unit
$W_{\delta_\alpha}$-ball about $\rho_0$ lies in
$\{\rho:\int\scrS^\beta\,d\rho\le L_0\}$.
Apply the moment class conclusions just proved with parameters
$0<\beta\le1$ and $L_0<\infty$. Since $W_{\delta_+,\beta}\le W_{\delta_\alpha}$,
a sufficiently small $W_{\delta_\alpha}$-ball lies in
their common neighborhood. This proves the strong-topology
assertion, including robustness, and completes the proof
of Theorem~\ref{thm:distribution}.

\section{Proof of Theorem~\ref{thm:bundle}}\label{sec:proof}
  We begin with the following lemma.

\begin{lemma}\label{lem:pathwise}
For $G,H\in\mathrm{L}^\alpha_{\mathbb P}(\pi)$ with $\alpha \in (0,1]$ and $n\ge1$, set
\[
 U_n=U_n(\omega):=\prod_{i=0}^{n-1}\bigl(\scrS(G_{\omega_i})+\scrS(H_{\omega_i})\bigr)
 \qquad\text{and}\qquad
 S_n=S_n(\omega):=\sum_{i=0}^{n-1}\delta_+(G_{\omega_i},H_{\omega_i}).
\]
Then for $\mathbb P$-a.e.~$\omega\in\Omega$ and every $x,y\in X$ and unit vectors $v\in\mathcal E_x$ and $w\in\mathcal E_y$,
\begin{gather*}
U_n^{-1}\le\|G_\omega^n(x)v\|,\|H_\omega^n(y)w\|\le U_n \\
 \|G^n_\omega(x)-H_\omega^n(y)\|\le nU_n^{1+\alpha}\bigl(d(x,y)+S_n\bigr)^\alpha+U_nS_n \\ %
 \bigl|\log\|G_\omega^n(x)v\|-\log\|H_\omega^n(y)w\|\bigr|
 \le\min\Bigl\{U_n\|G^n_\omega(x)-H_\omega^n(y)\|+U_n^2\|v-w\|,\; 2\log U_n\Bigr\}.
\end{gather*}
\end{lemma}
\begin{proof}
Fix $n\ge1$ and let $\omega=(\omega_i)_{i\ge0}\in\Omega$ belong to the full $\mathbb P$-measure set on which $G_{\omega_i},H_{\omega_i}\in\mathrm L^\alpha(\pi)$ and $\pi\circ G_{\omega_i}=g_{\omega_i}\circ\pi$, $\pi\circ H_{\omega_i}=h_{\omega_i}\circ\pi$ for all $0\le i<n$. Define
\[
 r_i=\scrS(G_{\omega_i})+\scrS(H_{\omega_i}),
 \qquad
 e_i=\delta_+(G_{\omega_i},H_{\omega_i}),
\]
so that $U_n=\prod_{i=0}^{n-1}r_i$ and $S_n=\sum_{i=0}^{n-1}e_i$. Notice that $r_i\ge4$ and thus $U_n\ge4$.

Let $x,y\in X$ and write $x_i=g_\omega^i(x)$, $y_i=h_\omega^i(y)$, $d_i=d(x_i,y_i)$, so $d_0=d(x,y)$. Inserting $g_{\omega_i}(y_i)$ between the two next positions gives
\[
 d_{i+1}\le\Lip(g_{\omega_i})d_i+e_i\le r_id_i+e_i.
\]
Substituting repeatedly and using $r_k\ge1$ gives
\[
 d_j\le\Bigl(\prod_{k=0}^{j-1}r_k\Bigr)d_0+\sum_{i<j}e_i\prod_{i<k<j}r_k
 \le U_n\bigl(d(x,y)+S_n\bigr)
 \qquad(0\le j\le n).
\]
For the following calculations, we write $G_{\omega_i}(x_i)$ and $H_{\omega_i}(y_i)$ as operators on a common Euclidean space. To do this, we use the family of linear isometric embeddings $i_z:\mathcal E_z\hookrightarrow\mathbb R^D$ in Appendix~\ref{sec:embedding} and define
\[
 P_i=i_{x_{i+1}}G_{\omega_i}(x_i)i_{x_i}^*,
 \qquad
 Q_i=i_{y_{i+1}}H_{\omega_i}(y_i)i_{y_i}^*.
\]
Inserting $i_{g_{\omega_i}(y_i)}G_{\omega_i}(y_i)i_{y_i}^*$ between $P_i$ and $Q_i$, the definition of the H\"older seminorm and~\eqref{eq:embednorm} give
\[
 \|P_i-Q_i\|
 \le[G_{\omega_i}]_\alpha d_i^\alpha+\|G_{\omega_i}-H_{\omega_i}\|_\infty
 \le r_id_i^\alpha+e_i
 \le r_iU_n^\alpha\bigl(d(x,y)+S_n\bigr)^\alpha+e_i.
\]
Since $i_z^*i_z=\mathrm{id}_{\mathcal E_z}$,
\[
 P:=P_{n-1}\cdots P_0=i_{g_\omega^n(x)}G_\omega^n(x)i_x^*
 \qquad\text{and}\qquad
 Q:=Q_{n-1}\cdots Q_0=i_{h_\omega^n(y)}H_\omega^n(y)i_y^*,
\]
and by the convention in Appendix~\ref{sec:embedding}, $\|G_\omega^n(x)-H_\omega^n(y)\|=\|P-Q\|$. Moreover, since $\|P_i\|\le\scrS(G_{\omega_i})\le r_i$, $\|Q_i\|\le\scrS(H_{\omega_i})\le r_i$, and by the telescoping identity $P-Q=\sum_{i<n}P_{n-1}\cdots P_{i+1}(P_i-Q_i)Q_{i-1}\cdots Q_0$, we obtain
\begin{align*}
 \|G_\omega^n(x)-H_\omega^n(y)\|
 &=\|P-Q\|
 \le\sum_{i=0}^{n-1}\frac{U_n}{r_i}\Bigl(r_iU_n^\alpha\bigl(d(x,y)+S_n\bigr)^\alpha+e_i\Bigr) \\
 &\le nU_n^{1+\alpha}\bigl(d(x,y)+S_n\bigr)^\alpha+U_nS_n.
\end{align*}

Next, let $v\in\mathcal E_x$ and $w\in\mathcal E_y$ be unit vectors, and put $\tilde v=i_xv$, $\tilde w=i_yw$. Then $\|\tilde v\|=\|\tilde w\|=1$, $\|P\tilde v\|=\|G_\omega^n(x)v\|$, $\|Q\tilde w\|=\|H_\omega^n(y)w\|$, and $\|Q\|\le U_n$. Moreover, each step $G_{\omega_i}(x_i)$ and its inverse have norm at most $r_i$ (and similarly for $H_{\omega_i}(y_i)$), so
\[
 U_n^{-1}\le\|G_\omega^n(x)v\|,\;\|H_\omega^n(y)w\|\le U_n.
\]
In particular, $\bigl|\log\|G_\omega^n(x)v\|-\log\|H_\omega^n(y)w\|\bigr|\le2\log U_n$. On the other hand, as $|\log b_1-\log b_2|\le|b_1-b_2|/\min\{b_1,b_2\}$, $|\|P\tilde v\|-\|Q\tilde w\||\le\|P\tilde v-Q\tilde w\|$, and $\|\tilde v-\tilde w\|=\|v-w\|$, we obtain
\begin{align*}
 \bigl|\log\|G_\omega^n(x)v\|-\log\|H_\omega^n(y)w\|\bigr|
 &\le U_n\|P\tilde v-Q\tilde w\|
  \le U_n\bigl(\|P-Q\|\,\|\tilde v\|+\|Q\|\,\|\tilde v-\tilde w\|\bigr)\\
 &\le U_n\|G_\omega^n(x)-H_\omega^n(y)\|+U_n^2\|v-w\|.
\end{align*}
Combining both bounds completes the proof.
\end{proof}

Fix  $\alpha \in [0,1]$, $\beta  \in (0,1]$ and  $L<\infty$ such that $ \E[\scrS(F_\omega)^\beta]\le L$
and consider perturbations $G$ in the moment class
\[
 \mathcal C^{\alpha}_{\beta,L}
 :=
 \left\{
 G\in\mathrm L^\alpha_{\mathbb P}(\pi):
 \mathbb E[\scrS(G_\omega)^\beta]\le L
 \right\}.
\]
Write $g=G^\pi$ for the base map covered by $G$. Let
$\hat G_\omega(x,[v])=(g_\omega(x),[G_\omega(x)v])$ on
$\hat{\mathcal E}=\mathrm P(\mathcal E)$, and put
$\hat P_G\Phi=\E[\Phi\circ \hat G_\omega]$. For unit $v\in \mathcal E_x$ and $n\geq 1$, define
\begin{equation}\label{eq:pot}
 \phi_G(x,[v])=\E\big[\log\|G_\omega(x)v\|\big],\quad
 \phi_{G,n}(x,[v])=\EE\big[\log\|G_\omega^n(x)v\|\big ]
       =\sum_{j=0}^{n-1}\hat P_G^j\phi_G(x,[v]).
\end{equation}
Let $\sigma_x$ be the probability on
$\hat{\mathcal E}_x$ induced by normalized spherical
measure. Define
\begin{equation}\label{eq:Hdefinition}
 \mathcal H_{G,n}(x)
 =
 \int\hat P_G^n\phi_G(x,[v])\,d\sigma_x([v]),
 \qquad n\ge0.
\end{equation}

\begin{lemma}\label{lem:words}
For  $G,H\in \mathcal{C}^\alpha_{\beta,L}$ with $\alpha\in (0,1]$, there are $a,C>0$ and $0<\eta\le\alpha$ depending only on the moment class and the bundle geometry such that for any $n\ge1$,
\begin{gather*}
 \norm{\phi_{G,n}-\phi_{H,n}}_\infty\le Ce^{an}\mathrm d_{+,\beta}(G,H)^\eta, \quad
 \norm{\mathcal H_{G,n}-\mathcal H_{H,n}}_\infty\le Ce^{an}\mathrm d_{+,\beta}(G,H)^\eta \quad \text{and} \\[0.2cm] %
 [\mathcal H_{G,n}]_{\eta} :=\sup_{x\not= y} \frac{|\mathcal H_{G,n}(x)-\mathcal H_{G,n}(y)|}{d(x,y)^\eta}\le Ce^{an}.
\end{gather*}
\end{lemma}
\begin{proof}
Fix $n\ge1$ and let $U_n,S_n$ be as in Lemma~\ref{lem:pathwise}. By subadditivity, $\EE[S_n^\beta]\le n\mathrm{d}_{+,\beta}(G,H)^\beta$. Choose
\[
 \tau=\beta/24, \quad \xi=\beta/8, \quad q=2(3\tau+\xi), \quad \eta=\alpha\tau.
\]
In particular $0<q\le \beta/2\leq 1$ and $2\eta\le\beta$. Jensen gives
$\EE[\scrS(G_\omega)^q]\le\EE[\scrS(G_\omega)^\beta]^{q/\beta}\le L^{q/\beta}$, and the
same holds for $H$. Because $q\le1$,
\[
 \E\bigl[(\scrS(G_{\omega_i})+\scrS(H_{\omega_i}))^q\bigr]
 \le \E\bigl[\scrS(G_{\omega_i})^q+\scrS(H_{\omega_i})^q\bigr]
 \le 2L^{q/\beta}:=K.
\]
The variables $\scrS(G_{\omega_i})+\scrS(H_{\omega_i})$ are independent across time, so $\E[U_n^q]\le K^n$.

Fix $x\in X$ and a unit vector $v\in\mathcal E_x$. Applying Lemma~\ref{lem:pathwise} with $y=x$ and $w=v$ (so $d(x,y)=0$ and $\|v-w\|=0$), we have for $\mathbb P$-a.e.~$\omega$,
\[
 \|G_\omega^n(x)-H_\omega^n(x)\|\le nU_n^{1+\alpha}S_n^\alpha+U_nS_n.
\]
For $S_n\le1$ this bound is at most $2nU_n^{1+\alpha}S_n^\alpha$, so~ Lemma~\ref{lem:pathwise} yields
\begin{equation}\label{eq:pathbounda}
 Z:=\bigl|\log\|G_\omega^n(x)v\|-\log\|H_\omega^n(x)v\|\bigr|
 \le \min\{2nU_n^3 S_n^\alpha,\, 2\log U_n\}.
\end{equation}
For $S_n>1$,  since $U_n\ge4$, the bound $2\log U_n \leq 2n U_n^3S_n^\alpha$ implies~\eqref{eq:pathbounda} as well.

If $Z\le b_1,b_2$ then $Z\le b_1^\tau b_2^{1-\tau}$. Also there is a constant $C_{\xi,\tau}>0$ such that $(\log r)^{1-\tau}\le C_{\xi,\tau}r^\xi$ for $r\ge1$, by maximizing $y^{1-\tau}e^{-\xi y}$ on $y\ge0$. Applying these facts to~\eqref{eq:pathbounda} gives
\[
 Z\le (2nU_n^3S_n^\alpha)^\tau(2\log U_n)^{1-\tau}
 \le Cn^\tau U_n^{3\tau+\xi}S_n^\eta,
 \qquad\text{where } C:=2C_{\xi,\tau}.
\]
Then Cauchy--Schwarz and Jensen, with $\EE[S_n^{2\eta}]^{1/2}\le\EE[S_n^\beta]^{\eta/\beta}$, give
\begin{align*}
 \EE[Z] &\le C n^\tau\EE[U_n^{3\tau+\xi} S_n^\eta]
 \le Cn^\tau \EE[U_n^q]^{1/2}\EE[S_n^{2\eta}]^{1/2}
 \le C n^\tau K^{n/2}n^{\eta/\beta}\mathrm{d}_{+,\beta}(G,H)^\eta \\
 &= C e^{(\tau+\eta/\beta)\log n}\,e^{(\frac{1}{2}\log K)n}\mathrm{d}_{+,\beta}(G,H)^{\eta}
 \le C e^{an}\mathrm{d}_{+,\beta}(G,H)^\eta,
\end{align*}
where $a=\tau+\eta/\beta+\tfrac12\log K$, since $\log n\le n$. Since
\[
 \|\phi_{G,n}-\phi_{H,n}\|_\infty
 =\sup_{(x,[v])}\bigl|\EE\bigl[\log\|G_\omega^n(x)v\|-\log\|H_\omega^n(x)v\|\bigr]\bigr|
 \le\sup_{(x,[v])}\EE[Z],
\]
where $v$ denotes a unit representative of $[v]$, this estimate proves the first inequality of the lemma. Moreover, since $\hat P_G^n\phi_G-\hat P_H^n\phi_H=(\phi_{G,n+1}-\phi_{H,n+1})-(\phi_{G,n}-\phi_{H,n})$ by~\eqref{eq:pot},
\begin{align*}
 \|\mathcal H_{G,n}-\mathcal H_{H,n}\|_\infty
 &\le\sup_{x}\int\bigl|\hat P_G^n\phi_G(x,[v])-\hat P_H^n\phi_H(x,[v])\bigr|\,d\sigma_x([v])\\
 &\le Ce^{a(n+1)}\mathrm{d}_{+,\beta}(G,H)^\eta+Ce^{an}\mathrm{d}_{+,\beta}(G,H)^\eta
  =C(e^a+1)e^{an}\mathrm{d}_{+,\beta}(G,H)^\eta,
\end{align*}
which proves the second bound after increasing $C$.

To prove the last inequality, shrink the finite trivializing cover $U_1,\ldots,U_r$ of Appendix~\ref{sec:embedding} if necessary so that each $z\mapsto i_z\circ\tau_{j,z}^{-1}$ is Lipschitz on $U_j$ with a common constant $C_{\mathrm{fr}}\ge1$ and let $0<\ell\le1$ be a Lebesgue number for this cover. If $d_0:=d(x,y)<\ell$, then $x,y\in U_j$ for some $j$. For any $u\in\mathbb R^m$ with $\|u\|=1$, set $u_x:=\tau_{j,x}^{-1}(u)\in\mathcal E_x$ and $u_y:=\tau_{j,y}^{-1}(u)\in\mathcal E_y$, so that
\[
 \|u_x\|=\|u_y\|=1
 \qquad\text{and}\qquad
 \|u_x-u_y\|\le C_{\mathrm{fr}}d_0.
\]
Applying Lemma~\ref{lem:pathwise} with $H=G$ (so $S_n=0$) and $v=u_x$, $w=u_y$ gives $$\|G_\omega^n(x)-G_\omega^n(y)\|\le nU_n^{1+\alpha}d_0^\alpha.$$ Since $U_n\ge1$ and $d_0\le d_0^\alpha$ (as $d_0\le1$), Lemma~\ref{lem:pathwise} yields
\[
 Z':=\bigl|\log\|G_\omega^n(x)u_x\|-\log\|G_\omega^n(y)u_y\|\bigr|
 \le \min\{(1+C_{\mathrm{fr}})nU_n^3 d_0^\alpha, \, 2\log U_n\}.
\]
Interpolating with the same $\tau,\xi,q,\eta$ as above and applying Cauchy--Schwarz with $1$ in place of $S_n^\eta$ (so $\EE[U_n^{3\tau+\xi}]=\EE[U_n^{q/2}]\le\EE[U_n^q]^{1/2}\le K^{n/2}$) yields
\begin{equation}\label{eq:spatialword}
 |\phi_{G,n}(x,[u_x])-\phi_{G,n}(y,[u_y])|
 \le\EE[Z']
 \le C'e^{an}d(x,y)^\eta
 \qquad\text{for } n\ge 1,\ d(x,y)<\ell,
\end{equation}
where $C'=2\big(\frac{1+C_{\mathrm{fr}}}{2}\big)^\tau C_{\xi,\tau}$.

Let $\sigma$ be the normalized spherical measure on the unit sphere in $\mathbb R^m$. Since $u\mapsto[\tau_{j,z}^{-1}(u)]$ pushes $\sigma$ forward to $\sigma_z$ on $\mathrm P(\mathcal E_z)$ for $z\in U_j$ and $\hat P_G^n\phi_G=\phi_{G,n+1}-\phi_{G,n}$, using~\eqref{eq:spatialword} at times $n+1$ and $n$ gives, for $d(x,y)<\ell$,
\begin{align*}
 |\mathcal H_{G,n}(x)-\mathcal H_{G,n}(y)|
 &\le\int\bigl|\hat P_G^n\phi_G(x,[u_x])-\hat P_G^n\phi_G(y,[u_y])\bigr|\,d\sigma(u)\\
 &\le C'(e^{a(n+1)}+e^{an})d(x,y)^\eta
  =C'(e^a+1)e^{an}d(x,y)^\eta.
\end{align*}
For $d(x,y)\ge\ell$, using $\|\mathcal H_{G,n}\|_\infty\le\|\phi_G\|_\infty\le\EE[\log\scrS(G_\omega)]\le\frac{\log L}{\beta}=:B$ (and $e^{an}\ge1$ since $a>0$) gives
\[
 |\mathcal H_{G,n}(x)-\mathcal H_{G,n}(y)|
 \le2B\le2B\ell^{-\eta}e^{an}d(x,y)^\eta.
\]
Both estimates above conclude the required last inequality after increasing the constant $C$ if necessary. Notice that this constant only depends on the moment class and the bundle geometry.
\end{proof}

We use the vertical distance on $\hat{\mathcal E}=\mathrm{P}(\mathcal E)$ given by
 \[
 d_{\mathrm{vert}}((x,[v]),(y,[w]))
 =
 \begin{cases}
  \frac{\|v\wedge w\|}{\|v\|\,\|w\|},&x=y,\\
  1,&x\ne y.
 \end{cases}
\]
This is the angular distance used in~\cite{BNM}. For a projective linear bundle map $\hat A:\hat{\mathcal {E}} \to \hat{\mathcal{E}}$, its local vertical
Lipschitz constant at $z$ is
\[
 L^{\mathrm{vert}}\hat A(z)
 :=
 \limsup_{\substack{(z_1,z_2)\to (z,z) \\  z_1\ne z_2}}
 \frac{d_{\mathrm{vert}}(\hat A(z_1),
                         \hat A(z_2))}
      {d_{\mathrm{vert}}(z_1,z_2)}.
\]
This quantity is exactly the local Lipschitz constant of the restriction of \(\hat A\)  between fibers, which is a smooth map and thus
\[
        L^{\rm vert}\hat A(x,[v])
        =
        \|D\widehat{A(x)}([v])\|.
\]
We also write
\[
 \Lip_{\mathrm{vert}}(\hat A)
 :=
 \sup_{\substack{z\ne z'\\ \hat\pi(z)=\hat\pi(z')}}
 \frac{d_{\mathrm{vert}}(\hat A(z),\hat A (z'))}
      {d_{\mathrm{vert}}(z,z')} = \sup_{z\in \hat{\mathcal{E}}} L^{\rm vert}\hat A (z).
\]
In what follows, given $F\in \mathcal{C}^\alpha_{\beta,L}$, all
$\mathrm{d}_{+,\beta}$-neighborhoods of $F$ are relative to this moment class:
\[
 \mathcal{C}^\alpha_{\beta,L}(F,\varepsilon)
 :=
 \left\{
 G\in\mathcal{C}^\alpha_{\beta,L}:
 \mathrm d_{+,\beta}(F,G)<\varepsilon
 \right\} \quad \text{for $\varepsilon>0$.}
\]

\begin{proposition}\label{prop:vertical}
Let $F\in\mathcal{C}^0_{\beta,L}$, and assume that for some $N_0\ge1$, $\kappa_0\in(0,1]$ and $q_0\in(0,1)$,
\[
 \EE\!\left[
 d_{\mathrm{vert}}(\hat F_\omega^{N_0}(z),\hat F_\omega^{N_0}(z'))^{\kappa_0}
 \right]
 \le q_0\,d_{\mathrm{vert}}(z,z')^{\kappa_0}
 \quad \text{for every $z,z'$ with $\hat\pi(z)=\hat\pi(z')$.}
\]
Then there exist $\varepsilon>0$, $N\ge1$, $\kappa_*\in(0,1]$, and $q_*\in(0,1)$ such that for any $0<\kappa\le\kappa_*$
\begin{equation}\label{eq:uniform-local-vertical}
 \sup_{z\in\hat{\mathcal E}}
 \EE\!\left[
 \bigl(L^{\mathrm{vert}}\hat G_\omega^N(z)\bigr)^\kappa
 \right]
 \le q_*^{\kappa/\kappa_*} \quad \text{for every $G\in\mathcal{C}^0_{\beta,L}(F,\varepsilon)$.}
\end{equation}
In particular,
\[
 \EE\!\left[
 d_{\mathrm{vert}}(\hat G_\omega^N(z),\hat G_\omega^N(z'))^\kappa
 \right]
 \le q_*^{\kappa/\kappa_*}\,d_{\mathrm{vert}}(z,z')^\kappa \quad \text{whenever $\hat\pi(z)=\hat\pi(z')$.}
\]
\end{proposition}

\begin{proof}
Set $\kappa_*:=\min\{\kappa_0,\beta/8\}$ and $a:=q_0^{\kappa_*/\kappa_0}<1$. By Jensen's inequality and independence across blocks of length $N_0$,
\begin{equation}\label{eq:reference-pair-blocks}
 \EE\!\left[
 d_{\mathrm{vert}}(\hat F_\omega^{kN_0}(z),\hat F_\omega^{kN_0}(z'))^{\kappa_*}
 \right]
 \le a^k d_{\mathrm{vert}}(z,z')^{\kappa_*}
 \quad \text{for $k\ge1$ and  $\hat\pi(z)=\hat\pi(z')$}.
\end{equation}
Fix $z=(x,[v])\in\hat{\mathcal E}$ and a unit tangent vector $e$ to the fiber $\hat{\mathcal E}_x$ at $[v]$. Choosing a smooth curve $z(t)$ in $\hat{\mathcal E}_x$ with $z(0)=z$ and $z'(0)=e$, dividing~\eqref{eq:reference-pair-blocks} (with $z'=z(t)$) by $d_{\mathrm{vert}}(z,z(t))^{\kappa_*}$, and letting $t\to0$ via Fatou's lemma yields $$\EE[\|D\widehat{F_\omega^{kN_0}(x)}([v])e\|^{\kappa_*}]\le a^k.$$ Applying this to an orthonormal basis $e_1,\ldots,e_{m-1}$ of $T_{[v]}\hat{\mathcal E}_x$ and using $\|A\|^{\kappa_*}\le(\sum_{j=1}^{m-1}\|Ae_j\|^2)^{\kappa_*/2}\le\sum_{j=1}^{m-1}\|Ae_j\|^{\kappa_*}$ (as $\kappa_*/2\le1$), we obtain
\[
 \EE\!\left[\bigl(L^{\mathrm{vert}}\hat F_\omega^{kN_0}(z)\bigr)^{\kappa_*}\right]
 \le (m-1)a^k.
\]
Choose $k_0\ge1$ so that $(m-1)a^{k_0}\le1/2$ and set $N:=k_0N_0$, so that
\begin{equation}\label{eq:reference-local-block}
 \sup_{z\in\hat{\mathcal E}}
 \EE\!\left[\bigl(L^{\mathrm{vert}}\hat F_\omega^N(z)\bigr)^{\kappa_*}\right]
 \le \frac{1}{2}.
\end{equation}

For any $n\ge1$ and $G\in\mathcal{C}^0_{\beta,L}$, define
\[
 Y_n(G):=\sup_{z\in\hat{\mathcal E}}
 \Bigl|\bigl(L^{\mathrm{vert}}\hat G_\omega^n(z)\bigr)^{\kappa_*}
      -\bigl(L^{\mathrm{vert}}\hat F_\omega^n(z)\bigr)^{\kappa_*}\Bigr|.
\]
Note that $Y_n(G)$ is measurable since the maps $z\mapsto L^{\mathrm{vert}}\hat G_\omega^n(z)$ and $z\mapsto L^{\mathrm{vert}}\hat F_\omega^n(z)$ are continuous on the compact space $\hat{\mathcal E}$ by~\cite[Lem.~7.11]{BNM}. Put
\[
 r_i=\mathcal{S}_0(F_{\omega_i})+\mathcal S_0(G_{\omega_i}),
 \qquad
 U_n=\prod_{i=0}^{n-1}r_i,
 \qquad
 \Delta_n=\|G_\omega^n-F_\omega^n\|_\infty.
\]
Independence across time and $\beta\le1$ give $ \E[U_n^\beta]\le(2L)^n$. Moreover, multiplication of the one-step norm bounds gives
\[
 \max\left\{
 \|F_\omega^n\|_\infty,\|(F_\omega^n)^{-1}\|_\infty,
 \|G_\omega^n\|_\infty,\|(G_\omega^n)^{-1}\|_\infty
 \right\}\le U_n.
\]
\begin{claim}\label{cl:continuous-word-convergence}
Let $F,G_j\in\mathrm L^0_{\mathbb P}(\pi)$ satisfy
$\mathrm d_{+,\beta}(F,G_j)\to0$.
Then for every fixed $n\ge1$,
\[
 \|G_{j,\omega}^n-F_\omega^n\|_\infty
 \longrightarrow0
 \quad\text{in probability}.
\]
\end{claim}
\begin{proof}
Let $G_j\to F$ in $\mathrm d_{+,\beta}$.
Every subsequence admits a further subsequence along which
\[
 \delta_+(G_{j,\omega_i},F_{\omega_i})\longrightarrow0
 \quad\text{for all }0\le i<n,
 \quad\mathbb P\text{-a.s.~$\omega=(\omega_i)_{i\geq 0}$}
\]
Fix an $\omega$ for which these convergences hold.
Continuity of composition on the compact space $X$ gives $\|g_{j,\omega}^i- f_\omega^i\|_\infty \to 0$ as $j\to \infty$  for $0\le i\le n$ where $f=F^\pi$ and $g_j=G_j^\pi$.
Using the ambient fiber comparisons, we also have
\begin{align*}
 &\sup_x
 \bigl\|G_{j,\omega_i}(g_{j,\omega}^i(x))
              -F_{\omega_i}(f_\omega^i(x))\bigr\|
 \le
 \|G_{j,\omega_i}-F_{\omega_i}\|_\infty
 +\sup_x
 \bigl\|F_{\omega_i}(g_{j,\omega}^i(x))
              -F_{\omega_i}(f_\omega^i(x))\bigr\|
 \to 0,
\end{align*}
where the second term tends to zero by uniform continuity
of the fixed sample map $F_{\omega_i}$.
Multiplying these finitely many ambient factors yields
$\Delta_n(G_j)\to0$ almost surely  along this subsequence.
The subsequence characterization of convergence in
probability proves the claim.
\end{proof}

Fix $n\ge1$ and $R\ge1$. Identify each fiber $\mathcal E_x$ isometrically with $\mathbb R^m$ via a linear isometry $\tau_x:\mathbb R^m\to\mathcal E_x$ and put $P_x:=i_{f_\omega^n(x)}F_\omega^n(x)\tau_x$ and $Q_x:=i_{g_\omega^n(x)}G_\omega^n(x)\tau_x$ where
$i_{x'}:\mathcal E_{x'}\hookrightarrow\mathbb R^D$ are the linear isometric embeddings in Appendix~\ref{app:realization}.
Since $i_x^*i_x=\mathrm{id}_{\mathcal E_x}$ and $i_x\tau_x:\mathbb R^m\to\mathbb R^D$
is a linear isometry, we have
$\|Q_x-P_x\|=\|(i_{g_\omega^n(x)}G_\omega^n(x)i_x^*-i_{f_\omega^n(x)}F_\omega^n(x)i_x^*)i_x\tau_x\|\le\Delta_n$. Moreover, $P_x$ and $Q_x$ on $\{U_n\le R\}$, belong to the compact set
\[
 \mathcal K_R:=\bigl\{A:\mathbb R^m\to\mathbb R^D:\|A\|\le R,\ \|Av\|\ge R^{-1}\|v\|\ \text{for all }v\in\mathbb R^m\bigr\}
\]
by the preceding bounds on the products and their
fiberwise inverses. Since $i_{f_\omega^n(x)}$ and $i_{g_\omega^n(x)}$ are linear isometries, $L^{\mathrm{vert}}\hat F_\omega^n(x,[\tau_x v])=\|D\hat P_x([v])\|$ and similarly for $G$. The map $(A,[v])\mapsto\|D\hat A([v])\|^{\kappa_*}$ is continuous and hence uniformly continuous on the compact set $\mathcal K_R\times\mathrm P(\mathbb R^m)$. Thus, since the set $\mathcal K_R$ is independent of $x$, for every $\eta_0>0$ there exists $\delta>0$ (depending on $R$, $\eta_0$) such that
\begin{equation*}
 U_n\le R,\quad \Delta_n\le\delta \ \text{(hence $\|Q_x-P_x\|\leq \delta$ for all $x\in X$)}
 \quad\Longrightarrow\quad Y_n(G)\le \eta_0.
\end{equation*}
Consequently, $\{Y_n(G)>\eta_0\}  \subset \{U_n>R\}\cup\{\Delta_n>\delta\}$, and hence  Markov's inequality yields
\[
 \mathbb P(Y_n(G)>\eta_0)
 \le \frac{(2L)^n}{R^\beta}
       +\mathbb P(\Delta_n>\delta).
\]
For fixed $R$, the second term tends to zero
by Claim~\ref{cl:continuous-word-convergence}.
Letting first $\mathrm d_{+,\beta}(F,G)\to0$
and then $R\to\infty$ shows that $Y_n(G)\to0$
in probability within $\mathcal C^0_{\beta,L}$.
 Moreover, by~\cite[Lem.~7.9]{BNM} and the preceding product
bounds, $L^{\mathrm{vert}}\hat F_\omega^n(z), L^{\mathrm{vert}}\hat G_\omega^n(z)\le U_n^4$, so $Y_n(G)\le U_n^{4\kappa_*}$ since $|a-b|\le\max\{a,b\}$ for any $a,b\ge0$. Since $8\kappa_*\le \beta$ and $U_n\ge1$, we get $\EE[Y_n(G)^2]\le\EE[U_n^\beta]\le(2L)^n$. Splitting on $\{Y_n(G)\le\eta_0\}$ and applying Cauchy--Schwarz gives
\[
 \EE[Y_n(G)]
 \le\eta_0+\EE\bigl[Y_n(G) 1_{\{Y_n(G)>\eta_0\}}\bigr]
 \le\eta_0+(2L)^{n/2}\mathbb P(Y_n(G)>\eta_0)^{1/2}.
\]
Letting $\mathrm d_{+,\beta}(F,G)\to0$ and then $\eta_0\downarrow0$, we conclude that $$\lim_{\varepsilon \downarrow 0} \sup_{G\in\mathcal{C}^0_{\beta,L}(F,\varepsilon)}\EE[Y_n(G)]=0.$$
Applying this at $n=N$, choose $\varepsilon>0$ so that $\EE[Y_N(G)]<1/4$ for all $G\in\mathcal{C}^0_{\beta,L}(F,\varepsilon)$. Combining this with~\eqref{eq:reference-local-block} gives
\[
 \sup_{z\in \hat{\mathcal{E}}}
 \mathbb E\!\left[
 \bigl(L^{\mathrm{vert}}\hat G_\omega^N(z)\bigr)^{\kappa_*}
 \right]
 \le \frac34.
\]
Thus \eqref{eq:uniform-local-vertical} holds at $\kappa_*$,
with $q_*=3/4$. For $0<\kappa\le\kappa_*$, Jensen's inequality
gives the stated bound $q_*^{\kappa/\kappa_*}$.
 Finally, the estimate of~\cite[Lem.~7.9]{BNM} gives
\[
 \frac{d_{\mathrm{vert}}(\hat G_\omega^N(z),\hat G_\omega^N(z'))^\kappa}{d_{\mathrm{vert}}(z,z')^\kappa}
 \le\frac{1}{2}\Bigl[\bigl(L^{\mathrm{vert}}\hat G_\omega^N(z)\bigr)^\kappa
                    +\bigl(L^{\mathrm{vert}}\hat G_\omega^N(z')\bigr)^\kappa\Bigr]
\]
for distinct points in the same fiber; taking expectations yields the second bound in~\eqref{eq:uniform-local-vertical}.
\end{proof}

We now formulate the uniform version of
\cite[Thm~7.14]{BNM}.
For $0<\kappa\le1$, let
$\mathscr C^\kappa(\hat{\mathcal E})$ be the bounded Borel
functions with finite vertical H\"older seminorm
\[
 [\Phi]_{\kappa,\mathrm{vert}}
 :=
 \sup_{\substack{z\ne z'\\ \hat\pi(z)=\hat\pi(z')}}
 \frac{|\Phi(z)-\Phi(z')|}
      {d_{\mathrm{vert}}(z,z')^\kappa}.
\]
The norm on this space is
$\|\Phi\|_\infty+[\Phi]_{\kappa,\mathrm{vert}}$.
The vertical spectral gap concerns the quotient by the
bounded Borel functions depending only on the base; its
norm is $[\Phi]_{\kappa,\mathrm{vert}}$.
Also, for a finite signed measure $\zeta$ with $\hat\pi_*\zeta=0$,
write
\[
 \|\zeta\|_{\kappa,\mathrm{vert}}^*
 :=
 \sup\left\{
 \left|\int\Phi\,d\zeta\right|: \ \Phi\in\mathscr C^\kappa(\hat{\mathcal E}), \,                [\Phi]_{\kappa,\mathrm{vert}}\le1 \right\}
\]

On the other hand, given $G\in \mathcal{C}^\alpha_{\beta,L}$, we set $\I(\hat G)=\I(\hat\rho_G)$ where $\rho_G=(\omega\mapsto G_\omega)_*\mathbb{P}$ is the law of $G$. This is the set of $\hat\rho_G$-stationary projective probabilities. For $\hat\mu\in\I(\hat G)$, the vertical
Lyapunov exponent is
\[
 \lambda_{\mathrm{vert}}(\hat\mu,G)
 :=
 \lim_{n\to\infty}\frac1n
 \int
 \mathbb E\!\left[
 \log L^{\mathrm{vert}}\hat G_\omega^n(z)
 \right]d\hat\mu.
\]
The limit exists by subadditivity and the moment
bounds. Analogously we also denote $\I_\mu(\hat G)=\I_\mu(\hat \rho_G)$ the set of $\hat\rho_G$-stationary projective lifts of $\mu \in \I(G^\pi)$.

\begin{corollary}
\label{cor:uniform-vertical-gap}
Let $F\in\mathcal{C}^0_{\beta,L}$ and assume that $\lambda_1(\mu,F)>\lambda_2(\mu,F)$ for every $\mu\in\mathcal I(F^\pi)$.
Then the following assertions are equivalent.
\begin{enumerate}
 \item $F$ is quasi-irreducible.

 \item $\hat F$ is $\mathrm d_{+,\beta}$-uniformly vertically mostly
 contracting: there exist $\varepsilon,c>0$ such that
 \begin{equation*}
  \lambda_{\mathrm{vert}}(\hat\mu,G)\le-c \quad \text{for every $G\in\mathcal{C}^0_{\beta,L}(F,\varepsilon)$ and $\hat{\mu} \in \I(\hat G)$.}
 \end{equation*}
 \item $\hat F$ is $\mathrm d_{+,\beta}$-uniformly vertically
 contracting on average: there exist $\varepsilon>0$, $0<\kappa\leq 1$, $q<1$ and $N\geq 1$ such that for every $G\in \mathcal{C}^0_{\beta,L}(F,\varepsilon)$,
 \[
 \EE\!\left[
 d_{\mathrm{vert}}(\hat G_\omega^N(z),\hat G_\omega^N(z'))^\kappa
 \right]
 \le q \,d_{\mathrm{vert}}(z,z')^\kappa \quad \text{whenever $\hat\pi(z)=\hat\pi(z')$.}
 \]
 \item $\hat P_F$ has a $\mathrm d_{+,\beta}$-uniform vertical
 spectral gap for sufficiently small H\"older exponents: there exist $\varepsilon>0$, $0<\kappa_*\leq 1$ such that for
every $0<\kappa\le\kappa_*$, there are $C_\kappa\ge1$ and
$0<\vartheta_\kappa<1$ satisfying
\begin{align*}
 [\hat P_G^j\Phi]_{\kappa,\mathrm{vert}}
 \le C_\kappa\vartheta_\kappa^j
       [\Phi]_{\kappa,\mathrm{vert}},
  \quad \text{
for every $j\geq 0$ and $G\in\mathcal{C}^0_{\beta,L}(F,\varepsilon)$}.
\end{align*}

 \item $\hat P_F$ has a $\mathrm d_{+,\beta}$-uniform dual vertical
 spectral gap for sufficiently small H\"older exponents: there exist $\varepsilon>0$, $0<\kappa_*\leq 1$ such that for
every $0<\kappa\le\kappa_*$, there are $C_\kappa\ge1$ and
$0<\vartheta_\kappa<1$ so that for every  finite signed measure $\zeta$ with $\hat\pi_*\zeta=0$, it holds
\begin{align*}
 \|(\hat P_G^*)^j\zeta\|_{\kappa,\mathrm{vert}}^*
 \le C_\kappa\vartheta_\kappa^j
       \|\zeta\|_{\kappa,\mathrm{vert}}^*,
 \quad \text{
for every $j\geq 0$ and $G\in\mathcal{C}^0_{\beta,L}(F,\varepsilon)$}
\end{align*}

 \item $\hat F$ has $\mathrm d_{+,\beta}$-robust unique stationary lifts: there exists $\varepsilon>0$ such that for every $G\in \mathcal{C}^0_{\beta,L}(F,\varepsilon)$,
 the set $\mathcal I_\mu(\hat G)$ is a singleton for every
 $\mu\in\mathcal I(G^\pi)$.
\end{enumerate}
Under these equivalent conditions, the top
Lyapunov exponent is $\mathrm d_{+,\beta}$-uniformly simple: there exist
$\varepsilon,c>0$ such that
$\lambda_1(\mu,G)-\lambda_2(\mu,G)\ge c$
for every $G\in\mathcal{C}^0_{\beta,L}(F,\varepsilon)$ and
$\mu\in\mathcal I(G^\pi)$. Moreover, $ F$ is also $\mathrm d_{+,\beta}$-robust quasi-irreducible.
\end{corollary}

\begin{proof}
We prove the cycle
\[
 (1)\Longrightarrow(3)\Longrightarrow(4)
 \Longrightarrow(5)\Longrightarrow(6)
 \Longrightarrow(1)
\]
and then connect~{\rm(2)} to these assertions by showing that $(3) \implies (2) \implies (1)$.

The first computation is to show that any $G\in \mathcal{C}^0_{\beta,L}$  verifies
the projective moment hypothesis of
\cite[Thm.~7.14]{BNM}. We recall two estimates from \cite[Lem.~7.9]{BNM}.
For a unit representative $v$ of $[v]$,
\begin{equation*}
 L^{\rm vert}\hat G^n_\omega(x,[v])
 \le
 \frac{\|\wedge^2G_\omega^n(x)\|}
      {\|G_\omega^n(x)v\|^2}.
\end{equation*}
Moreover, for $0<\kappa\le1$ and
$\hat\pi z=\hat\pi z'$,
\begin{equation*}
 d_{\mathrm{vert}}(\hat G_\omega^nz,
                   \hat G_\omega^nz')^\kappa
 \le
 \frac{1}{2}\Bigl[\bigl(L^{\mathrm{vert}}\hat G_\omega^n(z)\bigr)^\kappa
            +\bigl(L^{\mathrm{vert}}\hat G_\omega^n(z')\bigr)^\kappa\Bigr]
 d_{\mathrm{vert}}(z,z')^\kappa.
\end{equation*}
Taking $n=1$ and $\kappa=1$ gives
\[
 \Lip_{\mathrm{vert}}(\hat G_\omega)
 =
 \sup_{z\in\hat{\mathcal{E}}} L^{\rm vert}\hat G_\omega(z)
 \le
 \|G_\omega\|_\infty^2
 \|G_\omega^{-1}\|_\infty^2
 \le\mathcal S_0(G_\omega)^4.
\]
Thus the moment assumption implies
\begin{equation}\label{eq:bnm-moment-check}
 \E\bigl[
 \Lip_{\mathrm{vert}}(\hat G_\omega)^{\beta/4}
 \bigr]\le L.
\end{equation}
It also gives the two-sided logarithmic moment
\[
 \E\bigl[
 \log^+\|G_\omega\|_\infty+
 \log^+\|G_\omega^{-1}\|_\infty
 \bigr]
 \le2\E[\log\mathcal S_0(G_\omega)]
 \le\frac{2\log L}{\beta}.
\]
These are the moment hypotheses in
\cite[Thm.~7.14]{BNM}. At the reference map $F$, we also have the remaining hypotheses:  continuity, compactness of the base and simplicity over every
stationary base probability. Thus~{\rm(1)} implies vertical contraction on average for
$\hat F$ from such a result. Proposition~\ref{prop:vertical} makes this contraction
uniform in a relative $\mathrm d_{+,\beta}$-neighborhood, proving the implication
${\rm(1)}\Rightarrow{\rm(3)}$.

The proof of \cite[Thm.~7.14, ${\rm(iii)}\Rightarrow{\rm(iv)}
\Rightarrow{\rm(v)}$]{BNM} gives uniform estimates from the
common block constants in~{\rm(3)}. More precisely, if these
constants are $N,\kappa_0,q_0$, Jensen's inequality gives
block contraction $q_0^{\kappa/\kappa_0}$ for
$0<\kappa\le\kappa_*:=\min\{\kappa_0,\beta/4\}$.
The remaining fewer than $N$ steps are uniformly bounded by
\eqref{eq:bnm-moment-check}. Thus \textup{(4)} and \textup{(5)}
hold with $\vartheta_\kappa=q_0^{\kappa/(N\kappa_0)}$ and a
common $C_\kappa$ for each such $\kappa$.
The implication ${\rm(5)}\Rightarrow{\rm(6)}$ follows from
\cite[Thm.~7.14, ${\rm(v)}\Rightarrow{\rm(vi)}$]{BNM}.
Finally, ${\rm(6)}\Rightarrow{\rm(1)}$ follows by taking
$G=F$ in \cite[Thm.~7.14, ${\rm(vi)}\Rightarrow{\rm(i)}$]{BNM}.
The same implication applies to every $G$ in the neighborhood,
so quasi-irreducibility persists there. These implications do
not require simplicity for the perturbed laws.

We now prove ${\rm(3)}\Rightarrow{\rm(2)}$.
By Proposition~\ref{prop:vertical}, after choosing a sufficiently small relative neighborhood, there are common
$N,\kappa_*>0$ and $q_*<1$ such that
\[
 \sup_{z\in \hat{\mathcal{E}}}\mathbb E\!\left[
 \bigl(L^{\mathrm{vert}}\hat G_\omega^N(z)\bigr)^{\kappa_*}
 \right]\le q_*.
\]
For every stationary lift $\hat\mu$, subadditivity and
Jensen's inequality imply
\begin{align*}
 \lambda_{\mathrm{vert}}(\hat\mu,G)&=\inf_{n\geq 1} \frac1n \int \E\!\left[
 \log L^{\mathrm{vert}}\hat G_\omega^n(z)
 \right]\, d\hat\mu
 \le
 \frac1N\int
 \mathbb E\!\left[
 \log L^{\mathrm{vert}}\hat G_\omega^N(z)
 \right]\,d\hat\mu\\
 &\le
 \frac{1}{N\kappa_*}\int
 \log\mathbb E\!\left[
 \bigl(L^{\mathrm{vert}}\hat G_\omega^N(z)\bigr)^{\kappa_*}
 \right]d\hat\mu \le \frac{\log q_*}{N\kappa_*}.
\end{align*}
This proves~{\rm(2)} with
$c=-\log q_*/(N\kappa_*)>0$.
In particular,~{\rm(2)} implies that $\hat F$ is vertically mostly contracting and hence~{\rm(1)} by
\cite[Thm~7.14, $(ii) \Rightarrow (i)$]{BNM}. Finally, \cite[Cor.~7.10]{BNM} gives
$\lambda_2(\mu,G)-\lambda_1(\mu,G)
 \le\lambda_{\mathrm{vert}}(\hat\mu,G)\le-c$
for every stationary lift $\hat\mu$ of $\mu$.
This proves that the top Lyapunov exponent is $\mathrm d_{+,\beta}$-uniformly simple.
\end{proof}

\begin{proof}[Proof of Theorem~\ref{thm:bundle}] Fix $\alpha,\beta\in (0,1]$,
$L\ge\EE[\scrS(F_\omega)^\beta]$. By
Corollary~\ref{cor:uniform-vertical-gap}, there exist
$\varepsilon>0$, a sufficiently small $0<\kappa\le \beta/4$,
and constants $K\ge1$, $c>0$ such that
\begin{equation}\label{eq:gap-for-main-proof}
 [\hat P_G^n\Phi]_{\kappa,\mathrm{vert}}
 \le K e^{-cn}[\Phi]_{\kappa,\mathrm{vert}} \quad
\text{for every $n\ge1$, $G\in\mathcal{C}^\alpha_{\beta,L}(F,\varepsilon)$ and
$\Phi\in\mathscr C^\kappa(\hat{\mathcal E})$.}
\end{equation}
Moreover, every such $G$ is quasi-irreducible, has simple top Lyapunov exponent and
unique stationary projective lift over each stationary
base probability (actually these properties hold also for $\alpha=0$).

\begin{claim} \label{cl:potential-bounds}
It holds,
$\|\phi_G\|_\infty\leq \frac{\log L}{\beta}$ and  $[\phi_G]_{\kappa,\mathrm{vert}}
 \le \frac{4^{\beta+1}}{\beta} L$ for any $G\in \mathcal{C}^\alpha_{\beta,L}$.
\end{claim}
\begin{proof} For every unit $v\in\mathcal E_x$,
$|\log\|G_\omega(x)v\||\le\log\scrS(G_\omega)$, so Jensen's
inequality gives the first
bound. For the vertical seminorm, let $z=(x,[v])$ and
$z'=(x,[w])$, choosing unit representatives with
$\langle v,w\rangle\ge0$. Then
$$\|v-w\|^2= 2(1-\langle v,w\rangle)
 \le2(1-\langle v,w\rangle^2)
 =2d_{\mathrm{vert}}(z,z')^2.$$
Apply Lemma~\ref{lem:pathwise} with $n=1$, $H=G$,
and $y=x$ ($S_1=0$ and
$U_1=2\scrS(G_\omega)\ge4$) we get
\[
 Z:=\big|
 \log\|G_\omega(x)v\|-\log\|G_\omega(x)w\|
 \big|
 \le
 \min\left\{
 \sqrt2\,U_1^2d_{\mathrm{vert}}(z,z'),
 \,2\log U_1
 \right\}.
\]
Interpolating these two bounds and using that $(2\log U_1)^{1-\kappa}\le2\log U_1
\le(4/\beta)U_1^{\beta/2}$, and
$2\kappa+\beta/2\le \beta$ by our choice of $\kappa$, we obtain
\[
 Z\le
 2^{\kappa/2}U_1^{2\kappa}(2\log U_1)^{1-\kappa}
 d_{\mathrm{vert}}(z,z')^\kappa
 \le
 \frac{4\,2^{\kappa/2}}{\beta}\,
 U_1^\beta d_{\mathrm{vert}}(z,z')^\kappa.
\]
Taking expectations and using
$\EE[U_1^\beta]\le2^\beta L$, we obtain $ [\phi_G]_{\kappa,\mathrm{vert}}
 \le\frac{4\,2^{\beta+\kappa/2}}{\beta}\,L \leq \frac{4^{\beta+1}}{\beta} L$.
\end{proof}

\begin{claim} \label{cl:expapprox} For every  $G \in \mathcal{C}^\alpha_{\beta,L}(F,\varepsilon)$,
$\mu\in\mathcal I(G^\pi)$ and $n\geq 1$, it holds that
\begin{equation*}
 \left|\lambda_1(\mu,G)-\int\mathcal H_{G,n}\,d\mu\right|
 \le K^2e^{-cn}.
\end{equation*}
\end{claim}
\begin{proof}
Fix $G \in \mathcal{C}^\alpha_{\beta,L}(F,\varepsilon)$,
$\mu\in\mathcal I(G^\pi)$ and $n\geq 1$. Let $\hat\mu_G$ be its unique
stationary projective lift and consider $d\hat\mu_G =\hat\mu_{G,x} d\mu(x)$. Quasi-irreducibility and stationarity give
\[
 \lambda_1(\mu,G)
 =\int\phi_G\,d\hat\mu_G
 =\int\hat P_G^n\phi_G\,d\hat\mu_G.
\]
For any $\Phi\in\mathscr C^\kappa(\hat{\mathcal E})$,
the probabilities $\hat\mu_{G,x}$ and $\sigma_x$ lie
in the same fiber, whose vertical diameter is at most
one. Consequently,
\begin{align*}
 &\left|
 \int\Phi\,d\hat\mu_G
 -\int\Phi(x,[w])\,d\sigma_x([w])\,d\mu
 \right| \leq \\
 &\qquad\le
 \int|\Phi(x,[v])-\Phi(x,[w])|\,
       d\hat\mu_{G,x}([v])\,d\sigma_x([w])\,d\mu
 \le[\Phi]_{\kappa,\mathrm{vert}}.
\end{align*}
Apply this inequality to $\Phi=\hat P_G^n\phi_G$.
By \eqref{eq:Hdefinition},
\eqref{eq:gap-for-main-proof} and Claim~\ref{cl:potential-bounds}, we obtain
\begin{align*}
 \left|\lambda_1(\mu,G)-\int\mathcal H_{G,n}\,d\mu\right| &= \left| \int \hat P_G^n\phi_G \, d\hat \mu_G- \int \hat P_G^n\phi_G \,d\sigma_x d\mu\right|
  \\ &\leq [\hat P_G^n\phi_G]_{\kappa,\mathrm{vert}}
 \le Ke^{-cn}[\phi_G]_{\kappa,\mathrm{vert}}
 \le K \frac{4^{\beta+1}}{\beta} L e^{-cn}.
\end{align*}
Increasing $K$ if necessary we can assume that $4^{\beta+1}L/\beta \leq K$ and then the claim holds.
\end{proof}
Now take $G,H\in\mathcal{C}^\alpha_{\beta,L}(F,\varepsilon)$,
$\mu\in\mathcal I(G^\pi)$, and
$\mu'\in\mathcal I(H^\pi)$. By Lemma~\ref{lem:words},
there are $a,C>0$ and $0<\eta\le\alpha$ such that,
for every $n\ge1$,
\[
 \|\mathcal H_{G,n}-\mathcal H_{H,n}\|_\infty
 \le Ce^{an}\mathrm d_{+,\beta}(G,H)^\eta,
 \qquad
 [\mathcal H_{H,n}]_\eta\le Ce^{an}.
\]
For any coupling $\Gamma$ of $\mu,\mu'$, the bound for the H\"older seminorm
and Jensen's inequality give
\begin{align*}
 \left|
 \int\mathcal H_{H,n}\,d\mu
 -\int\mathcal H_{H,n}\,d\mu'
 \right|
 &\le
 \int|\mathcal H_{H,n}(x)-\mathcal H_{H,n}(y)|\,d\Gamma \le Ce^{an}
       \left(\int d(x,y)\,d\Gamma\right)^\eta.
\end{align*}
Taking the infimum over couplings we conclude that
\begin{align*}
 \left|
 \int\mathcal H_{H,n}\,d\mu
 -\int\mathcal H_{H,n}\,d\mu'
 \right|
 \le Ce^{an} W_d(\mu,\mu')^\eta.
\end{align*}
Apply Claim~\ref{cl:expapprox}
to the pairs $(G,\mu)$ and $(H,\mu')$, and setting
$r=W_d(\mu,\mu')+\mathrm d_{+,\beta}(G,H)$,  we have
\begin{align}
|\lambda_1(&\mu,G)-\lambda_1(\mu',H)|\leq  \big|\lambda_1(\mu,G)-\int\mathcal H_{G,n}\,d\mu\big| \, + \notag\\ &+  \big|\int\mathcal H_{G,n}\,d\mu-\int\mathcal H_{H,n}\,d\mu\big| + \big|\int\mathcal H_{H,n}\,d\mu-\int\mathcal H_{H,n}\,d\mu'\big|   +\big|\int\mathcal H_{H,n}\,d\mu'-\lambda_1(\mu',H)\big| \notag \\ &\le
 2K^2e^{-cn}
 +Ce^{an}\bigl(W_d(\mu,\mu')^\eta+\mathrm d_{+,\beta}(G,H)^\eta\bigr) \le
 2K^2e^{-cn}+2^{1-\eta}Ce^{an}r^\eta. \label{eq:holder-balance}
 \end{align}
For $0<r<1$, choose
\[
 t=\frac{\eta\log(1/r)}{a+c},
 \qquad n=\lceil t\rceil\ge1,
 \qquad \gamma=\frac{\eta c}{a+c}\in(0,1).
\]
Since $t\le n\le t+1$,
\[
 e^{-cn}\le e^{-ct}=r^\gamma,
 \qquad
 e^{an}r^\eta\le e^ae^{at}r^\eta=e^ar^\gamma.
\]
Substitution into \eqref{eq:holder-balance} proves
\eqref{eq:vary} in this case. For $r=0$, let $n\to\infty$
in~\eqref{eq:holder-balance}. If $r\ge1$,
Claim~\ref{cl:potential-bounds} gives
\[
 |\lambda_1(\mu,G)-\lambda_1(\mu',H)| \leq \big|\int\phi_G \, d\hat\mu_G\big| + \big|\int\phi_H \, d\hat\mu_{H}\big|
 \le\frac{2\log L}{\beta}
 \le\frac{2\log L}{\beta}\,r^\gamma.
\]
After increasing the constant, these bounds prove the moment-class
assertion in Theorem~\ref{thm:bundle}
completing the proof.
\end{proof}

\section{Applications}
\label{sec:applications}

\subsection{Derivative cocycles}
\label{sec:derivatives}
Let $M$ be a Riemannian manifold of dimension $m\ge2$ and
$X\subset M$ a nonempty compact set. For $r\ge1$, write
$\mathrm{Diff}_{\mathrm{loc}}^r(X)$ for the $C^r$ local
diffeomorphisms defined in a neighborhood of $X$ and satisfying
$h(X)\subset X$. We compare these maps and their differentials
by restricting to $X$; all suprema and distances below are
taken over $X$.

For $\rho\in\mathrm{Prob}(\mathrm{Diff}_{\mathrm{loc}}^r(X))$, assume
\begin{equation} \label{eq:log-moment}
     \int\bigl(\log^+\|Dh\|_\infty+
             \log^+\|(Dh)^{-1}\|_\infty\bigr)\,d\rho(h)<\infty.
\end{equation}
Its Lyapunov exponents over $\mu\in\I(\rho)$ are those of the
derivative cocycle on $T_XM$. Thus
\[
 \sum_{\ell=1}^i\lambda_\ell(\mu,\rho)
 =\lim_{n\to\infty}\frac1n
   \int\log\|\wedge^iD(h_n\circ\cdots\circ h_1)(x)\|
       \,d\rho^{\otimes n}\,d\mu,
 \qquad i=1,\dots, m.
\]
Put $\wedge^i\rho:=(h\mapsto\wedge^iDh)_*\rho$ for $i=1,\dots,m$.
Hence, $\lambda_i(\mu,\rho)=\lambda_i(\mu,\wedge^1\rho)$. We call $\rho$ \emph{quasi-irreducible} when $\wedge^1\rho$
is quasi-irreducible. We call $\rho$ \emph{coquasi-irreducible} when
$(h\mapsto(Dh)^{-\!*})_*\rho$ is quasi-irreducible, where
$(Dh(x))^{-\!*}:=((Dh(x))^{-1})^*:T_xM\to T_{h(x)}M$
is the forward inverse-adjoint map, using the Riemannian metric
to identify tangent and cotangent spaces. For $g,h\in\mathrm{Diff}_{\mathrm{loc}}^1(X)$, define
\begin{equation}\label{eq:C1-costs}
 d_{C^1}(g,h):= d_{C^0}(g,h)+\|Dg-Dh\|_\infty  +\|(Dg)^{-1}-(Dh)^{-1}\|_\infty.
\end{equation}
The inverses here are the pointwise inverse differentials.
For $\alpha\in [0,1],\beta\in(0,1]$, $L>0$, let
\begin{equation*}
 \mathcal D^\alpha_{\beta,L}:=
 \left\{\rho\in\mathrm{Prob}\bigl(
      \mathrm{Diff}_{\mathrm{loc}}^{1+\alpha}(X)\bigr):
      \int\scrS(Dh)^\beta\,d\rho(h)\le L\right\},
\end{equation*}
and for $\rho_0\in  \mathcal D^\alpha_{\beta,L}$ and $\varepsilon>0$
$$
  \mathcal{D}_{\beta,L}^\alpha(\rho_0, \varepsilon):=\{\rho \in \mathcal{D}_{\beta,L}^\alpha : W_{d_{C^1},\beta}(\rho,\rho_0)<\varepsilon\}.
$$
The moment bound includes the inverse differential, the base
Lipschitz constant, and the H\"older seminorm of the derivative. We also recall from~\eqref{eq:transport-exponent-comparison} that $W_{d_{C^1},\beta} \leq W_{d_{C^1}}$.

\begin{corollary}
\label{cor:diff}
Fix $\alpha\in (0,1]$, $k\in\{1,\ldots,m\}$ and put $J_k=\{k-1,k\}\cap\{1,\ldots,m-1\}$. For
$\rho_0\in\mathcal D^\alpha_{\beta,L}$,
suppose that $\wedge^i\rho_0$ is quasi-irreducible and $\lambda_i(\xi,\rho_0)>\lambda_{i+1}(\xi,\rho_0)$ for every $\xi\in\I(\rho_0)$ and  $i\in J_k$. Then there exist $\varepsilon,C>0$ and $\gamma\in(0,1)$ such that
\begin{equation}\label{eq:derivative-holder}
 |\lambda_k(\mu,\rho)-\lambda_k(\mu',\rho')|
 \le C\bigl(W_d(\mu,\mu')+W_{d_{C^1},\beta}(\rho,\rho')\bigr)^\gamma
\end{equation}
for every $\rho,\rho' \in \mathcal D^\alpha_{\beta,L}(\rho_0,\varepsilon)$
and  $\mu\in\I(\rho)$, $\mu'\in\I(\rho')$. Moreover, the quasi-irreducibility and simplicity hypotheses persist in $\mathcal D^0_{\beta,L}(\rho_0,\varepsilon)$.
\end{corollary}

\begin{proof}
Write $\rho_D=\wedge^1\rho$. The moment is $\int\scrS(F)^\beta\,d\rho_D(F)
 =\int\scrS(Dh)^\beta\,d\rho(h)\le L$.
Moreover, $\delta_+(Dg,Dh)\leq d_{C^1}(g,h)$. Consequently,
$W_{\delta_+,\beta}(\rho_D,\rho'_D)
 \le W_{d_{C^1},\beta}(\rho,\rho')$.
The same inequality with $\rho'=\rho_0$ controls the distance
to the reference derivative law. Its base law is $\rho$, so
$\I((\rho_D)^\pi)=\I(\rho)$. Now, the conclusion of the corollary follows from Theorem~\ref{thm:distribution} applied to the  induced law of $\rho_0$.
\end{proof}

\begin{remark}
\label{rem:derivative-full-spectrum}
If every $\wedge^i\rho_0$, $1\le i<m$, is quasi-irreducible
and the spectrum is simple over every stationary base
probability, Corollary~\ref{cor:diff} applies to all exponents.
\end{remark}

\begin{remark}
\label{rem:derivative-topologies}
For any exponent covered by Corollary~\ref{cor:diff},
the prescribed moment class can be replaced by a sufficiently
small neighborhood in the strong Wasserstein distance $W_{d_{C^{1+\alpha}},\beta}$ of a reference law  satisfying
$\int\scrS(Dh)^\beta\,d\rho_0(h)<\infty$ for some $0<\beta\le1$.
For a general compact $X$, use the cost
\[
 \delta_\alpha(Dg,Dh)
 =d_{C^1}(g,h)+|\Lip(g|_X)-\Lip(h|_X)|
                         +[Dg-Dh]_\alpha.
\]
Lemma~\ref{lem:moment-control} supplies the common moment
bound at exponent $\beta$, and this cost dominates~$d_{C^1}$. When $X$ is a closed connected Riemannian manifold equipped with
its geodesic distance, $\Lip(h)=\|Dh\|_\infty$.
One may then use the simpler cost $d_{C^{1+\alpha}}=d_{C^1}+[\cdot]_\alpha$  from~\eqref{eq:strong-C1alpha}, because
\begin{equation*}
 d_{C^{1+\alpha}}(g,h)\le\delta_\alpha(Dg,Dh)
 \le2d_{C^{1+\alpha}}(g,h).
\end{equation*}
In particular, Lemma~\ref{lem:moment-control} gives
\begin{equation*}
 \int\scrS(Dh)^\beta\,d\rho(h)
 \le\int\scrS(Dh)^\beta\,d\rho_0(h)
       +2^\beta W_{d_{C^{1+\alpha}},\beta}(\rho,\rho_0)^\beta.
\end{equation*}
Consequently, if
$L>\int\scrS(Dh)^\beta\,d\rho_0(h)$, then
$\mathcal D^\alpha_{\beta,L}(\rho_0,\varepsilon)$
contains a sufficiently small
$W_{d_{C^{1+\alpha}}}$-neighborhood of $\rho_0$.
On this neighborhood, the right-hand side
of~\eqref{eq:derivative-holder} may also be bounded using
$W_{d_{C^{1+\alpha}}}\ge W_{d_{C^1},\beta}$.
\end{remark}

\begin{remark}
\label{rem:derivative-fixed-space}
Treat a random map $f$ as a one-step
$\mathrm{Diff}_{\mathrm{loc}}^1(X)$-valued random variable and put
\[
 \rho_f=(\omega\mapsto f_\omega)_*\mathbb P,\qquad
 \I(f)=\I(\rho_f),\qquad
 \lambda_i(\mu,f)=\lambda_i(\mu,\rho_f).
\]
We call $f$ quasi-irreducible or coquasi-irreducible when its
law has the corresponding property.
The joint law of $(f_\omega,g_\omega)$ is a coupling of
$\rho_f,\rho_g$, so, for every cost $c$ used above,
\begin{equation*}
W_{c,\beta}(\rho_f,\rho_g)\le\E[c(f_\omega,g_\omega)^\beta]^{1/\beta}
 =:\mathrm d_{c,\beta}(f,g).
\end{equation*}
Consequently, under the corresponding quasi-irreducibility and simplicity
hypotheses at $f_0$, Corollary~\ref{cor:diff} gives
$|\lambda_i(\mu,f)-\lambda_i(\mu',g)|
 \le C\bigl(W_d(\mu,\mu')+\mathrm d_{C^1,\beta}(f,g)\bigr)^\gamma$
in a sufficiently small average $C^1$ neighborhood
within the common moment class.
Lemma~\ref{lem:moment-control} gives the same average $C^{1+\alpha}$-neighborhood
alternative as in Remark~\ref{rem:derivative-topologies}.
\end{remark}

\subsection{Random diffeomorphisms on surfaces and homogeneous models}
\label{sec:anosov}
The following models provide reference laws for Corollary~\ref{cor:diff}.

\begin{enumerate}[label=\textup{(\roman*)},itemsep=0.2cm]

\item \emph{Anosov families on $M=\mathbb T^2$.}
Let $h_1,\ldots,h_r\in
\mathrm{Diff}^{1+\alpha}(\mathbb T^2)$, $\alpha \in (0,1]$, be
distinct Anosov diffeomorphisms  admitting common stable and unstable cone
fields. Assume
\begin{equation}\label{eq:anosov-transversality}
 \bigcap_{i=1}^{r}E^s_{h_i}(x)=\{0\}
 \qquad\text{for every }x\in\mathbb T^2.
\end{equation}
Choose sufficiently small disjoint $C^1$-neighborhoods
$U_i$ of $h_i$ in
$\mathrm{Diff}^{1+\alpha}(\mathbb T^2)$ so that the
common cone condition and
\eqref{eq:anosov-transversality} persist for every
tuple $(g_1,\ldots,g_r)\in U_1\times\cdots\times U_r$.
Let $\rho_0$ be any probability law satisfying
\[
 \rho_0\left(\bigcup_{i=1}^{r}U_i\right)=1,
 \qquad
 \rho_0(U_i)>0\quad\text{for every }i.
\]
Neither the generators nor the maps in the support of $\rho_0$ are required to preserve area. Concrete examples are obtained from the toral
automorphisms induced by
\[
 B_1=\begin{pmatrix}2&1\\1&1\end{pmatrix},
 \qquad
 B_2=\begin{pmatrix}3&5\\1&2\end{pmatrix};
\]
see~\cite[Example~1.1]{BLOR24} and~\cite[\S1.2]{BLOR25}.

\item \emph{Random flow perturbations on closed surfaces.}
Let $M$ be an oriented surface and let
$h\in\mathrm{Diff}^{\infty}_{\mathrm{vol}}(M)$ satisfy
\[
 \#\{x\in M:h^n(x)=x\}<\infty
 \qquad\text{for every }n\ge1.
\]
Fix $T>0$. By~\cite[Thm~4.8]{DD26}, there is a
$C^\infty$-open and dense set of divergence-free vector
fields $Z$ for which the uniform-time law of
$h_t=\Phi_Z^t\circ h$, $-T\le t\le T$, is coclean; see~\cite[Def.~3.6]{DD26}.
For such $Z$, put
\[
 \rho_0=(t\mapsto h_t)_*\chi,
 \qquad
 \chi\in\mathcal P([-T,T]),
 \qquad
 \left.dt\right|_{[-T,T]}\ll\chi.
\]
This includes flow perturbations of
area-preserving Anosov maps.

\item \emph{Affine toral maps in arbitrary dimension.}
Let $M=\mathbb T^m$, $m\ge2$, and let $\sigma$ be a
probability on
$\mathrm{SL}(m,\mathbb Z)\times\mathbb T^m$. Define
\[
 h_{B,b}(x)=Bx+b\pmod{\mathbb Z^m},
 \qquad
 \rho_0=((B,b)\mapsto h_{B,b})_*\sigma.
\]
Assume that the support of the matrix marginal generates a Zariski-dense
subgroup of $\mathrm{SL}(m,\mathbb R)$ and that
\[
 \int(\|B\|+\|B^{-1}\|)^{\beta}\,d\sigma(B,b)<\infty
 \qquad\text{for some }\beta\in (0,1].
\]
The finitely supported affine model is discussed
in~\cite[Prop.~4.11]{DD26}.

\item \emph{Translations on compact homogeneous
three-manifolds.}
Let $M=\mathrm{SL}(2,\mathbb R)/\Gamma$, where $\Gamma$
is a cocompact lattice. Let $\sigma$ be a compactly
supported probability on $\mathrm{SL}(2,\mathbb R)$
whose support generates a Zariski-dense subgroup, and put
\[
 h_a(g\Gamma)=ag\Gamma,
 \qquad
 \rho_0=(a\mapsto h_a)_*\sigma.
\]
These maps preserve the normalized invariant volume $\mathrm{vol}_M$,
induced by Haar measure on $\mathrm{SL}(2,\mathbb R)$.
This is a special case of the homogeneous systems
in~\cite[\S4.2]{DD26}.
\end{enumerate}

Following~\cite[Sect.~4.2]{BNM},  for $1\le k<m$, we say that a law $\rho$ on $\mathrm{Diff}^1(M)$ is \emph{$k$-expanding on average} if %
\begin{equation}\label{eq:k-expanding}
 \lambda_-^{[k]}(\mu,\rho)=  \min_{\nu \in \I_\mu(\rho^{[k]})} \int \log\bigl\|\wedge^k\bigl(Df(x)|_E\bigr)\bigr\| \,
 d\rho(f) d\nu(x,E)  >0  \quad \text{for all $\mu \in \I(\rho)$}
\end{equation}
where $\rho^{[k]}:=(f\mapsto \mathrm{G}_kf)_*\rho$ with $\mathrm{G}_kf(x,E)=(f(x),Df(x)E)$ for $x\in M$ and $E\subset T_xM$ $k$-plane.  This is equivalent to the notion of uniform expansion on $k$-planes introduced in~\cite[Def.~1.2]{ES23} and~\cite[Def.~1.1.3]{BEFRH25}. Dually, $\rho$ is \emph{$k$-coexpanding on average} if the inverse-adjoint cocycle $(Dh)^{-\!*}$ satisfies~\eqref{eq:k-expanding} on $k$-dimensional subspaces of $T_x^*M$.  For $k=1$, these notions are also called \emph{expanding/coexpanding on average}, see~\cite{Liu16,Chu20,Pot22,DD26}.

\begin{corollary}
\label{cor:anosov}
Fix $\alpha,\beta\in (0,1]$ and $L<\infty$ and let
$\rho_0\in\mathcal D^\alpha_{\beta,L}$ be a law from
\textup{(i)--(iv)}. Put $m=\dim M$. Then there are $\varepsilon,C>0$, $\gamma\in(0,1)$ such that for every $\rho\in \mathcal{D}_{\beta,L}^\alpha(\rho_0,\varepsilon)$,~it~holds
\begin{enumerate}
    \item \emph{quasi-irreducibility}:  $\wedge^i\rho$,
is quasi-irreducible for $i=1,\dots,m-1$,
\item \emph{simple spectrum}: $\lambda_1(\xi,\rho)>\cdots>\lambda_m(\xi,\rho)$ for all $\xi\in\I(\rho)$,
\item \emph{extremal hyperbolicity}: $\lambda_1(\xi,\rho)>0>\lambda_m(\xi,\rho)
 \quad\text{for every }\xi\in\I(\rho)$,
 \item \emph{expansion}: $\rho$ is $k$-expanding on average for all $k=1,\dots,m-1$,
 \item \emph{coexpansion}: $\rho$ is $k$-coexpanding on average for all $k=1,\dots,m-1$,
 \item \emph{H\"older continuity}: for every $\rho,\rho'\in\mathcal D^\alpha_{\beta,L}(\rho_0,\varepsilon)$ and  $\mu\in\I(\rho)$, $\mu'\in\I(\rho')$,
 \begin{equation*}
 \bigl|\lambda_i(\mu,\rho)-\lambda_i(\mu',\rho')\bigr|
 \le
 C\bigl(W_d(\mu,\mu')+W_{d_{C^1},\beta}(\rho,\rho')\bigr)^\gamma
 \qquad  i=1,\dots, m.
\end{equation*}
\end{enumerate}
\end{corollary}

\begin{proof}
For \textup{(i)}, the neighborhoods $U_i$ can be
chosen with uniform hyperbolic cone estimates.
Consequently, for some $c>0$,
$\lambda_1(\mu,\rho_0)\ge c>0>-c\ge\lambda_2(\mu,\rho_0)$
for every $\mu\in\I(\rho_0)$. We verify that $\rho_0$ is quasi-irreducible. Let $K$ be the
projectivization of the common closed unstable cone field,
and let $\hat P$ be the projective Markov operator. Since
$\rho_0(U_i)>0$, choose $g_i\in U_i$ belonging to the
$C^1$-support of $\rho_0$. For every $z=(x,[v])$,
transversality gives an index $i$ with
$v\notin E^s_{g_i}(x)$. Hence some iterate of the projective
action of $Dg_i$ sends $z$ into $\operatorname{int}K$.
The same holds for words sufficiently $C^1$-close to that
repeated word, which have positive probability. Thus, for
every $z$, some $n\ge1$ satisfies $\hat P^n1_K(z)>0$.
If $\hat\mu$ is a stationary projective lift of
$\mu\in\I(\rho_0)$, forward invariance of $K$ gives
\[
 \int1_{K^c}\hat P^n1_K\,d\hat\mu
 =\int\hat P^n1_K\,d\hat\mu-\hat\mu(K)=0
 \qquad\text{for every }n\ge1.
\]
Nonnegativity and the preceding accessibility property imply
$\hat\mu(K)=1$. In the fixed norm adapted to the unstable cone,
the one-step logarithmic expansion on $K$ has a
uniform positive lower bound. Therefore every
stationary projective lift has a positive
integral for this potential.
This means that $\lambda_-(\mu,\wedge^1\rho_0)>0$ for every $\mu\in \I(\rho_0)$ where $\lambda_-$ is defined in~\eqref{eq:lambdamenos} and $\wedge^1\rho_0:=(f\mapsto Df)_*\rho_0$. Since
$\lambda_-(\mu,\wedge^1\rho_0)
 =\lambda_-^{[1]}(\mu,\rho_0)$,
the reference law $\rho_0$ is expanding on average.
By~\cite[Cor.~IV(iii)]{BNM}, it is also
quasi-irreducible and coexpanding on average. These properties also imply extremal hyperbolicity, cf.~\cite[Cor.~II(i), II$^*$(i)]{BNM}. The following claim shows the persistence of these properties and concludes \textup{(1)--(5)}, and \textup{(6)} by Corollary~\ref{cor:diff} and  Remark~\ref{rem:derivative-full-spectrum}.

\begin{claim}\label{cl:expansion-coexpansion}
Let  $k\in \{1,\dots,m-1\}$. The following properties are $W_{d_{C^1},\beta}$-open on $\mathcal{D}_{\beta,L}^0$:
\begin{enumerate}
    \item $\wedge^k\rho$ is quasi-irreducible and $\lambda_{k}(\xi,\rho)>\lambda_{k+1}(\xi,\rho)$ for all $\xi\in\I(\rho)$,
    \item $\rho$ is $k$-expanding on average,
    \item $\rho$ is $k$-coexpanding on average.
\end{enumerate}
\end{claim}

 \begin{proof}
For \textup{(1)}, fix a reference law $\rho_0$ satisfying
the stated hypotheses. Using the normalization
in~\eqref{eq:law-normalize}, put
$\rho_k=(f\mapsto\mathcal N_k(Df))_*\rho$ and $ \beta_k=\beta/(2k-1)$.
The estimates~\eqref{eq:bundle-normalized-size}
and~\eqref{eq:bundle-normalized-transport}, with $\alpha=0$,
give
\[
 \int\mathcal S_0^{\beta_k}\,d\rho_k
 \le C_k^{\beta_k}L,
 \qquad
 W_{\delta_+,\beta_k}(\rho_k,\rho'_k)
 \le(2k-1)W_{d_{C^1},\beta}(\rho,\rho') \quad \text{for $\rho,\rho'\in\mathcal D^0_{\beta,L}$.}
\]
Normalization preserves the projective dynamics,
quasi-irreducibility, and the gap
$\lambda_1(\mu,\rho_k)-\lambda_2(\mu,\rho_k)
 =\lambda_k(\mu,\rho)-\lambda_{k+1}(\mu,\rho)$.
Thus Corollary~\ref{cor:uniform-vertical-gap}, transferred
to laws by Lemma~\ref{lem:realization}, proves
\textup{(1)}.

For \textup{(2)} and \textup{(3)}, according to~\cite[Def.~4 and 4$^*$]{BNM}, $\rho$ is $k$-expanding (resp.~$k$-coexpanding) on average if $\lambda_-^{[k]}(\rho)>0$ (resp.~$\widetilde\lambda_-^{[k]}(\rho)>0$) where these exponents are defined in Appendix~\ref{app:C1-semicontinuity}. By Proposition~\ref{prop:grassmannian-lsc}, both rates are
lower semicontinuous on
$(\mathcal D^0_{\beta,L},W_{d_{C^1},\beta})$.
Their strict positivity therefore defines open subsets
of this moment class, proving \textup{(2)} and \textup{(3)}.
\end{proof}

For \textup{(ii)}, the uniform-time law is coclean
by~\cite[Thm.~4.8]{DD26}. It is absolutely continuous with
respect to $\rho_0$ because $dt|_{[-T,T]}\ll\chi$.
Thus~\cite[Cor.~3.7]{DD26} gives coexpansion on average
for $\rho_0$. On a conservative surface this implies
quasi-irreducibility and $\lambda_1>0>\lambda_2$; see
\cite[Cor.~II$^*$(i) and Cor.~IV(iii)]{BNM}. As before, this concludes (1)--(6). The reference moment to apply Corollary~\ref{cor:diff} is automatic by compactness of the support of the law.

For \textup{(iii)}, the flat trivialization gives
$D(h_{B_n,b_n}\circ\cdots\circ h_{B_1,b_1})(x)=B_n\cdots B_1$.
Thus the exponents over every stationary base probability
are the matrix exponents. The classical Zariski-density
criterion of~\cite{GM89}, applied to every exterior power,
gives strong irreducibility and simplicity. In particular,
this proves quasi-irreducibility of all exterior derivative
laws: the projective marginal of any stationary lift is
stationary for the corresponding exterior matrix law and
realizes its top exponent. Since $\det B=1$, simplicity
also gives a positive top and a negative bottom exponent.
Moreover, $\scrS(Dh_{B,b})=2\|B\|+\|B^{-1}\|$, so the
displayed matrix moment controls the derivative moment. Thus, we can apply Corollary~\ref{cor:diff} and Remark~\ref{rem:derivative-topologies} for
$i=1,\ldots,m$, taking a common neighborhood and
common constants as in
Remark~\ref{rem:derivative-full-spectrum}. Thus \textup{(1)}, \textup{(2)}, and \textup{(6)} hold in a
neighborhood, and \textup{(3)} holds at the reference law.

For \textup{(iv)}, the right-invariant frame descends to $M$
and identifies the derivative with
$\operatorname{Ad}(a)u=aua^{-1}$ on $\mathfrak{sl}(2,\mathbb R)$.
This representation is irreducible and proximal; for $t>0$,
$\operatorname{Ad}(\operatorname{diag}(e^t,e^{-t}))$ has
eigenvalues $e^{2t},1,e^{-2t}$. Its second exterior power is
its dual, up to the determinant representation. The same
Zariski-density criterion and stationary-marginal argument
apply to both exterior powers. If $\ell>0$ is the top
exponent of the standard two-dimensional matrix law, the
derivative spectrum over every stationary base probability
is $(2\ell,0,-2\ell)$. Again, the reference moment to apply Corollary~\ref{cor:diff} is automatic by compactness of the support of the law. Thus \textup{(1)}, \textup{(2)}, and \textup{(6)} hold in a
neighborhood, and \textup{(3)} holds at the reference law.

To obtain the conclusions \textup{(4)} and \textup{(5)} in the models (iii) and (iv) we use the following claim.

\begin{claim}\label{cl:expansion-stability}
Let $\rho_0\in\mathrm{Prob}(\mathrm{Diff}_{\rm vol}^1(M))$
satisfy the moment condition~\eqref{eq:log-moment}. Assume that it has
simple spectrum over every stationary probability and quasi-irreducible exterior powers. Then,  $\rho_0$ is $k$-expanding  and $k$-coexpanding on average for every $k=1,\dots,m-1$.
\end{claim}

\begin{proof}
The Pl\"ucker identification and the variational formula
in~\cite[Sect.~8.1 and (4.1)]{BNM} give
\begin{equation}\label{eq:grassmannian-exterior-comparison}
 \lambda_-(\mu,\wedge^k\rho_0)
 \le\lambda_-^{[k]}(\mu,\rho_0)
 \le\Sigma_k(\mu,\rho_0)
 =\lambda_1(\mu,\wedge^k\rho_0)
 \qquad\text{for every }\mu\in\I(\rho_0).
\end{equation}
Quasi-irreducibility of $\wedge^k\rho_0$ forces equality
throughout. Hence $\rho_0$ is $k$-quasi-irreducible in the
sense of~\cite[Def.~4]{BNM}.
Since $\rho_0$ preserves volume and has simple spectrum,
$\Sigma_k(\mu,\rho_0)>0$ for every $\mu\in\I(\rho_0)$
and $1\le k<m$, as observed in~\cite[Sect.~4.2]{BNM}.
Thus $\rho_0$ is $k$-expanding on average.
The conservative case of~\cite[Cor.~V]{BNM} then gives
$(m-k)$-coexpansion on average.
Varying $k$ proves the claim.
\end{proof}

The reference laws in \textup{(iii)} and \textup{(iv)}
satisfy the hypotheses of
Claim~\ref{cl:expansion-stability}.
Claim~\ref{cl:expansion-coexpansion}, applied for
$k=1,\dots,m-1$, therefore gives \textup{(4)} and
\textup{(5)} after reducing $\varepsilon$.
In particular, $\rho$ is expanding and coexpanding  on average and thus $\lambda_1(\xi,\rho)>0>\lambda_m(\xi,\rho)$
for every $\xi\in\I(\rho)$, cf.~\cite[Cor.~II(i), II$^*$(i)]{BNM}. This proves \textup{(3)} and completes the proof.
\end{proof}

Example (i) includes nonconservative reference laws, while the reference laws in the models (ii)--(iv) are in the space of conservative diffeomorphisms of $M$. The next subsection studies this setting from a generic point of view.

\subsection{Genericity in the conservative setting}
\label{sec:abundance}

In what follows,  $M$ denotes a closed connected Riemannian manifold of dimension $m\ge2$. Potrie~\cite[Thm.~0.2]{Pot22} and Elliott
Smith~\cite[Thm.~1.3]{ES23} construct finitely supported
expanding laws inside any nonempty smooth open set of conservative
diffeomorphisms, on the torus and on general closed manifolds,
respectively. On surfaces, expansion supplies the simple spectrum
needed here. To prove Theorem~\ref{thm:all-dimensional-abundance} in higher dimensions one must also separate adjacent
exponents. The following lemma does this by adding a small conservative perturbation.
For finite $r\ge1$, $d_{C^r}$ denotes a standard $C^r$ distance
that includes the inverse-derivative term in~\eqref{eq:C1-costs};
for noninteger $r$, it includes the usual H\"older seminorm of
the highest derivative. We choose these costs to dominate
$d_{C^1}$. For $r=\infty$, use
\[
 d_{C^\infty}(f,g)
 :=d_{C^1}(f,g)+\sum_{j=2}^\infty2^{-j}
                       \min\{1,d_{C^j}(f,g)\},
\]
which induces the $C^\infty$ topology.

\begin{lemma}\label{lem:jet-approximation}
Fix $1\leq r\leq \infty$.  Every finitely supported $\tau\in\mathrm{Prob}(\mathrm{Diff}^{r}_{\mathrm{vol}}(M))$ is a
$W_{d_{C^r}}$-limit of compactly supported laws $\rho_j$ on
$\mathrm{Diff}^{r}_{\mathrm{vol}}(M)$
with the following properties:
\begin{enumerate}[label=\textup{(\roman*)}]
\item $\I(\rho_j)=\{\mathrm{vol}_M\}$,
\item $\lambda_1(\mathrm{vol}_M,\rho_j)>\cdots>
       \lambda_m(\mathrm{vol}_M,\rho_j)$,
\item $\wedge^i\rho_j:=(h\mapsto\wedge^iDh)_*\rho_j$ is quasi-irreducible for
       every $i=1,\dots,m-1$.
\end{enumerate}
\end{lemma}

The proof of the above lemma is developed in Appendix~\ref{app:abundance}. Here we conclude the proof of a slight generalization of
Theorem~\ref{thm:all-dimensional-abundance} assuming this lemma. Recall that $\mathrm{Prob}(Y)$ denotes the set of Radon Borel probability measures on a metric space $(Y,d_0)$. Given a possibly different metric $d$ on $Y$ and $\beta\in(0,1]$ define
$$
\mathscr{P}_\beta(Y,d)=\left\{\rho \in \mathrm{Prob}(Y): \int d(y,y_0)^\beta \, d\rho(y)<\infty\right\}
$$
for some (and hence every) $y_0\in Y$. We omit $d$ when the metric is understood, i.e., $d=d_0$. Radon regularity is always taken for the topology of the
underlying map space, not merely for a weaker comparison cost.

\begin{lemma} \label{lem:moment-equivalence} Let $\rho \in \mathrm{Prob}(\mathrm{Diff}^{1+\alpha}(M))$ for $\alpha\in[0,1]$. Then for any $\beta\in (0,1]$,
$$
  \int \mathcal{S}_\alpha(Df)^\beta \, d\rho(f) <\infty \quad \iff \quad \rho \in \mathscr{P}_\beta(\mathrm{Diff}^{1+\alpha}(M),d_{C^{1+\alpha}}).
$$
\end{lemma}
\begin{proof}
Since $M$ is closed and carries its geodesic distance,
$\Lip(f)=\|Df\|_\infty$. Thus
\[
 \mathcal S_\alpha(Df)
 =2\|Df\|_\infty+\|(Df)^{-1}\|_\infty+[Df]_\alpha.
\]
The triangle inequality for the norms and seminorm gives $\mathcal S_\alpha(Df)
 \le\mathcal S_\alpha(D\mathrm{id})
       +2d_{C^{1+\alpha}}(f,\mathrm{id})$.
Conversely,
\begin{align*}
 d_{C^{1+\alpha}}(f,\mathrm{id})
 &\le\operatorname{diam}(M)
      +\|Df\|_\infty+1+\|(Df)^{-1}\|_\infty+1
      +[Df]_\alpha+[D\mathrm{id}]_\alpha\\
 &\le\operatorname{diam}(M)+2+[D\mathrm{id}]_\alpha
      +\mathcal S_\alpha(Df).
\end{align*}
Here $[D\mathrm{id}]_\alpha$ is finite for the fixed
Lipschitz realization, and $[D\mathrm{id}]_0=0$
by convention. Raising both inequalities to the power
$\beta$, using $(a+b)^\beta\le a^\beta+b^\beta$,
and integrating proves the equivalence.
\end{proof}

Restricting to laws satisfying
$\int(\log^+\|Df\|_\infty+\log^+\|(Df)^{-1}\|_\infty)\,d\rho(f)<\infty$, let
\begin{equation*} 
\begin{aligned}
    \mathscr G:=\{\rho \in \mathrm{Prob}&(\mathrm{Diff}^1(M)) : \ \wedge^i\rho \ \text{is quasi-irreducible for $i=1,\dots,m-1$ and } \\
    &\lambda_1(\xi,\rho)>\dots>\lambda_m(\xi,\rho) \ \text{for every $\xi\in \I(\rho)$}  \}.
\end{aligned}
\end{equation*}
The models (ii)--(iv) in Section~\ref{sec:anosov} belong to $\mathscr G\cap \mathscr{P}_\beta(\mathrm{Diff}^r_{\rm vol}(M),d_{C^{1+\alpha}})$ for suitable $\alpha\in(0,1]$, $\beta\in(0,1]$ and every $r\ge1+\alpha$. To simplify notation, we say that a set $Y$ is open or dense in $(X,d)$ when $Y\cap X$ is open or dense in $X$, respectively.

\begin{theorem}\label{thm:abundance-C1-Cr}
Fix $\beta\in(0,1]$ and $1\le r\le\infty$. The following statements hold:
\begin{enumerate}[label=\textup{(\roman*)},itemsep=0.2cm,leftmargin=0.8cm]
\item \emph{Openness}:
The set $\mathscr G$ is $W_{d_{C^1},\beta}$-open in $\mathscr P_\beta(\mathrm{Diff}^1_{\mathrm{vol}}(M))$; %
\item \emph{Density}:
The set $\mathscr G$ is $W_{d_{C^r},\beta}$-dense in
$\mathscr P_\beta(\mathrm{Diff}^r_{\mathrm{vol}}(M))$; %
\item \emph{Stability}:
Every $\rho_0\in\mathscr G \cap \mathrm{Prob}(\mathrm{Diff}^1_{\mathrm{vol}}(M))$ with $\int \mathcal{S}_0(Df)^\beta \, d\rho_0(f) <\infty$ admits a $W_{d_{C^1},\beta}$-neighborhood $\mathcal U$ in $\mathscr P_\beta(\mathrm{Diff}^1(M))$  on which properties \textup{(1)--(5)} of Corollary~\ref{cor:anosov} hold.  Moreover, for each $i=1,\dots,m$, the Lyapunov exponent $\lambda_i(\mu,\rho)$ is
\begin{enumerate}[label=\textup{(\alph*)},leftmargin=0.7cm,itemsep=0.2cm,topsep=0.2cm]
    \item $(W_d+W_{d_{C^1},\beta})$-continuous on $\{(\mu,\rho):\rho\in\mathcal U,\,\mu\in\I(\rho)\}$,
    \item locally uniformly H\"older $(W_d+W_{d_{C^1},\beta})$-continuous  on $\{(\mu,\rho):\rho\in\mathcal U\cap\mathcal{D}_{\beta,L}^\alpha,\,\mu\in\I(\rho)\}$ for every $\alpha\in(0,1]$ and $L<\infty$. In particular, if $\rho_0\in\mathcal D_{\beta,L}^\alpha$, then \textup{(6)} of Corollary~\ref{cor:anosov} holds on $\mathcal D_{\beta,L}^\alpha(\rho_0,\varepsilon)$ for some $\varepsilon>0$.
\end{enumerate}
\end{enumerate}
\end{theorem}
\begin{proof}
For (i), fix
$\rho_0\in\mathscr G\cap
\mathscr P_\beta(\mathrm{Diff}^1_{\mathrm{vol}}(M))$.
By Lemma~\ref{lem:moment-equivalence}, choose
$L_0>\int\mathcal S_0(Df)^\beta\,d\rho_0$.
Since
$|\mathcal S_0(Df)-\mathcal S_0(Dg)|
 \le2d_{C^1}(f,g)$,
Lemma~\ref{lem:moment-control} gives
\[
 \int\mathcal S_0(Df)^\beta\,d\rho
 \le
 \int\mathcal S_0(Df)^\beta\,d\rho_0
 +2^\beta W_{d_{C^1},\beta}(\rho,\rho_0)^\beta.
\]
Consequently, a sufficiently small
$W_{d_{C^1},\beta}$-neighborhood of $\rho_0$
among general laws lies in $\mathcal D^0_{\beta,L_0}$.
Applying Claim~\ref{cl:expansion-coexpansion}\textup{(1)}
for $k=1,\dots,m-1$ gives a smaller neighborhood
$\mathcal U$ on which all exterior powers remain
quasi-irreducible and the spectrum remains simple.
Its intersection with the conservative laws proves
\textup{(i)}.

To prove \textup{(ii)}, take $\rho \in \mathscr{P}_\beta(\mathrm{Diff}^r_{\mathrm{vol}}(M))$. Radon regularity and the finite $\beta$-moment allow approximation by finitely supported laws: truncate to compact sets with small complementary $d_{C^r}^\beta$-moment, then replace each compact set by a finite metric net. Thus there are finitely supported laws $\tau_j$ such that $W_{d_{C^r},\beta}(\tau_j,\rho)^\beta<1/j$. By Lemma~\ref{lem:jet-approximation} and
$W_{c,\beta}\le W_c$, choose compactly $C^r$-supported laws
$\rho_j$ satisfying its conclusions and
$W_{d_{C^r},\beta}(\rho_j,\tau_j)^\beta<1/j$.
Each $\rho_j$ belongs to $\mathscr G$: its only stationary
probability is $\mathrm{vol}_M$, its spectrum over this
probability is simple, and all its exterior powers are
quasi-irreducible. Its compact support also gives a finite
$d_{C^r}$-moment. Finally,
\[
 W_{d_{C^r},\beta}(\rho_j,\rho)^\beta
 \le W_{d_{C^r},\beta}(\rho_j,\tau_j)^\beta
       +W_{d_{C^r},\beta}(\tau_j,\rho)^\beta<\frac2j,
\]
by the triangle inequality for $W_{c,\beta}^\beta=W_{c^\beta}$.
This proves density for every  $r\ge1$ and for $r=\infty$.

For (iii), let $\rho_0$ be as in the statement and choose
$\mathcal U\subset\mathcal D^0_{\beta,L_0}$ as in
\textup{(i)}. Since $\rho_0$ is conservative,
Claim~\ref{cl:expansion-stability} gives expansion and
coexpansion on average in every dimension $k=1,\dots,m-1$.
By Claim~\ref{cl:expansion-coexpansion}, these properties
persist after reducing $\mathcal U$.
Properties \textup{(1)}, \textup{(2)}, \textup{(4)},
and \textup{(5)} therefore hold throughout $\mathcal U$.
Taking $k=1$ in the expansion and coexpansion inequalities
gives $\lambda_1(\mu,\rho)>0>\lambda_m(\mu,\rho)$
for every $\mu\in\I(\rho)$, proving \textup{(3)}.

For \textup{(a)}, apply
Proposition~\ref{prop:grassmannian-lsc}\textup{(i)}
on the common moment class $\mathcal D^0_{\beta,L_0}$.
For every $1\le k<m$, quasi-irreducibility of
$\wedge^k\rho$ throughout $\mathcal U$ gives
\[
 \lambda_-^{[k]}(\mu,\rho)=\Sigma_k(\mu,\rho)
 \qquad
 \text{for every $\rho\in\mathcal U$ and $\mu\in\I(\rho)$},
\]
by~\eqref{eq:grassmannian-exterior-comparison}.
The proposition therefore makes $\Sigma_k$ both jointly
lower and jointly upper semicontinuous, hence jointly
continuous. It also gives joint continuity of $\Sigma_m$.
Setting $\Sigma_0=0$ and using
$\lambda_i=\Sigma_i-\Sigma_{i-1}$ proves \textup{(a)}.

Finally, fix $\alpha\in(0,1]$, $L>0$, and
$\rho_*\in\mathcal U\cap\mathcal D^\alpha_{\beta,L}$.
All exterior-power and simplicity hypotheses hold
at $\rho_*$. Corollary~\ref{cor:diff} and
Remark~\ref{rem:derivative-full-spectrum} therefore give
a uniform H\"older estimate for all exponents on a
sufficiently small neighborhood of $\rho_*$
within $\mathcal D^\alpha_{\beta,L}$.
This proves local uniform H\"older continuity in
\textup{(b)}.
If $\rho_0\in\mathcal D^\alpha_{\beta,L}$, take
$\rho_*=\rho_0$ and reduce the radius so that
$\mathcal D^\alpha_{\beta,L}(\rho_0,\varepsilon)
 \subset\mathcal U$.
Then conclusion \textup{(6)} of
Corollary~\ref{cor:anosov} holds on this neighborhood.
\end{proof}

Taking $r=1+\alpha$ and $\beta=1$ proves
Theorem~\ref{thm:all-dimensional-abundance}.
Indeed, density now holds in the full $C^{1+\alpha}$
Wasserstein topology, also for noninteger $1+\alpha$.
Openness follows from \textup{(i)} and
$W_{d_{C^1}}\le W_{d_{C^{1+\alpha}}}$.
Finally, Lemmas~\ref{lem:moment-equivalence}
and~\ref{lem:moment-control} put a sufficiently small
strong neighborhood of each reference law in a common
$\mathcal D^\alpha_{1,L}$, so \textup{(iii)} gives all
its stated stability and H\"older conclusions.

\subsection{Discrete Euler-Lagrange torus maps}
\label{sec:bxy}

Fix $\alpha\in (0,1]$ and $\ell\in\mathbb Z$. For a real periodic function $V\in C^{1+\alpha}(\mathbb T,\mathbb R)$, put
\[
 h(x)=\ell x+V(x),\qquad
 B_{V}(x,y):=(h(x)-y,x)\mod{\mathbb Z^2},
\]
so that $B_{V}$ is an area-preserving diffeomorphism with
\[
 DB_{V}(x,y)=M_{h'(x)},\qquad
 M_c=\begin{pmatrix}c&-1\\1&0\end{pmatrix}.
\]
This covers all maps $(x,y)\mapsto(h(x)-y,x)$ with
$h\in C^{1+\alpha}(\mathbb T,\mathbb T)$. Indeed, any lift of $h$
has the form $\ell x+V(x)$, where $\ell$ is the degree of $h$
and $V$ is periodic. The degree is locally constant in the $C^0$ topology.
The orbits $(x_n,y_n)$ of $B_V$ satisfy $y_{n+1}=x_n$ and the second-order recurrence
\[
 x_{n+1}+x_{n-1}=\ell x_n+V(x_n) \mod 1,
\]
which is a discrete Euler-Lagrange equation~\cite{MW01} modulo one.
Indeed, on the universal cover, choose a primitive $G$ of the periodic
lift of $V$ and set
\[
 \mathcal L(x,y)=\tfrac12(y-x)^2-U(x),
 \qquad U(x)=\tfrac{2-\ell}{2}x^2-G(x).
\]
Then the Euler-Lagrange equation gives
\[
 0=\partial_2\mathcal L(x_{n-1},x_n)+\partial_1\mathcal L(x_n,x_{n+1})
 =\ell x_n+V(x_n)-x_{n-1}-x_{n+1}.
\]
The family includes the following examples.
\begin{enumerate}[label=$\bullet$,leftmargin=0.5cm]
\item For $\ell=0$ one obtains the conservative H\'enon-like maps
$(L\psi(x)+a-y,x)$ of Blumenthal-Xue-Young~\cite{BXY}.
\item For $\ell=-1,0,1$, respectively, one has $\ell=2\cos\omega$
at $\omega=2\pi/3,\pi/2,\pi/3$. With sinusoidal kicks this gives
the recurrence associated with the crystallographic web maps
of Zaslavskii et al.~\cite{ZZSUC86}.
\item For $\ell=2$ one obtains the generalized standard maps of
Section~\ref{sec:standard}. The recurrence includes the
Frenkel--Kontorova equation with a periodic potential when $V$
has zero mean~\cite{ALD83}.
\item For $|\ell|\ge3$ the maps are nonlinear perturbations of the
hyperbolic toral automorphism $(x,y)\mapsto(\ell x-y,x)$, since
$\det M_\ell=1$ and $|\operatorname{tr} M_\ell|>2$.
\end{enumerate}
All projective fibers are identified with $\mathrm P(\mathbb R^2)$ by the canonical trivialization of $T\mathbb T^2$.  We perturb $B_V$ by translations,
\[
 f^B_{V,t}(z)=B_{V}(z)+t,\qquad
 \rho^B_{V,\chi}=(t\mapsto f^B_{V,t})_*\chi,
 \qquad\chi\in\mathrm{Prob}(\mathbb T^2).
\]
A law on $\mathbb R^2$ is included by reduction modulo $\mathbb Z^2$.
In particular, directional noise has the form
$\chi=(s\mapsto sv\bmod\mathbb Z^2)_*\widetilde\chi$ for $v\in \mathbb{R}^2\setminus \{0\}$ and $\widetilde\chi \in \mathrm{Prob}(\mathbb{R})$. Notice that $\mathrm{vol}_{\mathbb T^2}$ is $\rho_{V,\chi}$-stationary. Write
\[
 \lambda_i(V,\chi)=\lambda_i(\mathrm{vol}_{\mathbb T^2},\rho^B_{V,\chi}),
 \qquad
 D\bigl((V,\chi),(W,\chi')\bigr)
 =\|V-W\|_{C^1}+W_{d_{\mathbb T^2}}(\chi,\chi'),
\]
and $\|V\|_{C^{1+\alpha}}=\|V\|_\infty+\|V'\|_\infty+[V']_\alpha$.

\begin{theorem}\label{thm:bxy}
Fix a nonconstant $V_0\in C^{1+\alpha}(\mathbb T,\mathbb R)$.
Assume that the reference noise law $\chi_0$ satisfies either
\begin{enumerate}[label=\textup{(\roman*)}]
\item $\chi_0\ll\mathrm{vol}_{\mathbb T^2}$; or
\item $\chi_0=(s\mapsto sv_0\bmod\mathbb Z^2)_*\widetilde\chi_0$,
where $\widetilde\chi_0\ll\operatorname{Leb}_{\mathbb R}$,
$v_0=(a,b)\ne0$, and
\begin{equation}\label{eq:henon-level-set}
 \mathrm{vol}_{\mathbb T}
 \bigl(\{x:ab(\ell+V_0'(x))=a^2+b^2\}\bigr)=0
 \quad\text{if }ab\ne0.
\end{equation}
\end{enumerate}
Then $\rho_0:=\rho^B_{V_0,\chi_0}$ has the unique stationary probability
$\mathrm{vol}_{\mathbb T^2}$, is quasi-irreducible, expanding and
coexpanding on average, and satisfies
$\lambda_1(V_0,\chi_0)>0>\lambda_2(V_0,\chi_0)$.

For every $R\ge\|V_0\|_{C^{1+\alpha}}$, there exist
$\varepsilon,C>0$ and $\gamma\in(0,1)$ such that
\begin{equation}\label{eq:bxy-holder}
 |\lambda_i(V,\chi)-\lambda_i(W,\chi')|
 \le C D\bigl((V,\chi),(W,\chi')\bigr)^\gamma,
 \qquad i=1,2,
\end{equation}
whenever $\|V\|_{C^{1+\alpha}},\|W\|_{C^{1+\alpha}}\le R$ and
$(V,\chi)$, $(W,\chi')$ are within $D$-distance $\varepsilon$ of
$(V_0,\chi_0)$.  More generally, for every $\beta\in(0,1]$ and
$L\ge\mathcal S_\alpha(DB_{V_0})^\beta$, one has
\begin{equation}\label{eq:bxy-moment-holder}
 |\lambda_i(\mu,\rho)-\lambda_i(\mu',\rho')|
 \le C\bigl(W_{d_{\mathbb T^2}}(\mu,\mu')
             +W_{d_{C^1},\beta}(\rho,\rho')\bigr)^\gamma,
 \qquad i=1,2,
\end{equation}
for all $\rho,\rho'\in\mathcal D^\alpha_{\beta,L}(\rho_0,\varepsilon)$
and $\mu\in\I(\rho)$, $\mu'\in\I(\rho')$.
\end{theorem}

The perturbed laws $\chi,\chi'$ in~\eqref{eq:bxy-holder} are arbitrary
probabilities on $\mathbb T^2$; they need not be absolutely continuous
or supported on the reference direction. Condition~\eqref{eq:henon-level-set}
is unnecessary for horizontal ($v_0=(1,0)$) or vertical noise ($v_0=(0,1)$) and holds for every
nonzero direction $v_0$ when $V_0$ is nonconstant and real analytic.

\begin{remark}\label{rem:directional}
Let $\chi,\chi'$ be induced by $(v,\widetilde\chi)$ and
$(v',\widetilde\chi')$, respectively, as above. Suppose that the
reference law $\widetilde\chi_0$ has finite first moment. Pushing forward
couplings and using $sv-s'v'=s(v-v')+(s-s')v'$ gives
\[
 W_{d_{\mathbb T^2}}(\chi,\chi')
 \le \|v-v'\|\int |s|\,d\widetilde\chi
     + \|v'\|\,W_{|\cdot|}(\widetilde\chi,\widetilde\chi').
\]
Since
$\int |s|\,d\widetilde\chi \le \int |s|\,d\widetilde\chi_0 + W_{|\cdot|}(\widetilde\chi,\widetilde\chi_0)$,
whenever $W_{|\cdot|}(\widetilde\chi,\widetilde\chi_0)\le 1$ and $\|v'-v_0\|\le 1$, we obtain
\[
 W_{d_{\mathbb T^2}}(\chi,\chi')
 \le C_0\bigl(\|v-v'\|+W_{|\cdot|}(\widetilde\chi,\widetilde\chi')\bigr),
 \qquad
 C_0:=1+\max\!\Bigl\{\|v_0\|,\int |s|\,d\widetilde\chi_0\Bigr\}.
\]
Thus all the translation-law estimates also give local H\"older estimates in the direction and real noise law.
For fixed $v$, the bound $d_{\mathbb T^2}(sv,s'v)\le\|v\||s-s'|$ requires no moment assumption. Nor is one needed
when the law is compared directly on the torus.
\end{remark}

\begin{remark}
The conservative model of Blumenthal-Xue-Young~\cite{BXY}
corresponds to $\ell=0$ and $V=L\psi+a$, with $\psi$ nonconstant
and periodic. Every $L_0\ne0$ and every $a_0$ are allowed for full,
horizontal or vertical absolutely continuous reference noise.
Oblique directions are also allowed under~\eqref{eq:henon-level-set},
in particular for every nonconstant analytic $\psi$.
Choosing real representatives of $a,a'$ with $|a-a'|=d_{\mathbb T}(a,a')$
does not change either torus map. Writing $\lambda_i(L,a,\psi,\chi)=\lambda_i(L\psi+a,\chi)$,
the theorem gives locally, on bounded $C^{1+\alpha}$ classes, for $i=1,2$,
\[
|\lambda_i(L,a,\psi,\chi)-\lambda_i(L',a',\psi',\chi')|\le C\bigl(|L-L'|+d_{\mathbb T}(a,a')+
       \|\psi-\psi'\|_{C^1}+W_{d_{\mathbb T^2}}(\chi,\chi')\bigr)^\gamma.
\]
There is no large-$L$ restriction. The quantitative large-parameter
estimates in~\cite{BXY} concern a different conclusion.
Remark~\ref{rem:directional} gives estimates in the noise direction
and its real law. General, possibly nonconservative perturbations
are covered by Corollary~\ref{cor:diff} and
Theorem~\ref{thm:abundance-C1-Cr}(iii); input translations are covered
by Remark~\ref{rem:inside-noise}.
\end{remark}

We first give two criteria that will also be used in
Section~\ref{sec:schrodinger}.

\begin{proposition}\label{prop:rank-two-criterion}
Let $\pi:\mathbb T^n\times\mathbb R^2\to\mathbb T^n$ be the trivial bundle and let
$\rho_0\in\mathrm{Prob}(\mathrm L^\alpha(\pi))$ satisfy
$\int\scrS^\beta\,d\rho_0<\infty$ for some $\beta \in (0,1]$.
Assume that  $\I(\rho_0^\pi)=\{\mathrm{vol}_{\mathbb T^n}\}$, and that there is no
measurable family $z \in \mathbb{T}^n\mapsto\eta_z\in\mathrm{Prob}(\mathrm P(\mathbb R^2))$
satisfying
\begin{equation}\label{eq:model-invariant-family}
 \widehat{F(z)}_*\eta_z=\eta_{f(z)}
 \quad\text{for }(\rho_0\times\mathrm{vol}_{\mathbb T^n})
 \text{-a.e. }(F,z),\qquad f=F^\pi.
\end{equation}
Then $\rho_0$ is quasi-irreducible,
$\lambda_1(\mathrm{vol}_{\mathbb T^n},\rho_0)>
\lambda_2(\mathrm{vol}_{\mathbb T^n},\rho_0)$, and $\hat\rho_0=(F\mapsto \hat F)_*\rho_0$
has a unique stationary probability. Consequently,
Theorem~\ref{thm:distribution} applies to both Lyapunov exponents.
\end{proposition}

\begin{proof}
Write $\mu=\mathrm{vol}_{\mathbb T^n}$. By uniqueness, $\mu$ is
ergodic. Take a stationary projective lift $\hat\mu$ of $\mu$,
obtained by Ces\`aro averaging any lift, and disintegrate it as
$d\hat\mu(z,\ell)=d\eta_z(\ell)\,d\mu(z)$. For
$\mathbb P=\rho_0^{\mathbb N}$, the skew product
$(\omega,z)\mapsto(\sigma\omega,\omega_0^\pi(z))$ preserves
$\mathbb P\times\mu$. Its projective extension preserves
$\mathbb P\times\hat\mu$, whose conditional probabilities over
$(\omega,z)$ are $\eta_z$. The moment assumption gives logarithmic
integrability of the fiber maps and their inverses. If the exponents
coincided, Ledrappier's invariance principle~\cite[Prop.~2 and Thm.~3]{Led86}
would give~\eqref{eq:model-invariant-family}, as in the proof
of~\cite[Prop.~3.1]{BM20}. Thus the spectrum is simple.

If quasi-irreducibility failed, the equator characterization
\cite[Prop.~5.2]{BNM} would give a proper nonzero
invariant measurable subbundle. In rank two this is a line field
$z\mapsto\ell_z$, whose Dirac family $\eta_z=\delta_{\ell_z}$
also satisfies~\eqref{eq:model-invariant-family}. This is excluded
by assumption. Corollary~\ref{cor:uniform-vertical-gap} now gives
a unique stationary projective lift of the unique base probability,
and Theorem~\ref{thm:distribution}, with $m=2$, applies for $k=1,2$.
\end{proof}

\begin{lemma}\label{lem:translation-invariance}
Let $B:\mathbb T^n\to\mathbb T^n$ preserve $\mathrm{vol}_{\mathbb T^n}$. Fix $\chi \in \mathrm{Prob}(\mathbb{T}^n)$ and write $T_\xi(z)=z+\xi$. Let $u,w:\mathbb T^n\to Y$ be Borel maps into a separable
metric space such that
\[
 u(B(z)+ t)=w(z)
 \quad\text{for }(\chi\times \mathrm{vol}_{\mathbb T^n})\text{-a.e.~}(t,z).
\]
\begin{enumerate}[label=\textup{(\roman*)},leftmargin=0.6cm,itemsep=0.2cm]
\item If
\begin{equation}\label{eq:translation-fourier}
|\widehat\chi(j)|<1 \quad \text{for every $j\in\mathbb Z^n\setminus\{0\}$, where $\widehat\chi(j)=\int e^{2\pi i\langle j,t\rangle}\,d\chi$},
\end{equation}
there is $c\in Y$~such~that $u(z)=c$ for $\mathrm{vol}_{\mathbb T^n}$-a.e.~$z$.
\item If $n=2$, $\chi=(s\mapsto sv \, \mod \mathbb Z^2)_*\widetilde\chi$ with $v\in\mathbb R^2\setminus\{0\}$ and $\widetilde\chi\ll\operatorname{Leb}_{\mathbb R}$, then
\[
 u\circ T_{sv}=u\quad \mathrm{vol}_{\mathbb T^2}\text{-a.e.~for every }s,
 \qquad u\circ B=w\quad \mathrm{vol}_{\mathbb T^2}\text{-a.e.}
\]
If $v$ has irrational direction, $u$ is constant $\mathrm{vol}_{\mathbb T^2}$-a.e.
In the rational case, writing
$v$ as a nonzero multiple of a primitive vector
$(a,b)\in\mathbb Z^2$, there is a Borel map $q:\mathbb T\to Y$
such that $u(x,y)=q(ay-bx)$  $\mathrm{vol}_{\mathbb T^2}\text{-a.e.}$
\end{enumerate}
\end{lemma}

\begin{proof}
By Fubini's theorem, there is a Borel set $E\subset\mathbb T^n$ of full $\chi$-measure  such that the assumed identity holds $\mathrm{vol}_{\mathbb T^n}$-a.e.~for every $t\in E$. Comparing two parameters gives
\[
 u(B(z)+t)=u(B(z)+t')
 \quad \mathrm{vol}_{\mathbb T^n}\text{-a.e.~$z$},\qquad t,t'\in E.
\]
Since $T_{t'}\circ B$ preserves $\mathrm{vol}_{\mathbb T^n}$ and $T_{t-t'}\circ T_{t'}=T_{t}$, the above relation implies
\begin{align*}
 \mathrm{vol}_{\mathbb T^n}(\{u\circ T_{t-t'} \not = u\})
 &=\mathrm{vol}_{\mathbb T^n}\big((T_{t'}\circ B)^{-1}(\{u\circ T_{t-t'} \not = u\})\big) \\
 &=\mathrm{vol}_{\mathbb T^n}(\{u\circ T_{t}\circ B \not = u\circ T_{t'}\circ B\}) =0.
\end{align*}
Hence,
\begin{equation} \label{eq:uT}
    u\circ T_{t-t'}=u \quad  \mathrm{vol}_{\mathbb T^n}\text{-a.e.~for all } t,t'\in E.
\end{equation}
For \textup{(i)}, suppose first that $u:\mathbb T^n\to\mathbb R$ is bounded, and set $\widehat u(j):=\int u(z)e^{-2\pi i\langle j,z\rangle}\,d\mathrm{vol}_{\mathbb T^n}(z)$. For any $t,t'\in E$ and $j\in\mathbb Z^n$, substituting $u(z)=u(z+t-t')$ $\mathrm{vol}_{\mathbb T^n}$-a.e.\ and changing variables $z'=z+t-t'\mod{\mathbb Z^n}$ gives
\begin{align*}
 \widehat u(j)
 &= \int u(z+t-t')\,e^{-2\pi i\langle j,z\rangle}\,d\mathrm{vol}_{\mathbb T^n}(z) \\
 &= \int u(z')\,e^{-2\pi i\langle j,z'-(t-t')\rangle}\,d\mathrm{vol}_{\mathbb T^n}(z')
 = e^{2\pi i\langle j,t-t'\rangle}\widehat u(j),
\end{align*}
so $\bigl(e^{2\pi i\langle j,t-t'\rangle}-1\bigr)\widehat u(j)=0$. If $\widehat u(j)\ne 0$ for some $j\ne 0$, then $e^{2\pi i\langle j,t\rangle}=e^{2\pi i\langle j,t'\rangle}$ for all $t,t'\in E$. Fixing $t'\in E$ and setting $\zeta:=e^{2\pi i\langle j,t'\rangle}$ (so $|\zeta|=1$), since $\chi(E)=1$ we have $e^{2\pi i\langle j,t\rangle}=\zeta$ for $\chi$-a.e.\ $t$, and thus
\[
 \widehat\chi(j)=\int e^{2\pi i\langle j,t\rangle}\,d\chi(t)=\int \zeta\,d\chi(t)=\zeta,
\]
giving $|\widehat\chi(j)|=1$, a contradiction. Therefore $\widehat u(j)=0$ for all $j\ne 0$. Consequently, $u=\widehat u(0)$ $\mathrm{vol}_{\mathbb T^n}$-a.e. For a general separable metric space $Y$, let $(y_k)_{k\ge 1}$ be dense in $Y$ and put $\varphi_k(y):=\min\{1,d_Y(y,y_k)\}$. Each bounded real Borel function $\varphi_k\circ u$ satisfies $(\varphi_k\circ u)\circ T_{t-t'}=\varphi_k\circ u$ $\mathrm{vol}_{\mathbb T^n}$-a.e.\ for all $t,t'\in E$, so the scalar case gives a constant $c_k\in\mathbb R$ and a set $G_k\subset\mathbb T^n$ with $\mathrm{vol}_{\mathbb T^n}(G_k)=1$ on which $\varphi_k\circ u\equiv c_k$. Then $G:=\bigcap_{k\ge 1}G_k$ has $\mathrm{vol}_{\mathbb T^n}(G)=1$. Since the functions $\varphi_k$ separate points of $Y$, $u$ is constant on $G$.

For \textup{(ii)}, set $E_0:=\{s\in\mathbb R : sv\bmod\mathbb Z^2\in E\}$. Then $\widetilde\chi(E_0)=\chi(E)=1$, and since $\widetilde\chi\ll\operatorname{Leb}_{\mathbb R}$ we have $\operatorname{Leb}_{\mathbb R}(E_0)>0$. Choose a bounded Borel subset $E_1\subset E_0$ with $0<\operatorname{Leb}_{\mathbb R}(E_1)<\infty$.
By Steinhaus' theorem, $E_1-E_1$ contains a neighborhood $I$ of zero. Given any $s\in\mathbb R$, choose $k\in\mathbb N$ so that $s_0:=s/k\in I$. Hence $s_0v \equiv t - t' \mod{\mathbb Z^2}$ for $t,t'\in E$. Then, according to~\eqref{eq:uT}, $u\circ T_{s_0 v}=u$ $\mathrm{vol}_{\mathbb T^2}$-a.e. Since $T_{s_0 v}$ preserves $\mathrm{vol}_{\mathbb T^2}$, iterating this identity $k$ times yields
\[
 u\circ T_{sv}=u\circ (T_{s_0 v})^k=u \quad \mathrm{vol}_{\mathbb T^2}\text{-a.e.~for every }s\in\mathbb R.
\]
Taking any $s_1\in E_1$, substituting $u\circ T_{s_1 v}=u$ into $u(B(z)+s_1 v)=w(z)$ and using that $B$ preserves $\mathrm{vol}_{\mathbb T^2}$, we get $u\circ B=w$ $\mathrm{vol}_{\mathbb T^2}$-a.e.

Translations act continuously in measure on measurable maps into a separable metric space. Thus, in the irrational case, density of $\{sv:s\in\mathbb R\}$ in $\mathbb T^2$ makes $u$ invariant under every translation. Fubini's theorem gives that $u$ is constant~$\mathrm{vol}_{\mathbb T^2}$-a.e.

For a primitive rational direction $(a,b)$, choose integers $p_0,q_0$ with $ap_0+bq_0=1$. Consider the torus automorphism $(\xi,\zeta)=\Phi(x,y):=(p_0 x + q_0 y,\, ay - bx)$ and $R_s(\xi,\zeta):=(\xi+s,\zeta)$. Notice that $\Phi\circ T_{s(a,b)}=R_s\circ\Phi$. Define $\tilde u:=u\circ\Phi^{-1}:\mathbb T^2\to Y$. Because $\Phi$ preserves $\mathrm{vol}_{\mathbb T^2}$ and $u\circ T_{s(a,b)}=u$ $\mathrm{vol}_{\mathbb T^2}$-a.e.~for every $s\in\mathbb R$, we obtain that
\[
 \tilde u(\xi+s,\zeta)
 = u\big(\Phi^{-1}(R_s(\xi,\zeta))\big)
 = u\big(T_{s(a,b)}(\Phi^{-1}(\xi,\zeta))\big)
 = u\big(\Phi^{-1}(\xi,\zeta)\big)
 = \tilde u(\xi,\zeta)
\]
for $\mathrm{vol}_{\mathbb T^2}$-a.e.\ $(\xi,\zeta)\in\mathbb T^2$. Applying Fubini's theorem, we find $\xi_0\in\mathbb T$ such that
\[
 \tilde u(\xi,\zeta) = \tilde u(\xi_0,\zeta) \quad \text{for $\mathrm{vol}_{\mathbb T^2}$-a.e.~$(\xi,\zeta)$.}
\]
Defining the Borel measurable map $q:\mathbb T\to Y$ by $q(\zeta):=\tilde u(\xi_0,\zeta)$, we have
\[
 u(x,y) = \tilde u\big(\Phi(x,y)\big) = \tilde u(\xi,\zeta) = q(\zeta)=q(ay-bx)
 \qquad \text{for } \mathrm{vol}_{\mathbb T^2}\text{-a.e.~} (x,y). \qedhere
\]
\end{proof}

\begin{remark}\label{rem:hyp-i-ii}
Condition~\eqref{eq:translation-fourier} holds in either of the following cases.
\begin{itemize}
    \item $\chi$ is absolutely continuous with respect to $\mathrm{vol}_{\mathbb T^n}$, or
    \item the support of $\chi$ contains $t_1,t_2$ with
$\langle j,t_1-t_2\rangle\notin\mathbb Z$ for every nonzero $j\in\mathbb Z^n$.
\end{itemize}
Indeed, $|\widehat\chi(j)|=1$ would make
$e^{2\pi i\langle j,t\rangle}$ constant on the support.
\end{remark}

\begin{proof}[Proof of Theorem~\ref{thm:bxy}]
We divide the proof into three parts.

\medskip
\emph{1) Unique ergodicity.}
Write $B=B_{V_0}$, $h(x)=\ell x+V_0(x)$, $\rho_0=\rho_{V_0,\chi_0}$, and $P$ for the Markov operator of $\rho_0$. In case~\textup{(i)}, $P^*\delta_z\ll\mathrm{vol}_{\mathbb T^2}$ directly for every $z\in\mathbb T^2$ since $\chi_0\ll\mathrm{vol}_{\mathbb T^2}$. In case~\textup{(ii)}, for $z=(x,y)\in\mathbb T^2$, the two-step transition probability is the image of $\widetilde\chi_0\times\widetilde\chi_0$ under
\[
 \Phi_z(s_0,s_1)=B(B(z)+s_0 v_0)+s_1 v_0.
\]
Writing $x_1=h(x)-y+as_0 \mod 1$, we have
\[
 \det D\Phi_z(s_0,s_1)
 =\det\!\left(\begin{pmatrix}h'(x_1)&-1\\1&0\end{pmatrix}\begin{pmatrix}a&0\\b&0\end{pmatrix}+\begin{pmatrix}0&a\\0&b\end{pmatrix}\right)
 =ab\cdot h'(x_1)-a^2-b^2.
\]
Fix any $z=(x,y)\in\mathbb T^2$. If $ab=0$, then $\det D\Phi_z(s_0,s_1)=-a^2-b^2$ is a nonzero constant for all $(s_0,s_1)\in\mathbb R^2$ because $v_0=(a,b)\neq 0$. If $ab\neq 0$, then in particular $a\neq 0$, so the map $s_0\mapsto h(x)-y+as_0 \mod 1$ from $\mathbb R$ to $\mathbb T$ is a non-degenerate affine projection and therefore sends Lebesgue null sets back to Lebesgue null sets. By the level-set hypothesis~\eqref{eq:henon-level-set}, the set
\[
 N_z := \{s_0\in\mathbb R : ab\cdot h'(h(x)-y+as_0)=a^2+b^2\}
\]
satisfies $\operatorname{Leb}_{\mathbb R}(N_z)=0$. Hence $\det D\Phi_z(s_0,s_1)\neq 0$ for $\operatorname{Leb}_{\mathbb R^2}$-almost every $(s_0,s_1)\in\mathbb R^2$ and therefore also $(\widetilde\chi_0\times\widetilde\chi_0)$-a.e.~since $\widetilde\chi_0\ll\operatorname{Leb}_{\mathbb R}$. As this holds for every $z\in\mathbb T^2$ and $\Phi_z$ is $C^1$, covering the open regular set $\{(s_0,s_1)\in\mathbb R^2 : \det D\Phi_z(s_0,s_1)\neq 0\}$ by countably many inverse-function charts yields $(P^*)^2\delta_z\ll\mathrm{vol}_{\mathbb T^2}$ for every $z\in\mathbb T^2$.

In either case, $(P^*)^{n_0}\delta_z\ll\mathrm{vol}_{\mathbb T^2}$ for every $z\in\mathbb T^2$ with $n_0=1$ or $2$ and stationarity implies $\mu = (P^*)^{n_0}\mu = \int (P^*)^{n_0}\delta_z\,d\mu(z) \ll\mathrm{vol}_{\mathbb T^2}$ for every $\mu\in\I(\rho_0)$. Write $d\mu = r\,d\mathrm{vol}_{\mathbb T^2}$. Since each $f^B_{V_0,t}$ preserves $\mathrm{vol}_{\mathbb T^2}$, stationarity gives $r = \int r \circ g^{-1}\,d\rho_0(g)$ $\mathrm{vol}_{\mathbb T^2}$-a.e. By Jensen's inequality and the $\mathrm{vol}_{\mathbb T^2}$-invariance of $\rho_0$-a.e.\ $g$, we have
\[
 \sqrt{r}\ge\int\sqrt{r\circ g^{-1}}\,d\rho_0(g),
 \qquad
 \int\sqrt{r}\,d\mathrm{vol}_{\mathbb T^2}
 =\int\sqrt{r\circ g^{-1}}\,d\rho_0(g)\,d\mathrm{vol}_{\mathbb T^2}.
\]
Since $\sqrt{r} \in L^1(\mathrm{vol}_{\mathbb T^2})$, equality holds $\mathrm{vol}_{\mathbb T^2}$-a.e.; hence, by the strict concavity of $s \mapsto \sqrt{s}$ and Fubini's theorem, $r\circ g = r$ $\mathrm{vol}_{\mathbb T^2}$-a.e.\ for $\rho_0$-a.e.\ $g$.

Apply Lemma~\ref{lem:translation-invariance} to $u=w=r$ (using Remark~\ref{rem:hyp-i-ii} in case~\textup{(i)}).
In case~\textup{(i)} and in the irrational case of~\textup{(ii)}, $r$ is constant $\mathrm{vol}_{\mathbb T^2}$-a.e., hence $r=1$ $\mathrm{vol}_{\mathbb T^2}$-a.e. In the rational case, rescale $v_0$ to a primitive vector $(a,b)\in\mathbb Z^2$. Lemma~\ref{lem:translation-invariance}\textup{(ii)} gives
\[
 r(x,y)=q(ay-bx),\qquad \int q(s)\,ds=1,
 \qquad r\circ B=r \quad \mathrm{vol}_{\mathbb T^2}\text{-a.e.}
\]
Therefore
\begin{equation}\label{eq:companion-density}
 q(ay-bx)=q\bigl((a-b\ell)x-bV_0(x)+by\bigr)
 \quad\text{for }\mathrm{vol}_{\mathbb T^2}\text{-a.e.~}(x,y).
\end{equation}
If $ab=0$, then $(a,b)=(0,\pm 1)$ or $(\pm 1,0)$; for $\mathrm{vol}_{\mathbb T}$-a.e.~$x$, one side of~\eqref{eq:companion-density} is independent of $y$ while the other preserves $\mathrm{vol}_{\mathbb T}$ as a function of $y$, so integrating in $y\in\mathbb T$ gives $q=1$ $\mathrm{vol}_{\mathbb T}$-a.e.
If $ab\ne0$, use periodic representatives and set $s=ay-bx$. Hence
\[
 q(s)=q\bigl((b/a)s+H(x)\bigr) \quad \text{for $\operatorname{Leb}_{\mathbb R^2}$-a.e.~$(x,s)$},
 \qquad
 H(x)=\left(a-b\ell+\frac{b^2}{a}\right)x-bV_0(x).
\]
For $\operatorname{Leb}_{\mathbb R^2}$-a.e.\ pair $(x,x')$, comparison at $x$ and $x'$ gives $q((b/a)s+H(x))=q((b/a)s+H(x'))$ for $\operatorname{Leb}_{\mathbb R}$-a.e.~$s$. Changing variables by $u=(b/a)s+H(x')$ gives $q(u+H(x)-H(x'))=q(u)$ for $\operatorname{Leb}_{\mathbb R}$-a.e.~$u$, and hence
\[
 \bigl\|q(\,\cdot+H(x)-H(x'))-q\bigr\|_{L^1(\mathrm{vol}_{\mathbb T})}=0.
\]
Continuity of $H$ and of translations in $L^1(\mathrm{vol}_{\mathbb T})$ extends this identity to every $x,x'$. Since $b\ne0$ and $V_0$ is periodic and nonconstant, $H$ is nonconstant (otherwise $bV_0(x)$ would be affine and periodic, hence constant). By the intermediate value theorem, $H(\mathbb R)$ contains a nondegenerate interval, so $\{H(x)-H(x') : x,x'\in\mathbb R\}$ contains $(-\delta,\delta)$ for some $\delta>0$. For any $s\in\mathbb R$, choose $\kappa\in\mathbb N$ such that $\tau:=s/\kappa\in(-\delta,\delta)$. By translation invariance of the $L^1$ norm,
\[
 \|q(\,\cdot+s)-q\|_1
 \le \sum_{j=0}^{\kappa-1}
 \|q(\,\cdot+(j+1)\tau)-q(\,\cdot+j\tau)\|_1
 =\kappa\,\|q(\,\cdot+\tau)-q\|_1=0.
\]
Averaging in $s$ gives $q=\int q\,d\mathrm{vol}_{\mathbb T}=1$
almost everywhere. Thus $r=1$ almost everywhere and
$\I(\rho_0)=\{\mathrm{vol}_{\mathbb T^2}\}$.

\medskip
\emph{2) Absence of invariant projective families.}
Suppose that a measurable family $z\mapsto\eta_z\in\mathrm{Prob}(\mathrm P(\mathbb R^2))$ satisfies~\eqref{eq:model-invariant-family} for the derivative law of $\rho_0$. Since the derivative is independent of the translation parameter, this reads
\begin{equation}\label{eq:sample-invariant-family}
 DB(z)_*\eta_z=\eta_{B(z)+t}
 \quad\text{for }(\chi_0\times\mathrm{vol}_{\mathbb T^2})\text{-a.e. }(t,z).
\end{equation}
Lemma~\ref{lem:translation-invariance} applies with
\[
 u(z)=\eta_z,\qquad w(z)=DB(z)_*\eta_z,
 \qquad Y=\mathrm{Prob}(\mathrm P(\mathbb R^2)),
\]
where $Y$ carries the weak$^*$ topology. In case~\textup{(i)} (using Remark~\ref{rem:hyp-i-ii}) and in the irrational case of~\textup{(ii)}, the family is constant, say $\eta_z=\bar\nu$ $\mathrm{vol}_{\mathbb T^2}$-a.e.; substituting into~\eqref{eq:sample-invariant-family} (and using that $z\mapsto B(z)+t$ preserves $\mathrm{vol}_{\mathbb T^2}$) gives $(M_{h'(x)})_*\bar\nu=\bar\nu$ for $\mathrm{vol}_{\mathbb T}$-a.e.~$x$.
In the rational case of~\textup{(ii)}, Lemma~\ref{lem:translation-invariance}\textup{(ii)} gives $\eta_{B(z)}=DB(z)_*\eta_z$ $\mathrm{vol}_{\mathbb T^2}$-a.e.~and $\eta_{(x,y)}=\nu_{ay-bx}$ $\mathrm{vol}_{\mathbb T^2}$-a.e.\ (for primitive $(a,b)\in\mathbb Z^2$). The preceding identity becomes
\[
 (M_{h'(x)})_*\nu_{ay-bx}
 =\nu_{(a-b\ell)x-bV_0(x)+by}
 \quad\text{for }\mathrm{vol}_{\mathbb T^2}\text{-a.e. }(x,y).
\]
Set $\bar\nu := \int\nu_s\,ds$. If $ab\ne 0$, then for $\mathrm{vol}_{\mathbb T}$-a.e.~$x$ both $y\mapsto ay-bx$ and $y\mapsto (a-b\ell)x-bV_0(x)+by$ preserve $\mathrm{vol}_{\mathbb T}$. Since $M_{h'(x)}$ does not depend on $y$, for every $\varphi\in C(\mathrm P(\mathbb R^2))$,
\begin{align*}
 \int \varphi\, d(M_{h'(x)})_*\bar\nu
 &= \int \varphi\circ\widehat{M_{h'(x)}}\, d\nu_s\,ds
 = \int \varphi\circ\widehat{M_{h'(x)}}\, d\nu_{ay-bx}\,dy \\
 &= \int \varphi\, d(M_{h'(x)})_*\nu_{ay-bx}\,dy
 = \int \varphi\, d\nu_{(a-b\ell)x-bV_0(x)+by}\,dy \\
 &= \int \varphi\, d\nu_s\,ds
 = \int \varphi\, d\bar\nu,
\end{align*}
so $(M_{h'(x)})_*\bar\nu=\bar\nu$ for $\mathrm{vol}_{\mathbb T}$-a.e.\ $x$. If $ab=0$, then $(a,b)=(0,\pm 1)$ or $(\pm 1,0)$ and thus one side is independent of $y$ while the argument on the other side runs through $\mathbb T$. Invertibility of $M_{h'(x)}$ forces $\nu_s$ to be constant a.e., giving the same conclusion $(M_{h'(x)})_*\bar\nu=\bar\nu$ for $\mathrm{vol}_{\mathbb T}$-a.e.~$x$. Since $V_0\in C^{1+\alpha}(\mathbb T,\mathbb R)$, the map $h'=\ell+V_0'$ is continuous, so $(M_{h'(x)})_*\bar\nu=\bar\nu$ holds for every $x\in\mathbb T$. Because $V_0$ is periodic and nonconstant, $h'$ is nonconstant and thus we can choose distinct $c,d\in h'(\mathbb T)$. The following claim excludes~\eqref{eq:sample-invariant-family}.

\begin{claim}\label{cl:companion-shears}
Let $c,d\in\mathbb R$ with $c\ne d$. There is no probability on $\mathrm P(\mathbb R^2)$ invariant under both $M_c$ and $M_d$.
\end{claim}
\begin{proof}
Set $S:=M_d^{-1}M_c$. Direct computation gives
\[
 S = \begin{pmatrix}1&0\\d-c&1\end{pmatrix}, \qquad M_c e_2 = -e_1.
\]
If there exists $\bar\nu$ on $\mathrm{P}(\mathbb R^2)$ with $(M_c)_*\bar\nu=(M_d)_*\bar\nu=\bar\nu$, then $S_*\bar\nu=\bar\nu$. Since $d-c\not=0$, $S^n[e_2]=[e_2]$ for all $n$, and for $v_1\ne 0$,
\[
 S^n\left[\begin{pmatrix} v_1 \\ v_2 \end{pmatrix}\right]
 = \left[ \begin{pmatrix} v_1 \\ n(d-c)v_1 + v_2 \end{pmatrix} \right]
 = \left[\begin{pmatrix} \frac{1}{n(d-c)} \\ 1+\frac{v_2}{n(d-c)v_1} \end{pmatrix}\right]
 \longrightarrow [e_2] \quad \text{as $n\to \infty$}.
\]
By invariance and dominated convergence,
\[
 \int \varphi\,d\bar\nu = \lim_{n\to\infty}\int (\varphi\circ S^n)\,d\bar\nu = \varphi([e_2]) \quad \text{for every $\varphi\in C(\mathrm P(\mathbb R^2))$,}
\]
forcing $\bar\nu=\delta_{[e_2]}$. However, $(M_c)_*\delta_{[e_2]}=\delta_{[e_1]}\ne\delta_{[e_2]}$, contradicting $(M_c)_*\bar\nu=\bar\nu$.
\end{proof}

\medskip
\emph{3) Quasi-irreducibility, simplicity, moment and parameter estimates.}
Since translations are isometries with identity differential,
\[
 \scrS(Df^B_{V_0,t})=\scrS(DB_{V_0}),\qquad
 \int\scrS(Df)^\beta\,d\rho_0(f)=\scrS(DB_{V_0})^\beta.
\]
Thus $\rho_0\in\mathcal D^\alpha_{\beta,L}$ for each $\beta,L$
in the second assertion. Proposition~\ref{prop:rank-two-criterion} applied to the derivative law therefore gives quasi-irreducibility and simplicity. Area preservation gives opposite signs, and~\cite[Cor.~IV(iii)]{BNM} gives expansion and coexpansion on average.

Corollary~\ref{cor:diff} now gives~\eqref{eq:bxy-moment-holder} for both exponents. The formulas
\[
 DB_V=\begin{pmatrix}\ell+V'&-1\\1&0\end{pmatrix},
 \qquad
 (DB_V)^{-1}=\begin{pmatrix}0&1\\-1&\ell+V'\end{pmatrix}
\]
give, uniformly in $t$ for $\|V\|_{C^{1+\alpha}},\|W\|_{C^{1+\alpha}}\le R$,
\[
 \scrS(Df^{B}_{V,t})\le C_\ell(1+R),\qquad
 d_{C^1}(f^{B}_{V,t},f^{B}_{W,t'})
 \le C_\ell\bigl(\|V-W\|_{C^1}+d_{\mathbb T^2}(t,t')\bigr).
\]
Pushing forward any coupling of $\chi,\chi'$ by
$(t,t')\mapsto(f^B_{V,t},f^B_{W,t'})$ and taking the infimum gives
\[
 W_{d_{C^1}}(\rho^B_{V,\chi},\rho^B_{W,\chi'})
 \le C_\ell D\bigl((V,\chi),(W,\chi')\bigr).
\]
Taking $(W,\chi')=(V_0,\chi_0)$ also bounds the distance to $\rho_0$.
Hence~\eqref{eq:bxy-holder} follows from~\eqref{eq:bxy-moment-holder}
with $\beta=1$, $L=C_\ell(1+R)$ and $\mu=\mu'=\mathrm{vol}_{\mathbb T^2}$.
\end{proof}

\subsection{The Chirikov standard map}
\label{sec:standard}

Fix $\alpha\in(0,1]$. For
$V\in C^{1+\alpha}(\mathbb T,\mathbb R)$, put
\[
 S_V(x,y)=(x+y+V(x),y+V(x)),\qquad
 DS_V(x,y)=R_{V'(x)},\qquad
 R_c=\begin{pmatrix}1+c&1\\c&1\end{pmatrix}.
\]
The Chirikov standard map is obtained by taking
$V=V_k=\frac{k}{2\pi}\sin(2\pi x)$. For $\chi\in\mathrm{Prob}(\mathbb T^2)$
denote the random map, the law and their exponents over the
common invariant volume by
\[
 f_{V,t}(z)=S_V(z)+t,\qquad
 \rho_{V,\chi}=(t\mapsto f_{V,t})_*\chi,\qquad
 \lambda_i(V,\chi)=\lambda_i(\mathrm{vol}_{\mathbb T^2},\rho_{V,\chi}).
\]

\begin{theorem}\label{thm:standard-moment}
Fix a nonconstant $V_0\in C^{1+\alpha}(\mathbb T,\mathbb R)$.
Assume that either
\begin{enumerate}[label=\textup{(\roman*)}]
\item $\chi_0\ll\mathrm{vol}_{\mathbb T^2}$, or
\item $\chi_0=(s\mapsto sv_0\bmod\mathbb Z^2)_*\widetilde\chi_0$,
where $\widetilde\chi_0\ll\operatorname{Leb}_{\mathbb R}$ and
$v_0=(a,b)\in\mathbb R^2\setminus\{0\}$ satisfies
\[
 \mathrm{vol}_{\mathbb T}\left(\Big\{x\in\mathbb T: V_0'(x)=\frac{b^2}{a(a-b)} \Big\}\right)=0 \quad \text{whenever $a(a-b)\ne0$}.
\]
\end{enumerate}
Then $\rho_0:=\rho_{V_0,\chi_0}$ has $\mathrm{vol}_{\mathbb T^2}$
as its unique stationary probability, is quasi-irreducible,
expanding and coexpanding on average, and satisfies
$\lambda_1(\mathrm{vol}_{\mathbb T^2},\rho_0)>0>\lambda_2(\mathrm{vol}_{\mathbb T^2},\rho_0)$. 

For each $R\ge\|V_0\|_{C^{1+\alpha}}$, there are $\varepsilon,C>0$,
$\gamma\in(0,1)$ such that if
$\|V\|_{C^{1+\alpha}},\|W\|_{C^{1+\alpha}}\le R$ and both pairs
$(V,\chi),(W,\chi')$ are within $(\|\cdot\|_{C^1}+W_{d_{\mathbb T^2}})$-distance $\varepsilon$ of $(V_0,\chi_0)$, then
\[
 |\lambda_i(V,\chi)-\lambda_i(W,\chi')|
 \le C\bigl(\|V-W\|_{C^1}+W_{d_{\mathbb T^2}}(\chi,\chi')\bigr)^\gamma,
 \qquad i=1,2.
\]
More generally, for every $\beta\in (0,1]$ and $L\ge\mathcal S_\alpha(DS_{V_0})^\beta$,
\begin{equation}\label{eq:standard-moment-holder}
 |\lambda_i(\mu,\rho)-\lambda_i(\mu',\rho')|
 \le C\bigl(W_{d_{\mathbb T^2}}(\mu,\mu')
             +W_{d_{C^1},\beta}(\rho,\rho')\bigr)^\gamma,
 \qquad i=1,2,
\end{equation}
for all $\rho,\rho'\in\mathcal D^\alpha_{\beta,L}(\rho_0,\varepsilon)$
and $\mu\in\I(\rho)$, $\mu'\in\I(\rho')$. 
\end{theorem}

Within the moment
class, the neighborhood $\mathcal D^\alpha_{\beta,L}(\rho_0,\varepsilon)$ and the estimate use $W_{d_{C^1},\beta}$, which
controls no H\"older seminorm of the difference. No moment of the
real translation parameter is needed: for fixed $V_0$, all sample
maps belong to the compact family of output translations of $S_{V_0}$.
By Theorem~\ref{thm:abundance-C1-Cr}(iii), quasi-irreducibility,
simplicity, extremal hyperbolicity, expansion and coexpansion persist
in a $W_{d_{C^1},\beta}$-neighborhood among laws of $C^1$ diffeomorphisms  with finite
$\beta$-moment. Uniqueness of the stationary probability is asserted
only at $\rho_0$. Nevertheless, as $\rho\to\rho_0$, every weak limit
of stationary probabilities is $\rho_0$-stationary, since the Markov
operators converge uniformly on each continuous test function, cf.~\cite[Thm.~4.5.1]{BM}.
Compactness, uniqueness at $\rho_0$ and the joint continuity in
Theorem~\ref{thm:abundance-C1-Cr}(iii)(a) therefore give
\[
 \sup_{\mu\in\I(\rho)}
 |\lambda_i(\mu,\rho)-\lambda_i(\mathrm{vol}_{\mathbb T^2},\rho_0)|
 \longrightarrow 0\quad\text{as }W_{d_{C^1},\beta}(\rho,\rho_0)\to0,
 \qquad i=1,2.
\]
\begin{remark} \label{rem:standard-analytic}
The level-set condition for $v_0=(a,b)$ when $a(a-b)\not=0$ holds whenever $V_0$ is real analytic,
since the derivative of a nonconstant periodic analytic function is nonconstant.
\end{remark}

\begin{proof}[Proof of Theorem~\ref{thm:standard-moment}]
The linear torus automorphism $C(x,y)=(x,x-y)$ satisfies
\[
 C^{-1}=C=\begin{pmatrix}1&0\\1&-1\end{pmatrix},\qquad
 C\circ S_V\circ C^{-1}=B_V,\qquad
 C\circ T_t\circ C^{-1}=T_{Ct}
\]
where $T_t(z)=z+t$ and $B_V$ is the discrete Euler-Lagrange torus map for $\ell=2$.
Conjugation therefore sends $\rho_{V,\chi}$ to $\rho^B_{V,C_*\chi}$.
In case \textup{(i)}, $C_*\chi_0$ is absolutely continuous. In case
\textup{(ii)}, the new direction is $Cv_0=(a,a-b)$. When
$a(a-b)\ne0$, the exceptional level equation in
\eqref{eq:henon-level-set} becomes
\[
 a(a-b)(2+V_0'(x))=a^2+(a-b)^2
 \quad\Longleftrightarrow\quad
 V_0'(x)=\frac{b^2}{a(a-b)}.
\]
Theorem~\ref{thm:bxy} therefore gives unique stationarity,
quasi-irreducibility and simplicity for the conjugated law.
The map $C$ preserves normalized volume and induces a bounded
linear bundle conjugacy, so these properties hold for $\rho_0$.
Area preservation gives opposite signs, and
\cite[Cor.~IV(iii)]{BNM} gives expansion and coexpansion.

The same conjugacy gives
\[
 \lambda_i(V,\chi)=\lambda_i(\mathrm{vol}_{\mathbb T^2},\rho^B_{V,C_*\chi}),\qquad
 W_{d_{\mathbb T^2}}(C_*\chi,C_*\chi')
 \le\|C\|\,W_{d_{\mathbb T^2}}(\chi,\chi').
\]
The inequality follows by pushing forward couplings under
$C\times C$. It also holds with $\chi'=\chi_0$,
so~\eqref{eq:bxy-holder} gives the parameter estimate
after reducing the radius if necessary.

For general perturbations we apply Corollary~\ref{cor:diff}
directly to $\rho_0$. Since $Df_{V_0,t}=DS_{V_0}$ for every $t$, $\int\scrS(Dg)^\beta\,d\rho_0(g)
 =\scrS(DS_{V_0})^\beta\le L$.
This gives~\eqref{eq:standard-moment-holder} for both exponents
with the prescribed moment bound.
\end{proof}

\begin{proof}[Proof of Theorem~\ref{thm:standard-intro}]
Write $\bar\chi,\bar\chi'$ and $\bar\chi_0$ for the translation laws
induced by $(v,\chi),(v',\chi')$ and $(v_0,\chi_0)$, respectively.
Since $k_0\ne0$, the potential $V_{k_0}$ is nonconstant and real
analytic. By Remark~\ref{rem:standard-analytic},
$(V_{k_0},\bar\chi_0)$ satisfies condition \textup{(ii)} of
Theorem~\ref{thm:standard-moment}.
This proves uniqueness and the signs of the exponents.

For $k$ near $k_0$ the potentials $V_k$ are uniformly bounded in
$C^{1+\alpha}$. Since $V_k'(x)=k\cos(2\pi x)$, we have
$\|V_k-V_{k'}\|_{C^1}\le(1+(2\pi)^{-1})|k-k'|$.
Together with Remark~\ref{rem:directional}, this gives locally
\[
 \|V_k-V_{k'}\|_{C^1}+W_{d_{\mathbb T^2}}(\bar\chi,\bar\chi')
 \le C_0\bigl(|k-k'|+\|v-v'\|+W_{|\cdot|}(\chi,\chi')\bigr).
\]
Taking the second triple equal to $(k_0,v_0,\chi_0)$, we can
choose $\mathcal V$ so that the first estimate of
Theorem~\ref{thm:standard-moment} applies throughout $\mathcal V$.
Since $\lambda_i(k,v,\chi)=\lambda_i(V_k,\bar\chi)$, this gives
the desired parameter estimate.

Finally, take $\beta=1$ and $L>\scrS(DS_{V_{k_0}})$
in~\eqref{eq:standard-moment-holder}. By
Remark~\ref{rem:derivative-topologies}, the corresponding moment
class neighborhood contains a sufficiently small
$W_{d_{C^{1+\alpha}}}$-neighborhood of $\rho_0$.
Since $W_{d_{C^1}}\le W_{d_{C^{1+\alpha}}}$, this gives the general
perturbation estimate in Theorem~\ref{thm:standard-intro}.
Since the base is compact and both neighborhoods may be taken
bounded, the smaller H\"older exponent works in both estimates
after increasing $C$ if necessary.
\end{proof}

\begin{remark}\label{rem:inside-noise}
Write $T_\xi(z)=z+\xi$. For any deterministic diffeomorphism $g$,
the two random families $T_\xi\circ g$ and $g\circ T_\xi$ are
conjugate by the same deterministic map:
\[
 g\circ(T_\xi\circ g)\circ g^{-1}=g\circ T_\xi.
\]
Their products are conjugate by $g$, so their Lyapunov exponents
over corresponding stationary probabilities agree; the derivative
factors $Dg$ and $Dg^{-1}$ at the endpoints
have bounded logarithms on the compact torus. For Chirikov this
identifies output translation with the input shifts
$S_k(x+at,y+bt)$, for any $v=(a,b)$, and similarly for full perturbation.
The convention $S_k(z-tv)$ is obtained by replacing $v$ by $-v$,
or by reflecting the law of $t$.
Moreover the diagonal output perturbation has the direct identity
\[
 T_{t(1,1)}\circ S_k=S_k\circ T_{t(0,1)}.
\]
Hence it can be written simply as a shift of $y$ inside $S_k$.
This also identifies it, by conjugacy, with vertical output perturbation.
The general conjugacy depends on $k$, but the equality of exponents
holds at each parameter, so the same parameter and law estimates
apply to the input-perturbation convention.
\end{remark}

For vertical and two-dimensional translations, qualitative positivity is proved in
\cite[Thm.~1.4]{DMLDG}; diagonal perturbation follows by the above conjugacy.
The calculation here also treats arbitrary nonzero directions and
verifies the hypotheses for the perturbation estimates.
The large-parameter results of~\cite{BXY17,BXY,Carrasco20} provide
quantitative expansion and, in~\cite{BXY}, correlation estimates;
our continuity statements do not replace those conclusions.

\subsection{Random shears: the Pierrehumbert model}
\label{sec:random-shears}

On $\mathbb T_{2\pi}^2=(\mathbb R/2\pi\mathbb Z)^2$, alternate
the horizontal and vertical shears
\[
 H_{\tau,a}(x,y)=(x+\tau\sin(y-a),y),\quad
 V_{\tau,b}(x,y)=(x,y+\tau\sin(x-b)),\quad
 f_{\tau,a,b}=V_{\tau,b}\circ H_{\tau,a}.
\]
This is the model studied in~\cite{BCZG}. At each step draw a
fresh phase pair $(a,b)$ with law $\chi$ on the phase torus
$\mathbb T_{2\pi}^2$. Let $d_{\mathbb T_{2\pi}^2}$ be its flat metric
and write $\mathrm{vol}_{\mathbb T_{2\pi}^2}$ for normalized volume on either torus. Put
\[
 \rho_{\tau,\chi}:=((a,b)\mapsto f_{\tau,a,b})_*\chi,
 \qquad
 \lambda_i(\tau,\chi):=\lambda_i(\mathrm{vol}_{\mathbb T_{2\pi}^2},\rho_{\tau,\chi}),
 \qquad i=1,2.
\]
Every sample map preserves $\mathrm{vol}_{\mathbb T_{2\pi}^2}$.

\begin{theorem}\label{thm:pierrehumbert}
Fix $\tau_0>0$ and let $\chi_0=\mathrm{vol}_{\mathbb T_{2\pi}^2}$.
Thus $a$ and $b$ are independent and uniformly distributed on
$\mathbb R/2\pi\mathbb Z$. Then $\rho_{\tau_0,\chi_0}$ has
$\mathrm{vol}_{\mathbb T_{2\pi}^2}$ as its unique stationary probability,
is quasi-irreducible, expanding and coexpanding on average, and satisfies
$\lambda_1(\tau_0,\chi_0)>0>\lambda_2(\tau_0,\chi_0)$.

Moreover, there exist $\varepsilon,C>0$ and $\gamma\in(0,1)$ such that
\begin{equation}\label{eq:pierrehumbert-holder}
 |\lambda_i(\tau,\chi)-\lambda_i(\tau',\chi')|
 \le C\bigl(|\tau-\tau'|+
                W_{d_{\mathbb T_{2\pi}^2}}(\chi,\chi')\bigr)^\gamma,
 \qquad i=1,2,
\end{equation}
whenever $|\tau-\tau_0|+W_{d_{\mathbb T_{2\pi}^2}}(\chi,\chi_0)<\varepsilon$ and $|\tau'-\tau_0|+W_{d_{\mathbb T_{2\pi}^2}}(\chi',\chi_0)<\varepsilon$.
\end{theorem}

\begin{proof}
For $\chi_0$, the unit tangent bundle has a unique stationary
probability and the top exponent is positive~\cite[Sect.~5.4, Prop.~5.8]{BCZG}.
Uniqueness passes to the projective bundle, since every stationary
projective probability lifts to a stationary probability by assigning
equal weights to the two unit representatives of each line.
Every stationary base probability has a stationary projective lift.
Uniqueness on the projective bundle therefore gives uniqueness on
the base, whose stationary probability is $\mathrm{vol}_{\mathbb T_{2\pi}^2}$.  The unique projective stationary
probability necessarily realizes the top exponent by the
Furstenberg-Kifer variational formula. Thus the reference law is
quasi-irreducible and, by area preservation, has simple spectrum
with opposite signs. The other qualitative conclusions follow from
\cite[Cor.~IV(iii)]{BNM} and Theorem~\ref{thm:abundance-C1-Cr}.

For the perturbation estimate, differentiation gives
\[
 Df_{\tau,a,b}(x,y)
 =\begin{pmatrix}1&0\\s&1\end{pmatrix}
  \begin{pmatrix}1&r\\0&1\end{pmatrix},
 \quad
 \begin{cases}
 r=\tau\cos(y-a),\\
 s=\tau\cos(x+\tau\sin(y-a)-b).
 \end{cases}
\]
For $\tau$ in a compact interval about $\tau_0$, these formulas and
their inverses give uniform $C^2$ and inverse-derivative bounds,
hence a common $\scrS$ bound. Smooth dependence on the parameters gives
\[
 d_{C^1}(f_{\tau,a,b},f_{\tau',a',b'})
 \le C_0\bigl(|\tau-\tau'|+
               d_{\mathbb T_{2\pi}^2}((a,b),(a',b'))\bigr).
\]
Pushing forward couplings of $\chi,\chi'$ bounds the map-law
Wasserstein distance by a constant times the displayed parameter distance.
Corollary~\ref{cor:diff}, with $\beta=1$, $i=1,2$, and the common stationary
probability $\mathrm{vol}_{\mathbb T_{2\pi}^2}$, gives~\eqref{eq:pierrehumbert-holder}.
\end{proof}

\subsection{Schr\"odinger operators with noise in the base}
\label{sec:schrodinger}

Fix $q\ge1$. Let $V\in C^\alpha(\mathbb T^q,\mathbb R)$, $a\in\mathbb T^q$,
and let $t_n$ be independent with common law $\chi$ on
$\mathbb T^q$. Starting from a phase $x_0$, set
$x_{n+1}=x_n+a+t_n$. The Schr\"odinger equation
\[
 u_{n+1}+u_{n-1}+V(x_n)u_n=Eu_n
\]
has transfer bundle maps on
$\pi:\mathbb T^q\times\mathbb R^2\to\mathbb T^q$ given by
\begin{equation*}
 F_{E,V,a,t}(x,w)
 :=\bigl(x+a+t,F_{E,V}(x)w\bigr),
 \qquad
 F_{E,V}(x)=\begin{pmatrix}E-V(x)&-1\\1&0\end{pmatrix}.
\end{equation*}
Thus only the base map is randomly perturbed; the fiber matrix
depends on the phase through the fixed potential $V$.
Put
\[
 \rho_{E,V,a,\chi}:=(t\mapsto F_{E,V,a,t})_*\chi,
 \qquad
 \lambda_i(E,V,a,\chi):=\lambda_i(\mathrm{vol}_{\mathbb T^q},\rho_{E,V,a,\chi}),
 \quad i=1,2.
\]
Every base map is a translation, so $\mathrm{vol}_{\mathbb T^q}$ is stationary for
every choice of the data. Since the matrices have determinant one,
$\lambda_2(E,V,a,\chi)=-\lambda_1(E,V,a,\chi)$, including when
the base is not ergodic. We impose~\eqref{eq:translation-fourier} with $n=q$ on the reference noise law, namely
\begin{equation}\label{eq:schrodinger-noise-condition}
 |\widehat\chi(j)|<1
 \quad\text{for every }j\in\mathbb Z^q\setminus\{0\},
 \qquad
 \widehat\chi(j):=\int e^{2\pi i\langle j,t\rangle}\,d\chi.
\end{equation}
By Remark~\ref{rem:hyp-i-ii}, it includes all absolutely
continuous laws and every two-point law whose support difference
is totally irrational. No uniform bound away from one is required.

For the flat distance $d_{\mathbb T^q}$, define
\begin{equation*}%
 D_{\rm Sch}\bigl((E,V,a,\chi),(E',V',a',\chi')\bigr)
 := |E-E'|+\|V-V'\|_\infty
 +d_{\mathbb T^q}(a,a')+W_{d_{\mathbb T^q}}(\chi,\chi').
\end{equation*}
Here $\|V\|_{C^\alpha}=\|V\|_\infty+[V]_\alpha$.

\begin{theorem}
\label{thm:schrodinger}
Fix $0<\alpha\le1$, a nonconstant
$V_0\in C^\alpha(\mathbb T^q,\mathbb R)$,
$E_0\in\mathbb R$, $a_0\in\mathbb T^q$, and a probability
$\chi_0$ satisfying~\eqref{eq:schrodinger-noise-condition}.
Then the reference law $\rho_{E_0,V_0,a_0,\chi_0}$ is
quasi-irreducible, its base has the unique stationary probability
$\mathrm{vol}_{\mathbb T^q}$, its projectivization has a unique stationary probability,
and $\lambda_1(E_0,V_0,a_0,\chi_0)>0>
 \lambda_2(E_0,V_0,a_0,\chi_0)$.

 Moreover,  for every $R>|E_0|+\|V_0\|_{C^\alpha}$ there exist
$\varepsilon,C>0$ and $\gamma\in(0,1)$ such that
\begin{equation}\label{eq:schrodinger-holder} |\lambda_i(E,V,a,\chi)-\lambda_i(E',V',a',\chi')| \leq C \cdot D_{\rm Sch}\bigl((E,V,a,\chi),(E',V',a',\chi')\bigr)^\gamma,
\end{equation}
for $i=1,2$ whenever both data are within $D_{\rm Sch}$-distance $\varepsilon$
of $(E_0,V_0,a_0,\chi_0)$ and satisfy
$|E|+\|V\|_{C^\alpha}\le R$ and
$|E'|+\|V'\|_{C^\alpha}\le R$.
\end{theorem}

\begin{proof}
Write $B_0(x):=x+a_0\mod{\mathbb Z^q}$, $\rho_0:=\rho_{E_0,V_0,a_0,\chi_0}$, and note that $F_{E_0,V_0}(x)=M_{E_0-V_0(x)}$. We verify the hypotheses of Proposition~\ref{prop:rank-two-criterion} and then derive~\eqref{eq:schrodinger-holder}.

\medskip
\emph{1) Unique ergodicity.}
Let $\mu\in\I(\rho_0^\pi)$ be a stationary base probability for $x\mapsto B_0(x)+t$, and write $\widehat\mu(j):=\int e^{2\pi i\langle j,x\rangle}\,d\mu(x)$ for $j\in\mathbb Z^q$. Stationarity gives
\[
 \widehat\mu(j)
 = \int e^{2\pi i\langle j,x+a_0+t\rangle}\,d\chi_0(t)\,d\mu(x)
 = e^{2\pi i\langle j,a_0\rangle}\widehat{\chi_0}(j)\widehat\mu(j)
 \qquad j\in\mathbb Z^q.
\]
For $j\ne 0$, condition~\eqref{eq:schrodinger-noise-condition} implies $|e^{2\pi i\langle j,a_0\rangle}\widehat{\chi_0}(j)|=|\widehat{\chi_0}(j)|<1$, so $e^{2\pi i\langle j,a_0\rangle}\widehat{\chi_0}(j)\ne 1$ and hence $\widehat\mu(j)=0$. Since $\widehat\mu(0)=1$, the measures $\mu$ and $\mathrm{vol}_{\mathbb T^q}$ have the same Fourier coefficients, whence $\mu=\mathrm{vol}_{\mathbb T^q}$. Thus $\I(\rho_0^\pi)=\{\mathrm{vol}_{\mathbb T^q}\}$.

\medskip
\emph{2) Absence of invariant projective families.}
Suppose that a measurable family $x\mapsto\eta_x\in\mathrm{Prob}(\mathrm P(\mathbb R^2))$ satisfies~\eqref{eq:model-invariant-family} for $\rho_0$, that is,
\begin{equation}\label{eq:schrodinger-invariant-family}
 \eta_{B_0(x)+t}=F_{E_0,V_0}(x)_*\eta_x
 \qquad\text{for }(\chi_0\times\mathrm{vol}_{\mathbb T^q})\text{-a.e.~}(t,x).
\end{equation}
Since $B_0$ preserves $\mathrm{vol}_{\mathbb T^q}$ and $\chi_0$ satisfies~\eqref{eq:schrodinger-noise-condition}, Lemma~\ref{lem:translation-invariance}\textup{(i)} applies with $u(x)=\eta_x$, $w(x)=F_{E_0,V_0}(x)_*\eta_x$, and $Y=\mathrm{Prob}(\mathrm P(\mathbb R^2))$ endowed with the weak$^*$ topology. It yields a single probability $\bar\nu\in\mathrm{Prob}(\mathrm P(\mathbb R^2))$ such that $\eta_x=\bar\nu$ for $\mathrm{vol}_{\mathbb T^q}$-a.e.~$x$. Choosing a parameter $t_0$ for which~\eqref{eq:schrodinger-invariant-family} holds for $\mathrm{vol}_{\mathbb T^q}$-a.e.~$x$ and using that $x\mapsto B_0(x)+t_0$ preserves $\mathrm{vol}_{\mathbb T^q}$ (so $\eta_{B_0(x)+t_0}=\bar\nu$ for $\mathrm{vol}_{\mathbb T^q}$-a.e.~$x$), we get
\[
 F_{E_0,V_0}(x)_*\bar\nu=\bar\nu
 \qquad\text{for }\mathrm{vol}_{\mathbb T^q}\text{-a.e.~}x\in\mathbb T^q.
\]
By continuity of $V_0$, this identity extends to every $x\in\mathbb T^q$. Since $V_0$ is nonconstant, we may pick $x,y\in\mathbb T^q$ with $c:=E_0-V_0(x)\ne E_0-V_0(y)=:d$. Then $\bar\nu$ is invariant under both $M_c=F_{E_0,V_0}(x)$ and $M_d=F_{E_0,V_0}(y)$, contradicting Claim~\ref{cl:companion-shears}. This excludes~\eqref{eq:schrodinger-invariant-family}.

\medskip
\emph{3) Moment, qualitative conclusions, and parameter estimates.}
For any $E\in\mathbb R$, $V\in C^\alpha(\mathbb T^q,\mathbb R)$, and $a,t\in\mathbb T^q$, the inverse matrix is
\[
 F_{E,V}(x)^{-1}=\begin{pmatrix}0&1\\-1&E-V(x)\end{pmatrix}.
\]
Both operator norms $\|F_{E,V}\|_\infty$ and $\|F_{E,V}^{-1}\|_\infty$ are bounded by $1+|E|+\|V\|_\infty$, the base translation $x\mapsto x+a+t$ has Lipschitz constant $1$, and $[F_{E,V,a,t}]_\alpha=[V]_\alpha$. Consequently,
\begin{equation}\label{eq:schrodinger-moment}
 \scrS(F_{E,V,a,t})
 \le 3+2|E|+2\|V\|_\infty+[V]_\alpha
 \le 3+2R
 \qquad\text{whenever }|E|+\|V\|_{C^\alpha}\le R.
\end{equation}
This bound is independent of $a,t$, and $\chi$. In particular, $\int\scrS\,d\rho_0<\infty$, so Proposition~\ref{prop:rank-two-criterion} (with $n=q$ and $\beta=1$) gives that $\rho_0$ is quasi-irreducible, $\hat\rho_0$ has a unique stationary probability, and $\lambda_1(\mathrm{vol}_{\mathbb T^q},\rho_0)>\lambda_2(\mathrm{vol}_{\mathbb T^q},\rho_0)$. Since $\det F_{E_0,V_0}\equiv 1$, we have $\lambda_2=-\lambda_1$, whence $\lambda_1(E_0,V_0,a_0,\chi_0)>0>\lambda_2(E_0,V_0,a_0,\chi_0)$.

Finally, for two sets of data $(E,V,a,\chi)$ and $(E',V',a',\chi')$ satisfying $|E|+\|V\|_{C^\alpha},|E'|+\|V'\|_{C^\alpha}\le R$, both induced laws lie in the common moment class $\int\scrS\,d\rho\le L:=3+2R$ by~\eqref{eq:schrodinger-moment}. In the flat trivialization,
\begin{align*}
 d_{C^0}(x\mapsto x+a+t,\, x\mapsto x+a'+t')
 &\le d_{\mathbb T^q}(a,a')+d_{\mathbb T^q}(t,t'),
 \\
 \|F_{E,V}-F_{E',V'}\|_\infty
 &\le |E-E'|+\|V-V'\|_\infty,
\end{align*}
and hence $\delta_+(F_{E,V,a,t},F_{E',V',a',t'})\le |E-E'|+\|V-V'\|_\infty+d_{\mathbb T^q}(a,a')+d_{\mathbb T^q}(t,t')$. Pushing forward any coupling of $\chi,\chi'$ under $(t,t')\mapsto(F_{E,V,a,t},F_{E',V',a',t'})$ and taking the infimum over couplings gives
\[
 W_{\delta_+}(\rho_{E,V,a,\chi},\rho_{E',V',a',\chi'})
 \le D_{\rm Sch}\bigl((E,V,a,\chi),(E',V',a',\chi')\bigr).
\]
Applying Theorem~\ref{thm:distribution} (at $\beta=1$ and $L=3+2R$) with the common stationary probability $\mathrm{vol}_{\mathbb T^q}$ yields~\eqref{eq:schrodinger-holder} for $i=1$, and the identity $\lambda_2=-\lambda_1$ yields it for $i=2$.
\end{proof}
\begin{remark} On $\mathbb T$ take $V_b(x)=2b\cos(2\pi x)$.
At every $b_0\ne0$, every energy and frequency, and every reference
noise satisfying~\eqref{eq:translation-fourier}, the theorem
gives joint local H\"older continuity in $(E,b,a,\chi)$ for the distance
\[
 |E-E'|+|b-b'|+d_{\mathbb T}(a,a')+W_{d_{\mathbb T}}(\chi,\chi').
\]
Uniform noise on any nondegenerate interval, Gaussian noise reduced
modulo one, and two-point noise with irrational difference are
examples. Nonanalytic potentials, including
$V(x)=d_{\mathbb T}(x,0)^\alpha$ and nonconstant smooth potentials
with flat intervals, are equally covered. For comparison, the random-frequency criterion in
\cite[Thm.~6.5]{CDK} assumes a nonconstant analytic potential
(or the transversality condition indicated there) and two frequencies
in the support with totally irrational difference. That support
condition implies~\eqref{eq:translation-fourier}.
The verification above therefore permits every nonconstant
$C^\alpha$ potential in that configuration, with no transversality
assumption. Positivity and H\"older continuity in their analytic
regime were already established there. The reference hypotheses
are proved here directly, and the estimate allows arbitrary nearby
noise laws and uniform-norm perturbations of the potential within
a bounded $C^\alpha$ class. The same reference also admits the general bundle-law
perturbations of Theorem~\ref{thm:distribution}, within a common
moment class and in the $W_{\delta_+,\beta}$ topology. For perturbations
whose base maps are not translations, the stationary-probability
term is retained. In the family above that term vanishes because
$\mathrm{vol}_{\mathbb T^q}$ is stationary for all parameter and noise choices.
\end{remark}

\appendix

\section{Bundle realization and measurability}
\label{app:realization}

\subsection{Comparison of fiber maps}
\label{sec:embedding}
A Lipschitz Euclidean vector bundle $\pi:\mathcal{E}\to X$ over a compact metric
space admits a family of linear isometric embeddings
$i_x:\mathcal E_x\hookrightarrow\mathbb R^D$, $x\in X$, that is
Lipschitz in local frames.
For completeness, choose a finite trivializing cover
$U_1,\ldots,U_r$ with Lipschitz orthonormal bundle charts
$(x,v)\in\pi^{-1}(U_j)\mapsto(x,\tau_{j,x}(v))\in U_j\times\mathbb R^m$, so each Lipschitz orthonormal coordinate map $\tau_{j,x}:\mathcal E_x\to\mathbb R^m$ is a linear isometry,
and nonnegative Lipschitz functions $\psi_j$ supported inside $U_j$ such
that $\sum_j\psi_j^2>0$ on $X$. Put
\[
 \chi_j=\frac{\psi_j}{(\sum_k\psi_k^2)^{1/2}},
 \qquad
 i_xv=
 \bigl(\chi_1(x)\tau_{1,x}(v),\ldots,
       \chi_r(x)\tau_{r,x}(v)\bigr),
\]
extending each component by zero outside its chart.
The denominator has a positive minimum, and
\[
 \|i_xv\|^2
   =\sum_j\chi_j(x)^2\|\tau_{j,x}(v)\|^2
   =\|v\|^2.
\]
This gives the required realization with $D=mr$.
It is therefore an auxiliary choice, not an additional
existence assumption on the Lipschitz Euclidean bundle.

Fix such a realization. Its adjoint satisfies
$i_x^*i_x=\mathrm{id}_{\mathcal E_x}$. For vectors
$v\in\mathcal E_x$, $w\in\mathcal E_y$ and linear maps
$A:\mathcal E_x\to\mathcal E_{x'}$, $B:\mathcal E_y\to\mathcal E_{y'}$,
we write
\[
 \|v-w\|:=\|i_xv-i_yw\|
 \qquad\text{and}\qquad
 \|A-B\|:=\|i_{x'}Ai_x^*-i_{y'}Bi_y^*\|,
\]
which agree with the intrinsic fiber norms when $x=y$ and $x'=y'$.
For $F,G$ covering $f,g$, respectively, define
\begin{align}
 \|F-G\|_\infty
 &=
 \sup_{x\in X}
 \bigl\|
 i_{f(x)}F(x)i_x^*
 -
 i_{g(x)}G(x)i_x^*
 \bigr\|,
 \label{eq:embednorm}\\
 \|F^{-1}-G^{-1}\|_\infty
 &=
 \sup_{x\in X}
 \bigl\|
 i_xF(x)^{-1}i_{f(x)}^*
 -
 i_xG(x)^{-1}i_{g(x)}^*
 \bigr\|.
 \notag
\end{align}
These are differences of operators on the common space
$\mathbb R^D$. Their order is dictated by the domains
and ranges of the fiber maps.
In particular,
\[
 \|i_{f(x)}F(x)i_x^*\|=\|F(x)\|,
 \qquad
 \|i_xF(x)^{-1}i_{f(x)}^*\|=\|F(x)^{-1}\|.
\]

The seminorm $[F]_\alpha$ is the usual
$\alpha$-H\"older seminorm of
$x\mapsto i_{f(x)}F(x)i_x^*$.
Likewise, $[F-G]_\alpha$ is the seminorm of the difference
of the two operator-valued functions in
\eqref{eq:embednorm}. These conventions specify all the
costs used in the paper.

\subsection{The measurable structure}
\label{app:borel}

The uniform Borel structure on $\mathrm L^\alpha(\pi)$
is induced by its representation as triples
\[
 \left(
 f,\;
 x\mapsto i_{f(x)}F(x)i_x^*,\;
 x\mapsto i_xF(x)^{-1}i_{f(x)}^*
 \right)
\]
in
\[
 C(X,X)\times
 C\bigl(X,\operatorname{End}(\mathbb R^D)\bigr)^2,
\]
where each factor carries its uniform topology.

The ambient space is Polish.
The bundle compatibility and fiberwise inverse
identities define closed conditions.
The requirements $\Lip(f)<\infty$ and
$[F]_\alpha<\infty$ are Borel conditions: each seminorm
is a supremum over distinct pairs in a fixed countable
dense subset of $X$, and finiteness is a countable union
of bounded-sublevel conditions.
Consequently, $\mathrm L^\alpha(\pi)$ with this uniform
Borel structure is standard Borel. The same countable-supremum description
shows that $\delta_+$, $\delta$, and $\delta_\alpha$
are measurable.

The topology of $\delta_\alpha$ can be nonseparable, and its
Borel structure need not be the uniform one. This causes no
ambiguity for the Radon laws used here. Each such law is
concentrated on a countable union $K$ of $\delta_\alpha$-compact
sets. On every one of these compact sets, the identity into the
uniform topology is a continuous injection into a Hausdorff
space, hence a homeomorphism onto its image. Consequently,
the two Borel structures agree on $K$, and $K$ is standard
Borel. For finitely or countably many laws we take the union
of these full-measure sets. All their couplings are concentrated
on the corresponding products, so disintegration, gluing, and
realization can be performed there. The same observation applies
to Radon laws of $C^r$ diffeomorphisms and their weaker $C^1$
Borel structure.

\section{Conservative perturbations with a simple spectrum: \texorpdfstring{\\}{ }Proof of Lemma~\ref{lem:jet-approximation}}
\label{app:abundance}

We prove Lemma~\ref{lem:jet-approximation} by composing a small
smooth conservative noise with a mixture of $\tau$ and
$\delta_{\mathrm{id}}$. The first four steps establish the
dynamical properties; the last step verifies convergence in
$C^r$, including noninteger $r$ and $r=1$.
The calculation separating adjacent exponents is a conditional
version of the projective entropy argument in~\cite[\S5]{Bax89}.

\subsection{Construction of the perturbation}
Choose finitely many volume-coordinate charts, with smaller
relatively compact domains covering $M$, and cutoffs $\theta$
equal to one on these smaller domains. For $i\ne j$, the fields
\[
 Z_H=(\partial_jH)\partial_i-(\partial_iH)\partial_j,
 \qquad
 H\in\left\{
 \theta u_i,\theta u_j,\tfrac12\theta u_i^2,
 \tfrac12\theta u_j^2,\theta u_i u_j
 \right\},
\]
are divergence-free and extend smoothly by zero. A straightforward computation shows that in volume coordinates the pairs  $(Z_H(x),DZ_H(x))$ span
$T_xM\oplus\mathfrak{sl}(T_xM)$ at every $x\in M$ where $\mathfrak{sl}(T_xM)$ is the space of trace-zero linear endomorphisms of $T_xM$. Enumerate these fields as $Z_1,\ldots,Z_N$. Since $\operatorname{div}Z_i=0$, the time-$s$ flow $\Phi_{Z_i}^s$ lies in $\mathrm{Diff}^\infty_{\mathrm{vol}}(M)$ for every $s\in\mathbb R$. Put
\[
\Psi(t):=\Phi_{Z_N}^{t_N}\circ\cdots\circ\Phi_{Z_1}^{t_1},
 \qquad t=(t_1,\dots,t_N)\in\mathbb R^N.
\]
For each $x\in M$, let $J^1_{\mathrm{vol}}(x)$ denote the manifold of volume-preserving $1$-jets at $x$, i.e., pairs $(y,B)$ where $y\in M$ and $B:T_xM\to T_yM$ is a volume-preserving linear isomorphism; its tangent space at $(x,\mathrm{id})$ is $T_xM\oplus\mathfrak{sl}(T_xM)$. Setting $t_j=0$ for $j\ne i$ gives $\Psi(0,\dots,t_i,\dots,0)=\Phi_{Z_i}^{t_i}$, whose derivative $\frac{d}{dt_i}\Phi_{Z_i}^{t_i}(x)|_{t_i=0} = Z_i(x)$ and $\frac{d}{dt_i}D\Phi_{Z_i}^{t_i}(x)|_{t_i=0}=DZ_i(x)$. Therefore, by the preceding spanning property, the evaluation map
\[
 F_x(t):=\bigl(\Psi(t)(x),D\Psi(t)(x)\bigr)\in J^1_{\mathrm{vol}}(x)
\]
is a submersion at $t=0$ for every $x\in M$. By compactness of $M$, there exists $\delta_0>0$ such that $F_x$ is a submersion on $(-\delta_0,\delta_0)^N$ for every $x\in M$.

For $0<\delta<\delta_0$, choose a smooth probability density
$\chi_\delta$, compactly supported in $(-\delta,\delta)^N$
and positive near zero, and set
\[
 \nu_\delta=\Psi_*(\chi_\delta(t)\,dt),\qquad
 \rho=\rho_{\epsilon,\delta}:=\nu_\delta*
       \bigl((1-\epsilon)\tau+\epsilon\delta_{\mathrm{id}}\bigr)=(1-\epsilon)(\nu_\delta*\tau)+\epsilon\nu_\delta,
 \quad 0<\epsilon<1.
\]
In particular, $\rho\ge\epsilon\nu_\delta$ and $\rho$ defines the law of
the composition $h=g\circ f$ where $g$ and $f$ are  chosen independently with distributions   $\nu_\delta$ and $(1-\epsilon)\tau+\epsilon\delta_{\mathrm{id}}$ respectively. Moreover, $\operatorname{supp}\nu_\delta=\Psi(\operatorname{supp}\chi_\delta)$ is compact in $C^\infty$ and shrinks to $\{\mathrm{id}\}$ as $\delta\downarrow 0$.

\begin{claim}\label{clm:local-jet-realization}
For each $x\in M$, the distribution of $(g(x),Dg(x))$ with $g\sim\nu_\delta$ has a smooth density on $J^1_{\mathrm{vol}}(x)$ that is strictly positive on an open neighborhood $\mathcal O_x$ of $(x,\mathrm{id})$. In particular, every pair $(y,B)\in\mathcal O_x$ is realized as $(g(x),Dg(x))$ by some $g\in\operatorname{supp}\nu_\delta$.
\end{claim}

\begin{proof}
 The smooth submersion $F_x$ maps the smooth compactly supported density $\chi_\delta(t)$ to a smooth density on $J^1_{\mathrm{vol}}(x)$. Since  $\chi_\delta(0)>0$, the law $(F_x)_*(\chi_\delta\,dt)$, i.e., the distribution of pairs $(g(x),Dg(x))$ with $g\sim\nu_\delta$, has the required properties on an open neighborhood $\mathcal O_x$  of $(x,\mathrm{id})$. In particular, every pair in $\mathcal O_x$ belongs to $F_x(\operatorname{supp}\chi_\delta)$, hence is realized by some $g\in\operatorname{supp}\nu_\delta$.
\end{proof}

\subsection{Uniqueness of stationary probabilities on the base and full flag bundle}
Let $\mathcal F(M)$ be the full unoriented flag bundle, a connected
compact manifold equipped with a smooth Riemannian volume
$\mathrm{vol}_{\mathcal F(M)}$.

\begin{claim}\label{clm:stationary-flag-density}
The law induced by $\rho$ on $\mathcal F(M)$ has a unique stationary
probability $\widetilde\mu$, whose density with respect to
$\mathrm{vol}_{\mathcal F(M)}$ is smooth and strictly positive. Moreover,
$\I(\rho)=\{\mathrm{vol}_M\}$ and
$(\pi_{\mathcal F})_*\widetilde\mu=\mathrm{vol}_M$, where
$\pi_{\mathcal F}:\mathcal F(M)\to M$ is the natural projection.
\end{claim}

\begin{proof}
For a diffeomorphism $h$, its induced action on $\mathcal F(M)$ is
\[
 \widetilde h(x,V_1,\ldots,V_{m-1})
 =
 \bigl(h(x),Dh(x)V_1,\ldots,Dh(x)V_{m-1}\bigr).
\]
First consider the transition probability induced by
$\nu_\delta$ on $\mathcal{F}(M)$. That is,
\[
 Q(z,A)
 :=
 \int  1_A\bigl(\widetilde{\Psi(t)}(z)\bigr)
                  \chi_\delta(t)\,dt,
 \qquad \text{for $z\in \mathcal F(M)$ and $A\subset \mathcal{F}(M)$ Borel}.
\]
For $z=(x,V_1,\ldots,V_{m-1})$, its evaluation map is
$
 \widetilde{\Psi}_z: t \in (-\delta_0,\delta_0)^N \mapsto
\widetilde{\Psi(t)}(z)
\in \mathcal{F}(M)$.
This is the composition of the first-jet evaluation
$F_x : (-\delta_0,\delta_0)^N\to J^1_{\rm vol}(x)$ with
\[
 (y,B) \in J^1_{\rm vol}(x) \longmapsto(y,BV_1,\ldots,BV_{m-1}).
\]
The latter map is a submersion: the base coordinate varies
freely, and the volume-preserving linear group acts
transitively on the flag fiber. Thus $\widetilde{\Psi}_z$
is a submersion for every $t\in\operatorname{supp}\chi_\delta \subset (-\delta_0,\delta_0)^N$ and $z\in \mathcal{F}(M)$. Consequently, \cite[Prop.~3.2]{BT} gives
\[
 Q(z,dz')=q(z,z')\,d\mathrm{vol}_{\mathcal F(M)}(z'),
 \qquad q\in C^\infty(\mathcal{F}(M)\times \mathcal{F}(M)).
\]
Moreover, since $\Psi(0)=\mathrm{id}$,  we have $\widetilde{\Psi}_z(0)=z$, so $0\in\widetilde{\Psi}_z^{-1}(z)$. As $\chi_\delta(0)>0$ and $Q(z,\cdot)=(\widetilde{\Psi}_z)_*(\chi_\delta \,dt)$, the local change of coordinates for a submersion gives $q(z,z)>0$: a neighborhood of $t=0$, on which the
noise density is positive, maps onto a neighborhood of $z$.
By continuity, $q$ is positive on a neighborhood of the
diagonal.

Write
\[
 \tau=\sum_{i=1}^{\ell}a_i\delta_{f_i},
 \qquad a_i>0,\qquad \sum_{i=1}^{\ell}a_i=1.
\]
Since $\rho$ is the law of $g\circ f$, with $g\sim\nu_\delta$
and $f\sim(1-\epsilon)\tau+\epsilon\delta_{\mathrm{id}}:=\eta_\epsilon$
independent, its transition probability induced on $\mathcal{F}(M)$ is
\begin{align*}
 P(z,A)
 &=\int 1_A\bigl(\widetilde g(\widetilde f(z))\bigr)
                 \,d\nu_\delta(g)\,d\eta_\epsilon(f)=\int Q(\widetilde f(z),A)\,d\eta_\epsilon(f)\\
 &=\int 1_A(z')q(\widetilde f(z),z')
                 \,d\mathrm{vol}_{\mathcal F(M)}(z')\,d\eta_\epsilon(f)\\
 &=\int_A\left((1-\epsilon)\sum_{i=1}^{\ell}
          a_iq(\widetilde f_i(z),z')+\epsilon q(z,z')\right)
                 \,d\mathrm{vol}_{\mathcal F(M)}(z').
\end{align*}
Thus,
\[
 P(z,dz')
=p(z,z')\,d\mathrm{vol}_{\mathcal F(M)}(z') \quad \text{where} \quad \ p(z,z')=(1-\epsilon)\sum_{j=1}^{\ell}
       a_jq(\widetilde f_j(z),z')
       +\epsilon q(z,z').
\]
In particular, $p$ is continuous in $(z,z')$, smooth in $z'$,
and positive near the diagonal. Every derivative in $z'$ is
continuous in $(z,z')$ and bounded, since $q$ is smooth on a
compact space. Thus $P$ is strong Feller, cf.~\cite[Prop.~2.2]{BNNT25}. By compactness of $\mathcal F(M)$ and the Feller property, $P$ admits a stationary probability $\widetilde\mu$ on $\mathcal F(M)$, cf.~\cite[Cor.~4.21]{BH}. For every Borel set $A\subset\mathcal F(M)$, stationarity and Fubini's theorem give
\[
 \widetilde\mu(A)
 =\int P(z,A)\,d\widetilde\mu(z)
 =\int_A r(z')\,d\mathrm{vol}_{\mathcal F(M)}(z')
\  \ \text{where} \ \
 r(z'):=\int p(z,z')\,d\widetilde\mu(z).
\]
Differentiating under the integral shows that $r$ is smooth.
If $z'\in\operatorname{supp}\widetilde\mu$, positivity of $p(z',z')$ and continuity of $p$ imply $r(z')>0$. Since $r$ is continuous, $\operatorname{supp}\widetilde\mu=\{r>0\}$ is both open and closed. Because $\mathcal F(M)$ is connected,  $\operatorname{supp}\widetilde\mu=\mathcal F(M)$.  Thus, since in addition $P$ is strong Feller,~\cite[Prop.~5.18(iii)]{BH} yields that $\widetilde\mu$ is the unique $P$-stationary probability on $\mathcal F(M)$.  Finally, any $\rho$-stationary probability $\mu$ on $M$ admits a $P$-stationary lift to $\mathcal F(M)$, obtained as a
weak$^*$ accumulation point of the Ces\`aro averages of any
probability lift. This stationary lift must equal $\widetilde\mu$. Thus $\mu=(\pi_{\mathcal F})_*\widetilde\mu$ and the $\rho$-stationary probability on $M$ is unique. Since every map in the support of $\rho$ preserves $\mathrm{vol}_M$, the measure $\mathrm{vol}_M$ is $\rho$-stationary, so we conclude that $\I(\rho)=\{\mathrm{vol}_M\}$ and $(\pi_{\mathcal F})_*\widetilde\mu=\mathrm{vol}_M$.
\end{proof}

\subsection{Simplicity of the spectrum}
Write $z=(x,V_1,\ldots,V_{m-1})\in\mathcal F(M)$,
with $V_0=\{0\}$ and $V_m=T_xM$, and put for $k\in \{1,\dots,m\}$ and $h \in \mathrm{Diff}^r_{\rm vol}(M)$
\[
 \mathrm{Jac}_k(h,z) %
 =\|\wedge^k(Dh(x)|_{V_k})\|
 \qquad \Sigma_k=\sum_{\ell=1}^k\lambda_\ell(\mathrm{vol}_M,\rho),
 \qquad \mathrm{Jac}_0=1,\quad \Sigma_0=0.
\]
Consider the bundle projection $\pi_{\rm G,k}:\mathcal F(M)\to\mathrm{Gr}_k(M)$ given by $\pi_{\rm G, k}(z)=(x,V_k)$.
Since every stationary measure induced by $\rho$ on $\mathrm{Gr}_k(M)$ lifts to a $P$-stationary measure on $\mathcal F(M)$, Claim~\ref{clm:stationary-flag-density} implies that $\mu_k:=(\pi_{\rm G, k})_*\widetilde\mu$ is the unique stationary measure on $\mathrm{Gr}_k(M)$ covering $\mathrm{vol}_M$. Hence, in the Bernoulli Markov formulation of~\cite[Prop.~V]{BN26}, the unique stationary lift of $\nu=\rho\times\mathrm{vol}_M$ to $\mathrm{Diff}_{\rm vol}^r(M)\times\mathrm{Gr}_k(M)$ is $\hat\nu=\rho\times\mu_k$.
Consequently, the supremum in the variational formula of \cite[Prop.~V]{BN26} is attained at this single measure, yielding
\begin{equation} \label{eq:sigmak}
 \Sigma_k
 = \int \log \|\wedge^k (Dh(x)|_W)\|\,d\hat\nu(h,(x,W))
 = \int\log\mathrm{Jac}_k(h,z)\,d\rho(h)\,d\widetilde\mu(z).
\end{equation}

Fix $1\le k<m$. Let $\mathcal F^{(k)}(M)$ be the partial
flag bundle obtained by omitting the $k$-dimensional space,
and let $\pi_k:\mathcal F(M)\to\mathcal F^{(k)}(M)$ be the corresponding projection. For $q=\pi_k(z)$,
define the two-dimensional quotient
$Q_q=V_{k+1}/V_{k-1}$, with its quotient Euclidean metric.
There is a canonical identification between the fiber $\pi_k^{-1}(q)$ and the projective space $\mathrm P(Q_q)$ given by
$(x,V_1,\ldots,V_{k-1},V,V_{k+1},\dots,V_{m-1}) \longleftrightarrow V/V_{k-1}$.
Indeed, a line $\ell\subset Q_q$ determines $V$ uniquely
as its inverse image under the quotient projection $V_{k+1}\to Q_q$.
Write $h_k$ for the action induced by $h$ on
$\mathcal F^{(k)}(M)$, i.e., $h_k(\pi_k(z))=\pi_k(\widetilde{h}(z))$. The derivative induces
\[
 B_h(q):Q_q\to Q_{h_k(q)},
 \qquad
 v+V_{k-1}\mapsto Dh(x)v+Dh(x)V_{k-1}.
\]
Under the preceding identification, the restriction of
$\widetilde h$ to $\pi_k^{-1}(q)$ is precisely the projective map %
induced by $B_h(q)$.
For a unit vector $u$ spanning $\ell=V_k/V_{k-1}\in\mathrm P(Q_q)$,
factorization of Euclidean volume along a subspace
and its orthogonal quotient gives
\[
 \|B_h(q)u\|=\frac{\mathrm{Jac}_{k}(h,z)}{\mathrm{Jac}_{k-1}(h,z)},
 \qquad
 \|\wedge^2 B_h(q)\|=\frac{\mathrm{Jac}_{k+1}(h,z)}{\mathrm{Jac}_{k-1}(h,z)}.
\]
The angular derivative of a two-dimensional projective
map gives
\[
 J_k^{\mathrm{vert}}(h,z)
 :=|D^{\mathrm{vert}}\widetilde h(z)|
 =\frac{\|\wedge^2 B_h(q)\|}{\|B_h(q)u\|^2}=\frac{\mathrm{Jac}_{k+1}(h,z)\mathrm{Jac}_{k-1}(h,z)}
        {\mathrm{Jac}_{k}(h,z)^2},
\]
and hence~\eqref{eq:sigmak} gives
\begin{equation} \label{eq:mostlycontracting}
     \int\log J_k^{\mathrm{vert}}(h,z)
                \,d\rho(h)d\widetilde\mu(z)
 =\Sigma_{k+1}+\Sigma_{k-1}-2\Sigma_k
 =\lambda_{k+1}(\mathrm{vol}_M,\rho)
       -\lambda_k(\mathrm{vol}_M,\rho).
\end{equation}
We now show that this integral is strictly negative.
Set $\bar\mu_k=(\pi_k)_*\widetilde\mu$ and disintegrate
\[
 d\widetilde\mu(z)=d\eta_q(z)\,d\bar\mu_k(q),
 \qquad
 d\eta_q(z)=r_k(z)\,d\sigma_q(z),
\]
where $\sigma_q$ is normalized angular length on
$\mathrm P(Q_q)$. By Claim~\ref{clm:stationary-flag-density},
these conditional densities can be chosen smooth and strictly
positive: in local product coordinates, divide the positive
joint density by its integral over the circle. In particular,
\[
 \int r_k(z)\,d\sigma_q(z)=1
 \qquad\text{for every }q.
\]
Compactness implies that $\log r_k$ is bounded.  Define
\begin{equation} \label{eq:Rh}
     R_h(z)
 :=\frac{r_k(\widetilde h(z))}{r_k(z)}
                  J_k^{\mathrm{vert}}(h,z)>0.
\end{equation}
Since $J_k^{\mathrm{vert}}(h,z)$ is the Jacobian of the map $z \mapsto \widetilde h(z)$ from the projective circle $\pi_k^{-1}(q)$ to $\pi_k^{-1}(h_k(q))$ with respect to normalized length, changing variables gives
\begin{equation} \label{eq:intRh}
     \int R_h(z)\, d\eta_q(z)
 = \int r_k(\widetilde h(z))\, J_k^{\mathrm{vert}}(h,z)\, d\sigma_q(z)
 = \int r_k(z')\, d\sigma_{h_k(q)}(z')
 = 1.
\end{equation}
Consequently, $\int R_h\,d\rho\,d\widetilde\mu=1$.
Since $\widetilde\mu$ is stationary for the induced action of $\rho$ on $\mathcal{F}(M)$, we have $\int \log r_k(\widetilde h(z))\, d\rho(h)\, d\widetilde\mu(z) = \int \log r_k(z)\, d\widetilde\mu(z)$. Therefore, taking  $\log$ in~\eqref{eq:Rh} and integrating against $\rho\times \widetilde\mu$, the two terms involving $\log r_k$ cancel. Consequently,~\eqref{eq:mostlycontracting}, Jensen's inequality and~\eqref{eq:intRh} imply
\[
\begin{split}
 \lambda_{k+1}(\mathrm{vol}_M,\rho) - \lambda_k(\mathrm{vol}_M,\rho)
 &= \int \log J_k^{\mathrm{vert}}(h,z)\, d\rho(h)d\widetilde\mu(z)= \int \log R_h(z)\, d\rho(h)\, d\widetilde\mu(z) \\
 &\le \log \left( \int R_h(z)\, d\rho(h)\, d\widetilde\mu(z) \right)
 = \log 1 = 0.
\end{split}
\]
Since $\log$ is strictly concave, equality holds if and only if $R_h(z) = 1$ for $(\rho\times\widetilde\mu)$-a.e.~$(h,z)$. Because $R_h(z)$ is continuous in $(h,z)$ and $\operatorname{supp}\widetilde\mu = \mathcal F(M)$, equality would require that
\begin{equation} \label{eq:contradiction}
     R_h(z) = 1 \qquad \text{for all } h \in \operatorname{supp}\rho \ \text{ and all } z \in \mathcal F(M).
\end{equation}
To exclude equality, fix a flag $z_0= (x, V_1, \dots, V_{m-1})$ at $x$ and an adapted orthonormal basis $e_1,\ldots,e_m$, i.e., such that $V_j=\operatorname{span}(e_1,\ldots,e_j)$ for every $j$.
Consider the path of volume-preserving linear maps $B_t\in\operatorname{SL}(T_xM)$ defined by
\[
 B_t e_j=
 \begin{cases}
 e^t e_k,&j=k,\\
 e^{-t}e_{k+1},&j=k+1,\\
 e_j,&j\notin\{k,k+1\}.
 \end{cases}
\]
Since $(x,B_t)\to (x,\mathrm{id})$ in $J^1_{\mathrm{vol}}(x)$ as $t\to 0$, for all sufficiently small $t>0$ we have $(x,B_t)\in\mathcal O_x$. By Claim~\ref{clm:local-jet-realization}, there is $g_t\in\operatorname{supp}\nu_\delta \subset \operatorname{supp} \rho$ such that $(g_t(x),Dg_t(x))=(x,B_t)$. Notice that $Dg_t(x)$ preserves the subspaces $V_j = \operatorname{span}(e_1,\ldots,e_j)$ of the flag $z_0$. Therefore $\widetilde g_t(z_0)=z_0$. Since $\mathrm{Jac}_{k-1}(g_t,z_0)=1$, $\mathrm{Jac}_k(g_t,z_0)=e^t$, and $\mathrm{Jac}_{k+1}(g_t,z_0)=e^t\cdot e^{-t}=1$, we obtain
\[
 R_{g_t}(z_0) = J_k^{\mathrm{vert}}(g_t,z_0) = \frac{1\cdot 1}{(e^t)^2} = e^{-2t} \ne 1
\]
contradicting~\eqref{eq:contradiction}. Therefore
$\lambda_k(\mathrm{vol}_M,\rho)>
\lambda_{k+1}(\mathrm{vol}_M,\rho)$ for every $k<m$.

\subsection{Quasi-irreducibility of exterior powers}
Fix $1\le k<m$. We claim that $(h\mapsto \wedge^k Dh)_*\rho$ is quasi-irreducible.
By the equator criterion~\cite[Thm.~A and Prop.~5.2]{BNM}, since $\mathcal I(\rho)=\{\mathrm{vol}_M\}$ by Claim~\ref{clm:stationary-flag-density}, it suffices to show that the exterior derivative cocycle admits no proper non-trivial measurable invariant subbundle over $\mathrm{vol}_M$. Suppose, by contradiction, that there exists a proper nonzero measurable subbundle $\mathcal V(x)\subset \wedge^k T_xM$  such that
\begin{equation}\label{eq:V-invariance}
 \wedge^k Dg(x)\mathcal V(x) = \mathcal V(g(x))
 \qquad \text{for $(\rho\times\mathrm{vol}_M)$-a.e. $(g,x)\in \mathrm{Diff}^r_{\mathrm{vol}}(M)\times M$}.
\end{equation}
Since $\rho \ge \epsilon\nu_\delta$, the measure $\nu_\delta$ is absolutely continuous with respect to $\rho$. Hence, \eqref{eq:V-invariance} also holds for $(\nu_\delta\times\mathrm{vol}_M)$-a.e.~$(g,x)$.
By Claim~\ref{clm:local-jet-realization}, for each $x\in M$, the distribution of $(g(x), Dg(x))$ under $g\sim\nu_\delta$ has a smooth density on $J^1_{\mathrm{vol}}(x)$ that is strictly positive on the open neighborhood $\mathcal O_x$ of $(x,\mathrm{id})$.
By Fubini's theorem, we can choose a base point $x\in M$ where $\mathcal V(x)$ is defined and such that
$\wedge^k B\,\mathcal V(x) = \mathcal V(y)$
holds for almost every $(y,B)\in \mathcal O_x$ with respect to the 1-jet distribution induced by $\nu_\delta$ or, equivalently, with respect to the smooth volume on $J^1_{\mathrm{vol}}(x)$. Applying Fubini's theorem to the projection $(y, B) \mapsto y$, we can choose a point $y \in M$ where $\mathcal V(y)$ is well-defined, and a nonempty connected open set $U$ of volume-preserving isomorphisms from $T_xM$ to $T_yM$ such that $\wedge^k B\,\mathcal V(x) = \mathcal V(y)$ for almost every $B\in U$ with respect to smooth volume on this fiber.
Since the evaluation map $B\mapsto \wedge^k B\,\mathcal V(x)$ is continuous, this equality must hold for every $B\in U$. Now fix an arbitrary $B_0\in U$. For any $B\in U$, the composition $A:=B_0^{-1}B$ satisfies
\[
 \wedge^k A\,\mathcal V(x) = \wedge^k B_0^{-1}\bigl(\wedge^k B\,\mathcal V(x)\bigr) = \wedge^k B_0^{-1}\mathcal V(y) = \mathcal V(x).
\]
As $B$ varies in the open set $U$, $A$ ranges over an open neighborhood $\mathcal W:=B_0^{-1}U$ of the identity in $\mathrm{SL}(T_xM)$.
Since the Lie group $\mathrm{SL}(T_xM)$ is connected, any open neighborhood of the identity generates the entire group. Therefore, $\mathcal V(x)$ is invariant under $\wedge^k A$ for every $A\in\mathrm{SL}(T_xM)$. However, the canonical representation of $\mathrm{SL}(T_xM)$ on $\wedge^k T_xM$ is irreducible. Thus the only invariant subspaces are $\{0\}$ and $\wedge^k T_xM$, contradicting the assumption that $\mathcal V(x)$ is proper. This contradiction establishes that no equator exists, and concludes the proof of quasi-irreducibility.

\subsection{Approximation in \texorpdfstring{$C^r$}{Cr}}
Put $K_\delta=\operatorname{supp}\nu_\delta$.
We first verify that, for each fixed
$f\in\operatorname{supp}\tau$, smooth convergence $g\to\mathrm{id}$
implies $d_{C^r}(g\circ f,f)\to0$.
Work in fixed local charts and write $u=g-\mathrm{id}$,
so the coordinate difference is $u\circ f$.
For an integer $a\ge1$, the chain rule expresses
$D^a(u\circ f)$ as a finite sum of terms
\[
 (D^j u\circ f)
       [D^{a_1}f,\ldots,D^{a_j}f],
 \qquad a_1+\cdots+a_j=a,\quad a_\ell\ge1.
\]
Their uniform norms tend to zero with $\|u\|_{C^a}$,
since $f$ is fixed. If $r=a+\sigma$ with $0<\sigma<1$,
apply the same formula at order $a$ and use
\[
 [AB]_\sigma\le\|A\|_\infty[B]_\sigma
                     +[A]_\sigma\|B\|_\infty,
 \qquad
 [D^ju\circ f]_\sigma
 \le C_f\|D^{j+1}u\|_\infty.
\]
The latter estimate follows from the mean value theorem
and the Lipschitz continuity of the fixed map $f$ in the
chosen charts. All derivatives $D^{a_\ell}f$ have bounded
$\sigma$-H\"older seminorm. Thus, for every finite $r\ge1$
and any integer $b>r$,
\[
 \|(g-\mathrm{id})\circ f\|_{C^r}
       \le C_f\|g-\mathrm{id}\|_{C^b}\longrightarrow0.
\]
For $r=1$, this is simply
$D(g\circ f)-Df=(Dg\circ f-I)Df$ in local coordinates.
The inverse-derivative term is controlled in the same frames by
\begin{align*}
 (D(g\circ f))^{-1}
 &=(Df)^{-1}((Dg)^{-1}\circ f),\\
 \|(D(g\circ f))^{-1}-(Df)^{-1}\|_\infty
 &\le\|(Df)^{-1}\|_\infty
       \|(Dg)^{-1}\circ f-I\|_\infty\longrightarrow0.
\end{align*}
The fixed smooth changes of frames give the same convergence
for the ambient comparisons used in~\eqref{eq:C1-costs}.
For $r=\infty$, apply the finite-order estimates and the
definition of $d_{C^\infty}$.
Since $K_\delta$ shrinks to $\{\mathrm{id}\}$ in $C^\infty$
and $\operatorname{supp}\tau$ is finite, these estimates give
\[
 \max_{f\in\operatorname{supp}\tau}
 \sup_{g\in K_\delta}d_{C^r}(f,g\circ f)\longrightarrow0
 \qquad\text{as }\delta\downarrow0.
\]
Sample $f\sim\tau$ and $g\sim\nu_\delta$ independently.
Coupling $f$ with $g\circ f$ with probability $1-\epsilon$,
and with $g$ with probability $\epsilon$, gives
\[
 W_{d_{C^r}}(\tau,\rho_{\epsilon,\delta})
 \le
 (1-\epsilon)
 \max_{f\in\operatorname{supp}\tau}
 \sup_{g\in K_\delta} d_{C^r} (f,g\circ f)+\epsilon\int d_{C^r}(f,g)\,d\tau(f)\,d\nu_\delta(g).
\]
The first term tends to zero as $\delta\downarrow0$, while
\[
 \int d_{C^r}(f,g)\,d\tau(f)\,d\nu_\delta(g)
 \le\max_{f\in\operatorname{supp}\tau}d_{C^r}(f,\mathrm{id})
       +\sup_{g\in K_\delta} d_{C^r}(g,\mathrm{id})
\]
remains bounded. Thus $W_{d_{C^r}}(\tau,\rho_{\epsilon,\delta})\to0$
as $\epsilon,\delta\downarrow0$.
Taking $\rho_j=\rho_{\epsilon_j,\delta_j}$ for positive
sequences $\epsilon_j,\delta_j\downarrow0$ proves the approximation.
Each law has compact $C^r$ support, since it is supported on
$K_\delta$ and the finitely many compact sets
$\{g\circ f:g\in K_\delta\}$, with $f\in\operatorname{supp}\tau$.
Steps~2--4 give
\textup{(i)}--\textup{(iii)}, completing the proof.

\section{Semicontinuity in the \texorpdfstring{$C^1$}{C1} Wasserstein topology}
\label{app:C1-semicontinuity}

Let $M$ be a closed connected Riemannian manifold of dimension
$m\ge2$. Recall that
\[
 \lambda_-^{[k]}(\rho)
 :=\min_{\mu\in\I(\rho)}\lambda_-^{[k]}(\mu,\rho),
 \qquad
 \widetilde\lambda_-^{[k]}(\rho)
 :=\min_{\mu\in\I(\rho)}
                   \widetilde\lambda_-^{[k]}(\mu,\rho),
\]
where the tildes denote the corresponding quantities for the
forward inverse-adjoint cocycle $(Df)^{-\!*}$.
These minima are attained; see~\cite[Sect.~4.2]{BNM}.

\begin{proposition}\label{prop:grassmannian-lsc}
Fix $\beta\in(0,1]$ and $L>0$. Then for every $k=1,\dots,m-1$,
\begin{enumerate}[label=\textup{(\roman*)},itemsep=0.2cm]
\item On $\{(\mu,\rho):\rho\in\mathcal D^0_{\beta,L},
                    \ \mu\in\I(\rho)\}$,
endowed with $W_d+W_{d_{C^1},\beta}$, the functions
$$(\mu,\rho)\mapsto \lambda_-^{[k]}(\mu,\rho) \quad  \text{and} \quad (\mu,\rho)\mapsto \widetilde\lambda_-^{[k]}(\mu,\rho)$$ are lower
semicontinuous, whereas $(\mu,\rho) \mapsto \Sigma_k(\mu,\rho)$ is upper
semicontinuous. Moreover, $(\mu,\rho)\mapsto \Sigma_m(\mu,\rho)$ is continuous.

\item The functions $\rho \mapsto \lambda_-^{[k]}(\rho)$ and
$\rho\mapsto \widetilde\lambda_-^{[k]}(\rho)$ are lower semicontinuous
on $(\mathcal D^0_{\beta,L},W_{d_{C^1},\beta})$.
\end{enumerate}
\end{proposition}
\begin{proof}
For $k=1,\dots,m$ and $n\ge1$, define
\[
 \phi_{\rho,k,n}(x,E)
 :=
 \int
 \log\bigl\|
   \wedge^k\bigl(D(h_n\circ\cdots\circ h_1)(x)|_E\bigr)
 \bigr\|\,d\rho^{\otimes n},
 \qquad E\subset T_xM,\quad \dim E=k,
\]
and put
\[
 b^-_{k,n}(x,\rho):=\min_E\phi_{\rho,k,n}(x,E),
 \qquad
 b^+_{k,n}(x,\rho):=\max_E\phi_{\rho,k,n}(x,E).
\]
Define $\widetilde\phi_{\rho,k,n}$ and
$\widetilde b^\pm_{k,n}$ analogously, replacing the derivative
by its inverse-adjoint and taking $k$-planes in $T_x^*M$. We first prove continuity of these finite-time potentials
in the uniform norm. Let $\rho_j,\rho\in\mathcal D^0_{\beta,L}$
satisfy $W_{d_{C^1},\beta}(\rho_j,\rho)\to0$.
Since $\delta(Dg,Dh)=d_{C^1}(g,h)$, the realization
construction of Lemma~\ref{lem:realization}, applied to the
derivative laws, provides one-step random maps $f_j,f$
with laws $\rho_j,\rho$ on a common Bernoulli space such that $\EE[d_{C^1}(f_{j,\omega},f_\omega)^\beta]\to 0$ as $j\to \infty$.
For fixed $n$, Claim~\ref{cl:continuous-word-convergence}
gives
\[
 \|Df_{j,\omega}^n-Df_\omega^n\|_\infty
 \longrightarrow0
 \quad\text{in probability}.
\]
For each limiting sample product, compactness of $M$ gives
a positive lower bound for its least singular value.
Continuity of exterior powers and of the logarithm therefore
implies
\[
 Z_j:=
 \sup_{x,E}
 \left|
 \log\bigl\|\wedge^k(Df_{j,\omega}^n(x)|_E)\bigr\|
 -
 \log\bigl\|\wedge^k(Df_\omega^n(x)|_E)\bigr\|
 \right|
 \longrightarrow0
 \quad\text{in probability}.
\]
Indeed, every subsequence admits a further subsequence along
which the products converge uniformly almost surely, and
then so do their logarithmic volume expansions on the
compact Grassmannian bundle. Now, observe that
\begin{equation}
\label{eq:grassmannian-potential-continuity}
 \|\phi_{\rho_j,k,n}-\phi_{\rho,k,n}\|_\infty
 \le\EE[Z_j].
\end{equation}
To show that $\EE[Z_j] \to 0$, we prove a higher-moment bound.  For any random map $h$ with law in
$\mathcal D^0_{\beta,L}$, the derivative and inverse
derivative bounds give
\[
 \sup_{x,E}
\left|\log\bigl\|\wedge^k(Dh_\omega^n(x)|_E)\bigr\|\right|
 \le k\sum_{\ell=0}^{n-1}
                  \log\mathcal S_0(Dh_{\omega_\ell}).
\]
Since $(\log t)^2\le C_\beta t^\beta$ for $t\ge1$ and some constant $C_\beta>0$ depending only on $\beta\in (0,1]$,
\[
 \begin{aligned}
 &\EE\left[
   \sup_{x,E}
\left|\log\bigl\|\wedge^k(Dh_\omega^n(x)|_E)\bigr\|\right|^2
 \right] \le
 k^2n\sum_{\ell=0}^{n-1}
       \EE\left[(\log\mathcal S_0(Dh_{\omega_\ell}))^2\right]
 \le C_\beta k^2n^2L.
 \end{aligned}
\]
Consequently, $C:=\sup_j\EE[Z_j^2]<\infty$. For every $t>0$, Cauchy--Schwarz gives
\[
 \EE[Z_j]
 \le t+\EE[Z_j^2]^{1/2}\,
                    \mathbb P(Z_j>t)^{1/2} \leq t + C^{1/2}\,
                    \mathbb P(Z_j>t)^{1/2}.
\]
Letting first $j\to\infty$ and then $t\downarrow0$ gives $\EE[Z_j]\to0$. Together with~\eqref{eq:grassmannian-potential-continuity} this proves continuity of the finite-time potential in the uniform norm.

For a fixed law, continuity of $\phi_{\rho,k,n}$ follows
from dominated convergence using the same logarithmic bound.
Compactness of the fibers and local orthonormal frames then
give continuity of $b^\pm_{k,n}(\cdot,\rho)$. Moreover,
\[
 \|b^\pm_{k,n}(\cdot,\rho_j)
            -b^\pm_{k,n}(\cdot,\rho)\|_\infty
 \le\|\phi_{\rho_j,k,n}-\phi_{\rho,k,n}\|_\infty
 \longrightarrow0.
\]
Thus, whenever $\mu_j\to\mu$ in the weak$^*$ topology,
\[
 \begin{aligned}
 &\left|
 \int b^\pm_{k,n}(x,\rho_j)\,d\mu_j
 -
 \int b^\pm_{k,n}(x,\rho)\,d\mu
 \right|\\
 &\quad\le
 \|b^\pm_{k,n}(\cdot,\rho_j)
             -b^\pm_{k,n}(\cdot,\rho)\|_\infty
 +
 \left|
 \int b^\pm_{k,n}(x,\rho)\,d\mu_j
 -
 \int b^\pm_{k,n}(x,\rho)\,d\mu
 \right|
 \longrightarrow0.
 \end{aligned}
\]
This finite-time conclusion does not require stationarity. The same conclusions hold for the cotangent potentials.
Indeed, the inverse-adjoint cocycle covers the same base map,
its $n$-step product is $(Df_\omega^n)^{-\!*}$, and
\[
 \mathcal S_0((Df)^{-\!*})=\mathcal S_0(Df),
 \qquad
 \delta((Df)^{-\!*},(Dg)^{-\!*})=d_{C^1}(f,g).
\]
Thus the preceding convergence and moment estimates also
apply to $\widetilde\phi_{\rho,k,n}$ and
$\widetilde b^\pm_{k,n}$.

We show the joint semicontinuity in the statement. To do this, we use the variational formulas~\cite[(4.1)]{BNM}
\[
 \lambda_-^{[k]}(\mu,\rho)
 =\sup_{n\ge1}\frac1n\int b^-_{k,n}(x,\rho)\,d\mu,
 \qquad
 \Sigma_k(\mu,\rho)
 =\inf_{n\ge1}\frac1n\int b^+_{k,n}(x,\rho)\,d\mu.
\]
Each finite-time expression is jointly continuous.
Taking the supremum or infimum therefore gives the asserted
joint lower or upper semicontinuity. The cotangent lower
formula gives joint lower semicontinuity of
$\widetilde\lambda_-^{[k]}(\mu,\rho)$. For $k=m$, the Grassmannian fiber consists only of $T_xM$.
The determinant identity gives
\[
 \Sigma_m(\mu,\rho)
 =\int\phi_{\rho,m,1}(x,T_xM)\,d\mu,
\]
which is jointly continuous by the finite-time result.
This proves \textup{(i)}.

Finally, the global variational formulas
in~\cite[Sect.~4.2]{BNM} give
\[
 \lambda_-^{[k]}(\rho)
 =\sup_{n\ge1}\frac1n\min_{x\in M}b^-_{k,n}(x,\rho),
 \qquad
 \widetilde\lambda_-^{[k]}(\rho)
 =\sup_{n\ge1}\frac1n
                  \min_{x\in M}\widetilde b^-_{k,n}(x,\rho).
\]
Every finite-time minimum is continuous in $\rho$ by
uniform convergence of the corresponding potentials.
Both rates are therefore suprema of continuous functions,
proving \textup{(ii)}.
\end{proof}

\section*{Acknowledgements}

This paper culminates a long-term research project initiated
in~\cite{BM20} to establish the genericity of extremal hyperbolicity
in the conservative setting. The project developed through the
monograph~\cite{BM}, first circulated in 2024, and the companion
works on the integral representation of Lyapunov exponents~\cite{BN26},
quasi-irreducibility, expansion and continuity~\cite{BNM},
and pointwise H\"older continuity for random matrix
products~\cite{B26}. A complementary direction of this project
concerns the regularizing effect of smooth noise under submersion
assumptions~\cite{BNNN}. Although several of these works appeared recently in close succession, they were  iniciated years ago but the final writing and preparation progressed more rapidly than usual
with the aid of AI tools. AI was used not for the underlying mathematical ideas, but to assist
with language editing, organization, checking and refining proofs, and manuscript preparation.
The author wrote the manuscript, verified all arguments, and takes full authorship and responsibility for its
mathematical content.

The author was partially supported by the Spanish MCIN through
grant PID-2023-147461NB-I00, by CNPq through grants
PQ~302738/2025-8 and Projeto Universal~401737/2025-0, and by
CAPES---Finance Code~001.

\bibliographystyle{alpha3}
\bibliography{references}
\end{document}